\documentclass[12pt,a4paper,twoside]{article}
\usepackage{amssymb,amsfonts,amsmath,amsthm}
\usepackage[latin1]{inputenc}
\usepackage[english]{babel}
\usepackage[left=2.2cm,right=2.2cm,bottom=2.5cm,top=2.5cm]{geometry}
\usepackage{dsfont}
\usepackage{mathrsfs}
\usepackage[numbers,sort&compress]{natbib}
\usepackage{enumerate}
\usepackage{color}
\usepackage{titlesec}
\usepackage{pdfpages}

\titlespacing*{\paragraph}
{0pt}   
{1ex}   
{1em}   

\RequirePackage[OT1]{fontenc}
\usepackage{graphicx}
\usepackage{multirow}
\usepackage{multicol}
\usepackage{subfigure}
\usepackage{placeins}
\usepackage{algorithm}
\usepackage[noend]{algpseudocode}
\usepackage{rotating}
\usepackage{pdflscape}
\usepackage{caption}
\usepackage[flushleft]{threeparttable}
\usepackage{booktabs}
\usepackage[normalem]{ulem}
\usepackage{hyperref}
\hypersetup{
    colorlinks=true,
    urlcolor=blue,
    linkcolor=black,
    citecolor=blue
    }

\theoremstyle{plain}
\newtheorem{thm}{Theorem}[section]
\newtheorem{prop}{Proposition}[section]
\newtheorem{lema}{Lemma}

\theoremstyle{definition}

\newcommand{\E}{\mathds{E}}
\newcommand{\F}{\mathscr{F}}
\newcommand{\R}{\mathds{R}}
\newcommand{\N}{\mathds{N}}

\newcommand{\bs}[1]{\boldsymbol{#1}}

\newcommand{\var}{\mathrm{Var}}

\theoremstyle{definition}
\newtheorem{remark}{Remark}
\newenvironment{rmk}{\begin{remark}}{\end{remark}}

\long\def\sfootnote[#1]#2{\begingroup%
\def\thefootnote{\fnsymbol{footnote}}\footnote[#1]{#2}\endgroup}

\def\bfootnote{\xdef\@thefnmark{}\@footnotetext}

\begin{document}
\pagestyle{myheadings} 
\markboth{Beta prime diffusions}{G. Pumi}

\thispagestyle{empty}
{\centering
\Large{\bf Diffusions on the positive half-line with beta prime invariant law: eigenfunction expansions and martingale estimating functions}\vspace{.5cm}\\
\normalsize{ {\bf Guilherme Pumi${}^{\mathrm{a,}}$\sfootnote[1]{Corresponding author: guilherme.pumi@ufrgs.br}}\let\thefootnote\relax\footnote{\hskip-.3cm$\phantom{s}^\mathrm{a}$Mathematics and Statistics Institute and Programa de P\'os-Gradua\c c\~ao em Estat\'istica - Universidade Federal do Rio Grande do Sul, 9500 Bento Gon\c calves Avenue, Porto Alegre - RS, Brazil.
}
 \\
\let\thefootnote\relax\footnote{ORCID: 0000-0002-6256-3170}
}
}
\begin{abstract}
In this paper we construct a continuous-time diffusion process on $(0,\infty)$ whose invariant and limiting distribution is the beta prime law, starting from a Jacobi diffusion. The resulting stochastic differential equation has drift and diffusion coefficients that are nonlinear in the state, which accommodates the asymmetry and heavy right tail of positive data while remaining analytically tractable. We give explicit conditions under which the boundaries are unattainable, an eigenfunction expansion of the transition density, closed-form conditional moments, and an autocorrelation function that is a mixture of exponentials. For discretely observed data, the parameters are estimated by an optimal martingale estimating function, for which we establish consistency and asymptotic normality; its finite-sample behavior is assessed by a Monte Carlo study. An application to the daily wind speed in Goi\^ania, Brazil, illustrates the methodology.
\vspace{.2cm}

\end{abstract}

\section{Introduction}\label{sec:intro}

Positive quantities with asymmetric distributions and heavy right tails are ubiquitous in environmental science, hydrology and finance: wind speeds, river flows, trading volumes and realized volatilities are strictly positive, skewed and occasionally extreme. The beta prime (BP) distribution, also known as the beta distribution of the second kind \citep{Johnson1995}, is an attractive marginal model for such data: it is supported on $(0,\infty)$, has two free shape parameters and a power-law right tail, $y^{-(\beta+1)}$, with tail index $\beta$. It has recently been used as the conditional law in regression, survival and time series models for positive data \citep{Bourguignon2021,Leao2021,Santos2024,Aknouche2025}, which are, however, discrete-time (or static) models whose dynamics is tied to the sampling interval. A diffusion formulation is a coherent alternative: the model is defined for all $t\ge0$, it is stable under changes of the sampling frequency and it can be fitted to irregularly spaced data. The classical diffusions on the positive half-line have either light-tailed marginals, such as the gamma law of the Cox--Ingersoll--Ross process \citep{Cox1985}, or no tractable transition density \citep{Bibby2005}. The Pearson diffusions \citep{Forman2008} include a heavy-tailed member with a scaled beta prime (Fisher--Snedecor) invariant law, but, because of the heavy tail, it has only finitely many polynomial eigenfunctions and its spectrum is not purely discrete, so no complete spectral expansion of its transition density in terms of polynomials is available.

The Jacobi (or Wright--Fisher) diffusion on $(0,1)$ with beta invariant law \citep{Karlin1981,Ethier1986} is, in contrast, spectrally complete: its generator has polynomial eigenfunctions forming an orthogonal basis, which yields explicit transition densities and conditional moments. It has been used for bounded quantities such as interest rates, exchange rates in a target zone, smooth transitions and stochastic volatility \citep{Delbaen2002,Gourieroux2006,Larsen2007,Ackerer2018}. Recently, \citet{Larsson2026} showed that this tractability can be carried over to other invariant laws by smooth transformations of a Jacobi diffusion, which leads to the Kumaraswamy diffusion processes on $(0,1)$. The present paper follows the same general principle -- a change of variable preserves the spectral structure of the underlying diffusion -- but addresses a different problem: a diffusion on the unbounded state space $(0,\infty)$ with a heavy right tail. The transformation is the odds map $z\mapsto z/(1-z)$, which sends a $\mathrm{Beta}(\alpha,\beta)$ variable to a $\mathrm{BP}(\alpha,\beta)$ variable for \emph{every} pair of shape parameters. The state space, the behavior at the boundaries (now including infinity), the moment structure (the moment of order $m$ is finite only if $m<\beta$) and the inferential problem differ from the bounded case and are treated here from first principles.

Our contributions are the following. First, we introduce the \emph{beta prime diffusion}, whose drift and diffusion coefficients are nonlinear, give explicit conditions under which neither $0$ nor $\infty$ is attainable, and propose a mean--precision parametrization in the spirit of beta regression. Second, we derive its probabilistic structure: an eigenfunction expansion of the transition density in terms of bounded rational eigenfunctions, closed-form conditional moments of order $m<\beta$, closure under reciprocation, and an autocorrelation function that is a mixture of exponentials, in contrast with the single exponential of the Jacobi process. Third, for discretely observed data, we estimate the parameters by an optimal martingale estimating function \citep{KesslerSorensen1999,Sorensen2012} built on the bounded Jacobi scale, so that no moment assumptions on the heavy-tailed process are needed, and we prove its consistency and asymptotic normality (Theorem~\ref{thm:EF}), with plug-in and sandwich covariance estimators. The finite-sample behavior is assessed by a Monte Carlo study.

To illustrate how the proposed framework works in practice, we fit the beta prime diffusion to the daily mean wind speed recorded in Goi\^ania (Brazil) by the National Institute of Meteorology (INMET), a positive, right-skewed series with a marked seasonal pattern and presenting missing observations. The application showcases what the proposed model offers: a continuous-time description of a skewed positive series in which the level $\mu$, the precision $\phi$ and the rate of decay of the autocorrelation are separate and interpretable parameters, estimated from the martingale estimating function, with standard errors given by the asymptotic theory. The fitted model can then be confronted with the data through the implied marginal law, the autocorrelation function (a mixture of exponentials, more flexible than the single exponential of the Jacobi process) and standardized martingale residuals, and its stability is examined in a sensitivity analysis.

The paper is organized as follows. Sections~\ref{sec:prelim}--\ref{sec:meanpar} fix the notation and construct the diffusion and its mean--precision form, Section~\ref{sec:props} presents its probabilistic properties and Section~\ref{sec:est} the estimation theory and asymptotic theory. The Monte Carlo study and the application are in Sections~\ref{sec:mc} and~\ref{sec:app}. The proofs of all results are given in Appendix~\ref{app:proofs}, and the main ideas of the proofs of the principal results are outlined in the body of the paper, right after their statements. Numerical illustrations, algorithms, graphical summaries of the Monte Carlo study and the sensitivity analysis of the application are provided in the Supplementary Material.

\section{Notation, distributions and preliminaries}\label{sec:prelim}

We denote by $\Gamma(x)=\int_0^\infty t^{x-1}e^{-t}\,dt$, $x>0$, the gamma function, by $B(x,y)=\Gamma(x)\Gamma(y)/\Gamma(x+y)$, $x,y>0$, the beta function, and by $(x)_k=x(x+1)\cdots(x+k-1)$, $(x)_0=1$, the Pochhammer symbol (or rising factorial), valid for any real $x$; in particular $(-n)_k=(-1)^k\,n!/(n-k)!$ for $0\le k\le n$ and $(-n)_k=0$ for $k>n$, so that sums such as those in \eqref{eq:Qn} below are finite. The Pochhammer symbol is also the building block of the generalized hypergeometric function, ${}_pF_q(a_1,\cdots,a_p;b_1,\cdots,b_q;z)=\sum_{k=0}^\infty\frac{(a_1)_k\cdots(a_p)_k}{(b_1)_k\cdots(b_q)_k}\frac{z^k}{k!}$, which will appear below only through ${}_2F_1$ and ${}_3F_2$ (whenever $a_1=-n$ is a non-positive integer the series terminates and reduces to a polynomial of degree $n$).

A random variable $Z$ follows a beta distribution with parameters $\alpha,\beta>0$, denoted $Z\sim\mathrm{Beta}(\alpha,\beta)$, if its probability density function (pdf) is
\begin{equation}\label{eq:beta_pdf}
f_Z(z)=\frac{\pi(z;\alpha,\beta)}{B(\alpha,\beta)},\qquad \pi(z;\alpha,\beta)\triangleq z^{\alpha-1}(1-z)^{\beta-1},\quad z\in(0,1).
\end{equation}
A random variable $Y$ follows a beta prime distribution with parameters $\alpha,\beta>0$, denoted $Y\sim\mathrm{BP}(\alpha,\beta)$, if its pdf and cumulative distribution function (cdf) are
\begin{equation}\label{eq:bp_pdf}
f_Y(y)=\frac{y^{\alpha-1}(1+y)^{-(\alpha+\beta)}}{B(\alpha,\beta)}\qquad\text{and}\qquad F_Y(y)=I_{y/(1+y)}(\alpha,\beta),\quad y>0,
\end{equation}
where $I_x(\alpha,\beta)\triangleq B_x(\alpha,\beta)/B(\alpha,\beta)$ is the regularized incomplete beta function and $B_x(\alpha,\beta)\triangleq\int_0^x s^{\alpha-1}(1-s)^{\beta-1}ds$. The link between the beta and beta prime distributions is the following: if $Z\sim\mathrm{Beta}(\alpha,\beta)$, then
\begin{equation}\label{eq:bp_beta_link}
Y\triangleq \frac{Z}{1-Z}\sim\mathrm{BP}(\alpha,\beta),\qquad\text{and conversely}\qquad Z=\frac{Y}{1+Y}.
\end{equation}
Indeed, $\Phi(z)\triangleq z/(1-z)$ is an increasing bijection from $(0,1)$ onto $(0,\infty)$ with inverse $\Phi^{-1}(y)=y/(1+y)$ and $(\Phi^{-1})'(y)=(1+y)^{-2}$, so that $f_Y(y)=f_Z(\Phi^{-1}(y))(1+y)^{-2}$, which is \eqref{eq:bp_pdf}. The cdf in \eqref{eq:bp_pdf} follows from $F_Y(y)=F_Z(y/(1+y))$. In contrast with the Kumaraswamy case, where the relation with the beta distribution is restricted to the one-parameter family $\mathrm{Beta}(1,b)$, \eqref{eq:bp_beta_link} holds for \emph{every} beta distribution, so both shape parameters remain free.

Some well known facts about the $\mathrm{BP}(\alpha,\beta)$ distribution \citep{Bourguignon2021} will be used in the sequel. The moment of order $r$ is finite if and only if $-\alpha<r<\beta$, in which case
\begin{equation}\label{eq:bp_moments}
\E(Y^r)=\frac{B(\alpha+r,\beta-r)}{B(\alpha,\beta)}.
\end{equation}
In particular, $\E(Y)=\alpha/(\beta-1)$ for $\beta>1$ and $\mathrm{Var}(Y)=\alpha(\alpha+\beta-1)/[(\beta-1)^2(\beta-2)]$ for $\beta>2$. Moreover, $\E(Y^r)=\prod_{i=1}^r(\alpha+i-1)/(\beta-i)$ for $r\in\N$, $r<\beta$. Since the right tail of the density behaves as $y^{-(\beta+1)}$, the parameter $\beta$ controls the tail heaviness, while $\alpha$ controls the behavior near the origin, where $f_Y(y)\sim y^{\alpha-1}/B(\alpha,\beta)$. Finally, the family is closed under reciprocation,
\begin{equation}\label{eq:bp_reciprocal}
Y\sim\mathrm{BP}(\alpha,\beta)\ \Longrightarrow\ \tilde Y\triangleq 1/Y\sim\mathrm{BP}(\beta,\alpha),
\end{equation}
which is the analogue, in the present context, of the reflection $1-X$ used for the Kumaraswamy distribution. Table~\ref{tab:notation} collects the notation used throughout the paper.

\begin{table}[ht]
\centering
\caption{Notation.}\label{tab:notation}
\begin{tabular}{ll}
\toprule
Symbol & Meaning\\
\midrule
$\mathrm{Beta}(\alpha,\beta)$, $\mathrm{BP}(\alpha,\beta)$ & Beta and beta prime distributions with shape parameters $\alpha,\beta$\\
$f_Z$, $f_Y$, $F_Y$ & Densities of $\mathrm{Beta}(\alpha,\beta)$ and $\mathrm{BP}(\alpha,\beta)$, and cdf of $\mathrm{BP}(\alpha,\beta)$\\
$Z_t$ & Jacobi diffusion on $(0,1)$\\
$Y_t$ & Beta prime diffusion, $Y_t=Z_t/(1-Z_t)$\\
$\tilde Y_t$ & Reciprocal beta prime diffusion, $\tilde Y_t=1/Y_t$\\
$\kappa,\theta$ & Jacobi drift parameters\\
$\psi_0,\psi_1$ & Jacobi invariant distribution parameters\\
$\sigma$ & Time-scale parameter\\
$Q_n$ & Modified Jacobi polynomial of degree $n$\\
$V_n$ & Transformed eigenfunction, $V_n(y)=Q_n(y/(1+y))$\\
$\lambda_n$, $d_n$ & Eigenvalue associated with $Q_n$ and normalizing constant\\
$p_Z$, $p_Y$ & Transition densities\\
$M^Y_m$ & Conditional moment of order $m$\\
\bottomrule
\end{tabular}
\end{table}

\section{Beta prime diffusions}\label{sec:diff}

The construction of the proposed diffusion starts from the so-called Jacobi diffusion, which is transformed using the odds transformation $z\mapsto z/(1-z)$. Let $C_t$ denote a generic continuous-time process defined by the It\^o stochastic differential equation (SDE) $dC_t=\mu_C(C_t)\,dt+\Sigma_C(C_t)\,dW_t$, where $W_t$ is a standard Brownian motion and $\mu_C$ and $\Sigma_C$ are the drift and diffusion coefficients, respectively. Associated with $C_t$ is the generator $\mathcal L_C=\mu_C(c)\,\partial/\partial c+\tfrac12\Sigma_C^2(c)\,\partial^2/\partial c^2$. We only consider time homogeneous diffusions, for which the transition density $p_C(c,\Delta;c_0)\triangleq \frac{d}{dc}P(C_{t+\Delta}\le c| C_t=c_0)$ depends on the time distance $\Delta>0$ only.

\subsection{Jacobi diffusions}

The Jacobi diffusion $Z_t$ is defined by the SDE
\begin{equation}\label{eq:jacobi}
dZ_t=\kappa(\theta-Z_t)\,dt+\sigma\sqrt{Z_t(1-Z_t)}\,dW_t,\qquad Z_0\in(0,1),
\end{equation}
with $\kappa>0$, $\sigma>0$ and $\theta\in(0,1)$; see \citet{Karlin1981}, \citet{Delbaen2002} and \citet{Forman2008}. Set
\begin{equation}\label{eq:psi}
\psi_0\triangleq\frac{2\kappa\theta}{\sigma^2}\qquad\text{and}\qquad\psi_1\triangleq\frac{2\kappa(1-\theta)}{\sigma^2}.
\end{equation}
If $\psi_0\ge1$ and $\psi_1\ge1$, the boundary points $0$ and $1$ are unattainable, \eqref{eq:jacobi} has a unique weak solution for all $t\ge0$ and $Z_t$ has the unique invariant distribution $\mathrm{Beta}(\psi_0,\psi_1)$, which is also its limiting distribution. Conversely, $0$ is attainable if $\psi_0<1$ and $1$ is attainable if $\psi_1<1$. We shall always assume
\begin{equation}\label{eq:cond}
\psi_0\ge1\quad\text{and}\quad\psi_1\ge1.
\end{equation}
Note that \eqref{eq:psi} is invertible: for any prescribed $(\psi_0,\psi_1)\in(0,\infty)^2$ and $\sigma>0$,
\begin{equation}\label{eq:kappa_theta}
\kappa=\frac{\sigma^2}{2}(\psi_0+\psi_1)\qquad\text{and}\qquad\theta=\frac{\psi_0}{\psi_0+\psi_1}.
\end{equation}
Let $Q_n(\cdot\,;\psi_0,\psi_1)$, $n\in\N_0$, be the modified Jacobi polynomials
\begin{equation}\label{eq:Qn}
Q_n(z;\psi_0,\psi_1)=\sum_{k=0}^n q_k^{n}\,z^k,\qquad q^{n}_k=q^{n}_k(\psi_0,\psi_1)\triangleq\frac{(-n)_k\,(n+\psi_0+\psi_1-1)_k}{(\psi_0)_k\,k!},
\end{equation}
that is, $Q_n(z;\psi_0,\psi_1)={}_2F_1(-n,\,n+\psi_0+\psi_1-1;\,\psi_0;\,z)$, normalized so that $Q_n(0)=1$. These are, up to a multiplicative constant, the classical Jacobi polynomials $P_n^{(\psi_0-1,\psi_1-1)}(1-2z)$ \citep[][section 7.391]{Szego1975, GR2015}, and they are orthogonal with respect to the $\mathrm{Beta}(\psi_0,\psi_1)$ distribution:
\begin{equation}\label{eq:orth}
\int_0^1 Q_n(z)Q_m(z)\,f_Z(z)\,dz=\frac{\delta_{nm}}{d_n},
\end{equation}
\citep[7.391.2 in][]{GR2015} where $f_Z$ is the $\mathrm{Beta}(\psi_0,\psi_1)$ density and
\begin{equation}\label{eq:dn}
d_n=\frac{(\psi_0+\psi_1+2n-1)\,\Gamma(\psi_0+n)\,\Gamma(\psi_0+\psi_1+n-1)\,\Gamma(\psi_1)}{n!\,\Gamma(\psi_0)\,\Gamma(\psi_0+\psi_1)\,\Gamma(\psi_1+n)};
\end{equation} 
note that $d_0=1$. Under \eqref{eq:cond}, the transition density of $Z_t$ is
\begin{equation}\label{eq:pZ}
p_Z(z,\Delta;z_0)=f_Z(z)\sum_{n=0}^\infty e^{-\lambda_n\Delta}\,d_n\,Q_n(z)\,Q_n(z_0),\qquad z\in(0,1),
\end{equation}
where
\begin{equation}\label{eq:lambda}
\lambda_n=\kappa n+\frac{\sigma^2}{2}n(n-1).
\end{equation}
The pairs $(Q_n,-\lambda_n)$ are the eigenfunctions and eigenvalues of the generator $\mathcal L_Z=\kappa(\theta-z)\,\partial_z+\frac{\sigma^2}{2}z(1-z)\,\partial_z^2$, that is, $\mathcal L_ZQ_n=-\lambda_nQ_n$. The series in \eqref{eq:pZ} converges absolutely and uniformly in $z,z_0\in(0,1)$ for every $\Delta>0$, since $\lambda_n=\mathcal O(n^2)$ whereas $d_n$ and $\sup_{z\in(0,1)}\big\{|Q_n(z)|\big\}$ grow at most polynomially in $n$ \citep{Szego1975,szehr}.

The next lemma provides an important tool for the transformations used below and it is closely related to Lemma 1 in \cite{Larsson2026}. Its proof as well as the proofs of all other mathematical results, are presented in the Appendix.

\begin{lema}\label{lem:transf}
Let $Z_t$ be a Jacobi diffusion with \eqref{eq:cond} in force. Let $\Phi:(0,1)\to I$ be a twice continuously differentiable bijection onto an open interval $I=(\ell,r)$, $-\infty\le \ell<r\le\infty$, with $\Phi'(z)\neq0$ for all $z\in(0,1)$, and set $\zeta_t\triangleq\Phi(Z_t)$. Then $\zeta_t$ satisfies the SDE
\[
d\zeta_t=\mu_\zeta(\zeta_t)\,dt+\Sigma_\zeta(\zeta_t)\,dW_t,\qquad \zeta_0=\Phi(Z_0),
\]
with $\Sigma_\zeta(\zeta)=\Phi'(\Phi^{-1}(\zeta))\,\Sigma_Z(\Phi^{-1}(\zeta))$ and
\begin{align*}
\mu_\zeta(\zeta)=\Phi'(\Phi^{-1}(\zeta))\,\mu_Z(\Phi^{-1}(\zeta))+\tfrac12\Phi''(\Phi^{-1}(\zeta))\,\Sigma_Z^2(\Phi^{-1}(\zeta)),
\end{align*}
where $\mu_Z(z)=\kappa(\theta-z)$ and $\Sigma_Z(z)=\sigma\sqrt{z(1-z)}$. The boundary points $\ell$ and $r$ are unattainable (i.e., $\zeta_t\in I$ for all $t\ge0$ almost surely, and in particular $\zeta_t$ does not explode in finite time when $I$ is unbounded) and the pairs $(P_n,-\lambda_n)$, with $P_n(\zeta)\triangleq Q_n(\Phi^{-1}(\zeta);\psi_0,\psi_1)$ and $\lambda_n$ as in \eqref{eq:lambda}, are the eigenfunctions and eigenvalues of the generator $\mathcal L_\zeta$ of $\zeta_t$. Moreover, if $Z_t$ has invariant distribution $\mathrm{Beta}(\psi_0,\psi_1)$, then $\zeta_t$ has the invariant distribution of $\Phi(Z)$, $Z\sim\mathrm{Beta}(\psi_0,\psi_1)$, and the transition density of $\zeta_t$ is $p_\zeta(\zeta,\Delta;\zeta_0)=p_Z(\Phi^{-1}(\zeta),\Delta;\Phi^{-1}(\zeta_0))\,\big|(\Phi^{-1})'(\zeta)\big|$.
\end{lema}

\subsection{Beta prime diffusions}

By \eqref{eq:bp_beta_link}, a natural way to obtain a diffusion with $\mathrm{BP}(\alpha,\beta)$ invariant distribution is to set
\begin{equation}\label{eq:Ydef}
Y_t\triangleq\Phi(Z_t)=\frac{Z_t}{1-Z_t},\qquad t\ge0,
\end{equation}
where $Z_t$ is a Jacobi diffusion with invariant distribution $\mathrm{Beta}(\alpha,\beta)$. From \eqref{eq:psi} and \eqref{eq:kappa_theta} this requires $\psi_0=\alpha$ and $\psi_1=\beta$, that is, $\theta=\alpha/(\alpha+\beta)$ and $\kappa=\sigma^2(\alpha+\beta)/2$ in \eqref{eq:jacobi}, so that the SDE for $Z_t$ reads
\begin{equation}\label{eq:Zspecific}
dZ_t=\frac{\sigma^2}{2}\big[\alpha-(\alpha+\beta)Z_t\big]\,dt+\sigma\sqrt{Z_t(1-Z_t)}\,dW_t.
\end{equation}
Since both shape parameters of the beta law are free, no parameter of the Jacobi diffusion needs to be fixed in advance (compare with $\psi_0=1$ in the Kumaraswamy case). By \eqref{eq:cond}, the boundary points of $Z_t$ are unattainable if and only if $\alpha\ge1$ and $\beta\ge1$. The first condition prevents $Y_t$ from reaching the origin, and the second prevents $Y_t=Z_t/(1-Z_t)$ from exploding to $+\infty$ in finite time. Hence, we restrict attention to $\alpha\ge1$ and $\beta\ge1$.

To obtain the SDE for $Y_t$, take $\Phi(z)=z/(1-z)$, for which $\Phi'(z)=(1-z)^{-2}$ and $\Phi''(z)=2(1-z)^{-3}$. With $z=\Phi^{-1}(y)=y/(1+y)$ we have $1-z=1/(1+y)$, so that
\[
\Phi'(y)=(1+y)^2,\qquad \Phi''(y)=2(1+y)^3,\qquad \mu_Z=\frac{\sigma^2}{2}\bigg[\frac{\alpha-\beta y}{1+y}\bigg],\qquad \Sigma_Z^2=\frac{\sigma^2y}{(1+y)^2}.
\]
Lemma~\ref{lem:transf} yields
\begin{equation*}
	\mu_Y(y)=\frac{\sigma^2}{2}(1+y)\big[\alpha-(\beta-2)y\big],\qquad \mbox{ and }\qquad\Sigma_Y(y)=\sigma(1+y)\sqrt y,
\end{equation*}
and therefore
\begin{equation}\label{eq:SDE_Y}
dY_t=\frac{\sigma^2}{2}\,(1+Y_t)\big[\alpha-(\beta-2)Y_t\big]\,dt+\sigma\,(1+Y_t)\sqrt{Y_t}\,dW_t,\qquad Y_0\in(0,\infty).
\end{equation}
Recall that, by the invariance property, if $Z_0\sim\mathrm{Beta}(\alpha,\beta)$, i.e., $Y_0\sim\mathrm{BP}(\alpha,\beta)$, then $Y_t\sim\mathrm{BP}(\alpha,\beta)$ for all $t\ge0$ and every $\sigma>0$. If $Y_0$ is a non-random value, the distribution of $Y_t$ is given by the transition density below and $Y_t$ converges in distribution to $\mathrm{BP}(\alpha,\beta)$ as $t\to\infty$. 

The process $Y_t$ is highly tractable, with explicit eigenfunction expansions of the transition density and of the conditional moments. Recall from \eqref{eq:bp_moments} that the moment of order $m$ of the invariant distribution is finite only if $m<\beta$; the same restriction naturally applies to the conditional moments.

\begin{thm}[Beta prime diffusion]\label{thm:BP}
Assume $\alpha\ge1$, $\beta\ge1$ and define $Y_t$ by \eqref{eq:Ydef} with $Z_t$ given by \eqref{eq:Zspecific} and initial value $Y_0\in(0,\infty)$. Then $Y_t$ satisfies the SDE \eqref{eq:SDE_Y} and takes values in $(0,\infty)$, with both boundaries unattainable. The process has the unique invariant distribution $\mathrm{BP}(\alpha,\beta)$, which is also its limiting distribution. Let $f_Y$ be given by \eqref{eq:bp_pdf}, let
\[
\lambda_n=\frac{\sigma^2}{2}\,n\,(n+\alpha+\beta-1),\qquad n\ge0,
\]
and let $d_n$ be given by \eqref{eq:dn} with $(\psi_0,\psi_1)=(\alpha,\beta)$. Define $V_n(y)\triangleq Q_n\big(y/(1+y);\alpha,\beta\big)$, with $Q_n$ as in \eqref{eq:Qn}. Then the transition density of $Y_t$ has the eigenfunction expansion
\begin{equation}\label{eq:pY}
p_Y(y,\Delta;y_0)=f_Y(y)\sum_{n=0}^\infty d_n\,V_n(y)\,V_n(y_0)\,e^{-\lambda_n\Delta},\qquad y>0,
\end{equation}
and $(V_n,-\lambda_n)$, $n\ge0$, are the eigenfunctions and eigenvalues of the generator of $Y_t$. Moreover, for every real $m$ with $0<m<\beta$, the conditional moments $M^Y_m(\Delta;y_0)\triangleq\E(Y_{t+\Delta}^m| Y_t=y_0)$ are given by
\begin{equation}\label{eq:MY}
M^Y_m(\Delta;y_0)=\sum_{n=0}^\infty d_n\,e^{-\lambda_n\Delta}\,V_n(y_0)\,H_{m,n},\quad H_{m,n}\triangleq\frac{1}{B(\alpha,\beta)}\sum_{k=0}^n q^{n}_k\,B(\alpha+m+k,\,\beta-m),
\end{equation}
with $q_k^n=q_k^n(\alpha,\beta)$ defined in \eqref{eq:Qn}. In particular, the $n=0$ term of \eqref{eq:MY} is the unconditional moment \eqref{eq:bp_moments}, and the conditional mean (for $\beta>1$) is $\E(Y_{t+\Delta}| Y_t=y_0)=M^Y_1(\Delta;y_0)$.
\end{thm}

\noindent\textit{Idea of the proof of Theorem~\ref{thm:BP}.} The idea is to transport the known spectral structure of the Jacobi diffusion through the odds map. Since $\Phi(z)=z/(1-z)$ is a $C^2$ diffeomorphism of $(0,1)$ onto $(0,\infty)$, It\^o's formula gives the SDE for $Y_t=\Phi(Z_t)$, and the unattainability of the boundaries, the uniqueness of the invariant law and the eigenpairs of the generator are inherited from $Z_t$ (Lemma~\ref{lem:transf}), with $V_n=Q_n\circ\Phi^{-1}$ and the same eigenvalues $\lambda_n$. The expansion of $p_Y$ follows from the change of variables formula applied to the spectral expansion of the transition density of the Jacobi process. For the conditional moments, the expansion is multiplied by $y^m$ and integrated term by term, which is justified because the factors $e^{-\lambda_n\Delta}$ decay faster than the remaining terms grow, and each integral $H_{m,n}$ reduces to beta functions, since $Y^m\big(Y/(1+Y)\big)^k=Z^{m+k}(1-Z)^{-m}$. These integrals are finite exactly when $m<\beta$, which is the origin of the moment restriction.

\begin{remark}
In terms of the original parameters, the drift of \eqref{eq:SDE_Y} is a quadratic function of $y$ which vanishes at $y^\star=\alpha/(\beta-2)$ when $\beta>2$, and the diffusion coefficient $\sigma(1+y)\sqrt y$ is neither bounded nor symmetric: it behaves as $\sigma\sqrt y$ near the origin and as $\sigma y^{3/2}$ for large $y$, in agreement with the heavy right tail of the $\mathrm{BP}(\alpha,\beta)$ distribution. Parameter $\sigma$ acts as a time-scale parameter: it does not affect the invariant distribution nor the shape of the coefficients as functions of $y$, but only the temporal dependence, through the factors $\exp(-\lambda_n\Delta)$ with $\lambda_n\propto\sigma^2$.
\end{remark}

\begin{remark}[Reciprocal process]\label{rem:recip}
Applying \eqref{eq:bp_reciprocal}, we obtain the reciprocal process of the beta prime diffusion, which is defined  by $\tilde Y_t\triangleq1/Y_t$. By \eqref{eq:bp_reciprocal}, its invariant and limiting distribution is $\mathrm{BP}(\beta,\alpha)$. Equivalently, $\tilde Y_t=\Phi(1-Z_t)$ and $1-Z_t$ is a Jacobi diffusion with the roles of $\psi_0$ and $\psi_1$ interchanged. Applying It\^o's formula with $\Phi(y)=1/y$ to \eqref{eq:SDE_Y} we obtain
\[
d\tilde Y_t=\frac{\sigma^2}{2}(1+\tilde Y_t)\big[\beta-(\alpha-2)\tilde Y_t\big]\,dt-\sigma(1+\tilde Y_t)\sqrt{\tilde Y_t}\,dW_t,
\]
that is, $\tilde Y_t$ is the beta prime diffusion of Theorem~\ref{thm:BP} with $(\alpha,\beta)$ replaced by $(\beta,\alpha)$ and driven by the Brownian motion $-W_t$. Its transition density is easily obtained as $p_{\tilde Y}(x,\Delta;x_0)=x^{-2}\,p_Y(1/x,\Delta;1/x_0)$, and it is therefore covered by Theorem~\ref{thm:BP}. In particular, its conditional moments of order $m<\alpha$ are obtained from \eqref{eq:MY} with the roles of $\alpha$ and $\beta$ interchanged. Equivalently, the conditional negative moments $\E(Y_{t+\Delta}^{-m}| Y_t=y_0)$, $0<m<\alpha$, are those of $\tilde Y_t$.
\end{remark}

\section{Parametrization in terms of the mean and precision}\label{sec:meanpar}

The parametrization $(\alpha,\beta)$ used in Section~\ref{sec:diff} is the natural one for the Jacobi diffusion, but it is not the most convenient one for modeling, since neither $\alpha$ nor $\beta$ has a direct interpretation in terms of the level of the process. Following \citet{Bourguignon2021}, we reparametrize the beta prime distribution in terms of its mean and a precision parameter,
\begin{equation}\label{eq:reparam}
\mu\triangleq\frac{\alpha}{\beta-1}\qquad\text{and}\qquad \phi\triangleq\beta-2,\qquad\text{equivalently}\qquad \alpha=\mu(1+\phi),\quad\beta=\phi+2,
\end{equation}
with $\mu>0$ and $\phi>0$ (so that $\beta>2$ and the variance is finite). We write $Y\sim\mathrm{BP}^\ast(\mu,\phi)$ when $Y\sim\mathrm{BP}(\mu(1+\phi),\phi+2)$. The density is
\begin{equation}\label{eq:bp_pdf_mu}
f_Y(y)=\frac{y^{\mu(1+\phi)-1}(1+y)^{-[\mu(1+\phi)+\phi+2]}}{B(\mu(1+\phi),\,\phi+2)},\qquad y>0,
\end{equation}
and, from \eqref{eq:bp_moments},
\begin{equation*}
	\E(Y)=\mu,\qquad \mathrm{Var}(Y)=\frac{\mu(1+\mu)}{\phi},\qquad\mbox{and}\qquad\E(Y^m)=\frac{B(\mu(1+\phi)+m,\,\phi+2-m)}{B(\mu(1+\phi),\,\phi+2)}, 
\end{equation*}
for $0<m<\phi+2$. The variance function $V(\mu)\triangleq\mu(1+\mu)$ is quadratic in the mean, as for the gamma distribution. Note that
\begin{equation}\label{eq:cconst}
\alpha+\beta-1=(1+\mu)(1+\phi),
\end{equation}
which factorizes nicely in the new parameters. Table~\ref{tab:dict} gives the dictionary between the two parametrizations for the quantities appearing in Section~\ref{sec:diff}.

\begin{table}[ht]
\centering
\caption{Dictionary between the parametrizations $(\alpha,\beta)$ and $(\mu,\phi)$.}\label{tab:dict}
\begin{tabular}{lcc}
\toprule
 & $(\alpha,\beta)$ & $(\mu,\phi)$\\
\midrule
Jacobi parameters $(\psi_0,\psi_1)$ & $(\alpha,\ \beta)$ & $(\mu(1+\phi),\ \phi+2)$\\[2pt]
Jacobi mean level $\theta$ & $\dfrac{\alpha}{\alpha+\beta}$ & $\dfrac{\mu(1+\phi)}{(1+\mu)(1+\phi)+1}$\\[8pt]
Jacobi mean reversion speed $\kappa$ & $\dfrac{\sigma^2}{2}(\alpha+\beta)$ & $\dfrac{\sigma^2}{2}\big[(1+\mu)(1+\phi)+1\big]$\\[8pt]
Drift $\mu_Y(y)$ & $\dfrac{\sigma^2}{2}(1+y)\big[\alpha-(\beta-2)y\big]$ & $\dfrac{\sigma^2}{2}(1+y)\big[\mu(1+\phi)-\phi\,y\big]$\\[8pt]
Eigenvalues $\lambda_n$ & $\dfrac{\sigma^2}{2}n(n+\alpha+\beta-1)$ & $\dfrac{\sigma^2}{2}n\big(n+(1+\mu)(1+\phi)\big)$\\[8pt]
Boundary conditions & $\alpha\ge1,\ \beta\ge1$ & $\mu(1+\phi)\ge1$\\
\bottomrule
\end{tabular}
\end{table}

\begin{prop}[Beta prime diffusion in mean--precision form]\label{prop:meanpar}
Let $\mu>0$, $\phi>0$ with $\mu(1+\phi)\ge1$, $\sigma>0$ and $Y_0\in(0,\infty)$. Let $Y_t=Z_t/(1-Z_t)$, where $Z_t$ is the Jacobi diffusion \eqref{eq:jacobi} with
\[
\theta=\frac{\mu(1+\phi)}{(1+\mu)(1+\phi)+1}\qquad\text{and}\qquad \kappa=\frac{\sigma^2}{2}\big[(1+\mu)(1+\phi)+1\big].
\]
Then $Y_t$ is the unique solution of the SDE
\begin{equation}\label{eq:SDE_Y_mu}
dY_t=\frac{\sigma^2}{2}\,(1+Y_t)\big[\mu(1+\phi)-\phi\,Y_t\big]\,dt+\sigma\,(1+Y_t)\sqrt{Y_t}\,dW_t,
\end{equation}
it takes values in $(0,\infty)$ with both boundaries unattainable and it has the unique invariant distribution $\mathrm{BP}^\ast(\mu,\phi)$, which is also its limiting distribution. With $\lambda_n=\frac{\sigma^2}{2}\,n\,[\,n+(1+\mu)(1+\phi)\,]$ and
\begin{equation}\label{eq:dn_mu}
d_n=\frac{\big[(1+\mu)(1+\phi)+2n\big]\,\Gamma(\mu(1+\phi)+n)\,\Gamma((1+\mu)(1+\phi)+n)\,\Gamma(\phi+2)}{n!\;\Gamma(\mu(1+\phi))\,\Gamma((1+\mu)(1+\phi)+1)\,\Gamma(\phi+2+n)},
\end{equation}
the transition density is $p_Y(y,\Delta;y_0)=f_Y(y)\sum_{n\ge0}d_nV_n(y)V_n(y_0)e^{-\lambda_n\Delta}$, with $f_Y$ as in \eqref{eq:bp_pdf_mu} and
\[
V_n(y)=\sum_{k=0}^n\frac{(-n)_k\,\big(n+(1+\mu)(1+\phi)\big)_k}{(\mu(1+\phi))_k\,k!}\Big(\frac{y}{1+y}\Big)^k.
\]
Moreover, for $0<m<\phi+2$, the conditional moments are
\begin{equation}\label{eq:MY_mu}
M^Y_m(\Delta;y_0)=\E(Y^m)\sum_{n=0}^\infty d_n\,e^{-\lambda_n\Delta}\,V_n(y_0)\;{}_3F_2\!\left(\begin{matrix}-n,\ n+(1+\mu)(1+\phi),\ \mu(1+\phi)+m\\[2pt] \mu(1+\phi),\ \mu(1+\phi)+\phi+2\end{matrix};1\right),
\end{equation}
where $\E(Y^m)$ is the unconditional moment given above, and in particular the $n=0$ term is $\E(Y^m)$, with $\E(Y)=\mu$.
\end{prop}

\noindent\textit{Idea of the proof of Proposition~\ref{prop:meanpar}.} The statement is Theorem~\ref{thm:BP} written in terms of $(\mu,\phi)$, through $\alpha=\mu(1+\phi)$ and $\beta=\phi+2$. The only step that is not a substitution is the expression of the conditional moments, in which the sums of beta functions are rewritten with Pochhammer symbols and identified with a ${}_3F_2$ hypergeometric function.

\begin{remark}\label{rem:meanpar}
(i) For $m=0$ the hypergeometric term ${}_3F_2$ in \eqref{eq:MY_mu} reduces to ${}_2F_1(-n,n+\alpha+\beta-1;\alpha+\beta;1)$, which equals $\delta_{n0}$ by the Chu--Vandermonde identity \citep{koepf1998}, in agreement with the fact that the transition density integrates to one.\\
(ii) The drift in \eqref{eq:SDE_Y_mu} can be written as $\frac{\sigma^2}{2}(1+y)\big[\mu+\phi(\mu-y)\big]$. It is a quadratic function of $y$ that vanishes at $y^\star=\mu(1+\phi)/\phi=\mu+\mu/\phi$, which is larger than the mean $\mu$ and tends to $\mu$ as $\phi\to\infty$. Thus, the zero of the drift does not coincide with the invariant mean, which is a consequence of the state-dependent diffusion coefficient $\sigma(1+y)\sqrt y$. This is in contrast with the diffusions with linear drift and prescribed marginal of \citet{Bibby2005}.\\
(iii) The parameter $\phi$ controls the dispersion of the invariant distribution through $\mathrm{Var}(Y)=\mu(1+\mu)/\phi$, while $\sigma$ remains a pure time-scale parameter, exactly as in Section~\ref{sec:diff}.\\
(iv) The restriction $\phi>0$ may be relaxed to $\phi\in(-1,\infty)$: all the statements above remain valid whenever $\beta=\phi+2>1$ (so that the mean exists) and $\mu(1+\phi)\ge1$, but for $\phi\le0$ the variance is infinite and $\phi$ no longer has the interpretation of a precision.\\
(v) The reciprocal process $\tilde Y_t=1/Y_t$ of Remark~\ref{rem:recip} has invariant distribution $\mathrm{BP}(\beta,\alpha)=\mathrm{BP}^\ast(\tilde\mu,\tilde\phi)$ with $\tilde\mu\triangleq\beta/(\alpha-1)$ and $\tilde\phi\triangleq\alpha-2$, which requires $\alpha>1$ (and $\alpha>2$ for finite variance), so in the $(\mu,\phi)$ parametrization the reciprocal process is less natural than in the $(\alpha,\beta)$ one.
\end{remark}

\section{Probabilistic properties}\label{sec:props}

Since the beta prime diffusion is meant to serve as a continuous-time model for positive time series, in this section we collect the properties that a time series analyst typically asks of a model: whether it has the Markov property, whether it is stationary, and what its dependence structure (autocovariance function) looks like. Throughout, $\alpha\ge1$, $\beta\ge1$, and $Y_t$ is the process of Theorem~\ref{thm:BP}; the statements are written in the $(\alpha,\beta)$ parametrization and translate to $(\mu,\phi)$ through Table~\ref{tab:dict}.

\paragraph{Markov property.} The Jacobi diffusion $Z_t$ has a diffusion coefficient $\sigma\sqrt{z(1-z)}$ which is not Lipschitz at the boundaries, but it is H\"older continuous of order $1/2$, which is enough to guarantee, by the Yamada--Watanabe theorem \citep{Yamada1971}, that the SDE \eqref{eq:Zspecific} has a unique strong solution, and that this solution is a strong Markov process with continuous paths \citep{Karlin1981,Oksendal2003}. Since $Y_t=\Phi(Z_t)$ with $\Phi(z)=z/(1-z)$ a homeomorphism of $(0,1)$ onto $(0,\infty)$, the same holds for $Y_t$: it is a time-homogeneous (strong) Markov process taking values in $(0,\infty)$, whose transition density is given in \eqref{eq:pY}. In particular, if the process is observed at equally spaced times $t_i=i\Delta$, then $\{Y_{t_i}\}_{i\ge0}$ is a homogeneous Markov chain on $(0,\infty)$ with transition density $p_Y(\cdot,\Delta;\cdot)$, so the exact likelihood of a sample is the product of transition densities, as discussed by \citet{Larsson2026} for the Kumaraswamy case. Notice, however, that unlike the AR(1) model, the conditional mean $\E(Y_{t+\Delta}| Y_t=y_0)=M_1^Y(\Delta;y_0)$ given by \eqref{eq:MY} is, in general, a nonlinear function of $y_0$, since $V_n$ is not linear for $n\ge2$ and $V_1(y)=1-\frac{(\alpha+\beta)}{\alpha}\frac{y}{1+y}$ is not linear in $y$ either.

\paragraph{Semimartingale property.} 
The SDE \eqref{eq:SDE_Y} is a short-hand for the integral equation
\[
Y_t=Y_0+\int_0^t\mu_Y(Y_s)\,ds+\int_0^t\Sigma_Y(Y_s)\,dW_s=Y_0+A_t+M_t,
\]
in which $A_t$ is a continuous process of finite variation (the accumulated drift, with smooth paths) and $M_t$ is a stochastic (It\^o) integral with respect to the Brownian motion, which is a continuous local martingale. Both integrals are well defined because the paths of $Y_t$ stay in $(0,\infty)$, where the coefficients are continuous. A process that can be written as a sum of a finite variation process and a local martingale is called a \emph{semimartingale}; hence $Y_t$ is a (continuous) semimartingale, in fact an It\^o process, with quadratic variation $[Y]_t=\sigma^2\int_0^t(1+Y_s)^2Y_s\,ds$. This is what justifies the use of It\^o's formula in Lemma~\ref{lem:transf} and of the Euler-type discretizations used in simulation. The process $M_t$ is a true (square integrable) martingale as soon as $\E((1+Y)^2Y)<\infty$ under the invariant distribution, which, by \eqref{eq:bp_moments}, holds when $\beta>3$; otherwise it is only a local martingale. Naturally, $Y_t$ itself is not a martingale because of the drift.

\paragraph{Stationarity.} Recall that for a Markov process, strict stationarity is equivalent to starting the process from an invariant distribution. Since the beta prime law is the unique invariant distribution of $Y_t$, we obtain the following.

\begin{prop}\label{prop:stat}
Let $Y_t$ be the beta prime diffusion of Theorem~\ref{thm:BP}.
\begin{enumerate}[(a)]
\item $Y_t$ is strictly stationary if and only if $Y_0\sim\mathrm{BP}(\alpha,\beta)$. In this case it is weakly stationary if and only if $\beta>2$ (equivalently, $\phi>0$ in the mean--precision parametrization), with $\E(Y_t)=\alpha/(\beta-1)$ and $\mathrm{Var}(Y_t)=\alpha(\alpha+\beta-1)/[(\beta-1)^2(\beta-2)]$.
\item If $Y_0=y_0$ is a fixed number, $Y_t$ is not stationary, but it converges to stationarity exponentially fast in the sense that the $\chi^2$-distance between the transition and invariant distributions is
\[
\int_0^\infty\Big(\frac{p_Y(y,\Delta;y_0)}{f_Y(y)}-1\Big)^2f_Y(y)\,dy=\sum_{n=1}^\infty d_n\,V_n(y_0)^2\,e^{-2\lambda_n\Delta}=\mathcal O\big(e^{-2\kappa\Delta}\big),\qquad\Delta\to\infty,
\]
with $\kappa=\lambda_1=\sigma^2(\alpha+\beta)/2$.
\item (Reversibility and ergodicity) The stationary process is time reversible, i.e., $(Y_{t})_{0\le t\le T}$ and $(Y_{T-t})_{0\le t\le T}$ have the same law, and it is ergodic: for any $g$ with $\E(|g(Y)|)<\infty$, $\frac1T\int_0^Tg(Y_t)\,dt\to\E(g(Y))$ almost surely, and the same holds for the sampled average $\frac1n\sum_{i=1}^ng(Y_{i\Delta})$.
\end{enumerate}
\end{prop}
Part (b) is the continuous-time counterpart of the geometric decay of the influence of the initial condition in a stationary AR(1) model, and (c) is the property that justifies, for instance, the use of sample moments and sample autocorrelations in moment-based estimation.

\noindent\textit{Idea of the proof of Proposition~\ref{prop:stat}.} Parts (a) and (c) follow from the Markov property, the uniqueness of the invariant law and the fact that a one-dimensional diffusion with unattainable boundaries is reversible with respect to its speed measure. Part (b) is Parseval's identity in $L^2(f_Y)$: the functions $\sqrt{d_n}\,V_n$ form an orthonormal basis, so the $\chi^2$-distance is the sum of the squared coefficients of the transition density, each damped by $e^{-2\lambda_n\Delta}$, and the series is dominated by its first term.

\paragraph{Autocovariance function.} Let $Y_t$ be stationary with $\beta>2$. Its autocovariance and autocorrelation functions are $\gamma(h)\triangleq\mathrm{Cov}(Y_t,Y_{t+h})$ and $\rho(h)\triangleq\gamma(h)/\gamma(0)$, $h\ge0$. They can be computed explicitly from the spectral expansion in Theorem~\ref{thm:BP}.

\begin{prop}\label{prop:acf}
Let $Y_t$ be a stationary beta prime diffusion with $\beta>2$. Then, for $h\ge0$,
\begin{equation}\label{eq:acf}
\gamma(h)=\sum_{n=1}^\infty c_n^2\,e^{-\lambda_nh},\qquad c_n^2\triangleq d_n\,H_{1,n}^2,\qquad \rho(h)=\sum_{n=1}^\infty w_n\,e^{-\lambda_nh},\quad w_n\triangleq\frac{c_n^2}{\mathrm{Var}(Y)},
\end{equation}
where $\lambda_n=\frac{\sigma^2}{2}n(n+\alpha+\beta-1)$, $d_n$ is given in \eqref{eq:dn} and, in the notation of \eqref{eq:MY} and Proposition~\ref{prop:meanpar},
\[
H_{1,n}=\frac{\alpha}{\beta-1}\;{}_3F_2\!\left(\begin{matrix}-n,\ n+\alpha+\beta-1,\ \alpha+1\\ \alpha,\ \alpha+\beta\end{matrix};1\right).
\]
The weights are positive and sum to one, $\sum_{n\ge1}w_n=1$, so that $\gamma(0)=\sum_nc_n^2=\mathrm{Var}(Y)$. In particular $H_{1,1}=-1/(\beta-1)$ and the weight of the slowest mode is
\begin{equation}\label{eq:w1}
w_1=\frac{(\beta-2)(\alpha+\beta+1)}{\beta(\alpha+\beta-1)}=\frac{\phi\,[(1+\mu)(1+\phi)+2]}{(\phi+2)(1+\mu)(1+\phi)}\in(0,1).
\end{equation}
\end{prop}

\noindent\textit{Idea of the proof of Proposition~\ref{prop:acf}.} By the Markov and tower properties, $\E(Y_0Y_h)=\E\big(Y_0\,M^Y_1(h;Y_0)\big)$. Since $\beta>2$, the identity function belongs to $L^2(f_Y)$ and can be expanded in the orthonormal basis $\{\sqrt{d_n}\,V_n\}$, with coefficients $c_n=\sqrt{d_n}\,H_{1,n}$. The transition operator acts on the $n$-th basis function as multiplication by $e^{-\lambda_nh}$, which produces the mixture of exponentials, and Parseval's identity at $h=0$ shows that the weights sum to one. The weight $w_1$ is obtained by evaluating $c_1$ explicitly.

\begin{remark}
(i) \emph{The autocorrelation function in \eqref{eq:acf} is a mixture of exponentials, not an exponential.} The function $\rho$ is positive, decreasing and completely monotone, with $\rho(h)\sim w_1e^{-\kappa h}$ as $h\to\infty$, $\kappa=\lambda_1=\sigma^2(\alpha+\beta)/2$. In particular it is summable, so the process has short memory, and it is invariant under rescaling of time in the following sense: $\rho(h;\sigma)=\rho(\sigma^2h;1)$, so the shape of the ACF is determined by $(\alpha,\beta)$, or $(\mu,\phi)$, and $\sigma$ only controls the time scale.\\
(ii) The weight $w_1$ in \eqref{eq:w1} tends to one as $\phi\to\infty$ (and equals $0.80$, $0.61$ and $0.86$ for the parameter sets $\Theta_1,\Theta_2,\Theta_3$ of Section~S1 of the Supplementary Material), so that for large precision the ACF is close to the exponential $e^{-\kappa h}$ typical of AR(1)-type (Ornstein--Uhlenbeck-type) dependence, whereas for $\phi$ close to zero (heavy right tail) most of the variance is carried by the faster modes and $\rho$ decays quickly at first and more slowly afterwards.\\
(iii) For the underlying Jacobi process, $V_1$ is linear and the same argument gives exactly $\mathrm{Corr}(Z_t,Z_{t+h})=e^{-\kappa h}$. The odds transformation $z\mapsto z/(1-z)$ destroys this exponential form. This contrasts with the diffusions with linear drift and prescribed marginal of \citet{Bibby2005}, which have an exponential ACF by construction but whose transition densities are not available.\\
(iv) If the process is observed at times $i\Delta$, the sampled series $\{Y_{i\Delta}\}$ is a stationary Markov chain with autocorrelation $\rho(i\Delta)$, $i\in\N_0$. If $\beta\le2$, $Y_t$ is still strictly stationary, but its variance is infinite and the autocorrelation function is not defined, a situation familiar from heavy-tailed time series.
\end{remark}
\paragraph{Numerical illustration.} Section~S1 of the Supplementary Material illustrates the properties derived above for the three parameter sets $\Theta_1=\{\mu=0.5,\ \phi=3\}$, $\Theta_2=\{\mu=2,\ \phi=2\}$ and $\Theta_3=\{\mu=1,\ \phi=6\}$: the drift and diffusion coefficients and the invariant densities (Figure~S1), the transition densities computed from the eigenfunction expansion of Theorem~\ref{thm:BP} (Figure~S2), simulated sample paths (Figure~S3), the effect of the time-scale parameter $\sigma$ (Figure~S4) and the autocorrelation function of Proposition~\ref{prop:acf} (Figure~S5).

\section{Estimation from discretely observed data}\label{sec:est}

Let $Y_0,Y_1,\cdots,Y_n$ be observations of a stationary beta prime diffusion at the equally spaced times $t_i\triangleq i\Delta$, where the sampling interval $\Delta>0$ is fixed, and write $\bs{\theta}\triangleq(\mu,\phi,\sigma)$ for the parameter vector, with $\alpha=\mu(1+\phi)$ and $\beta=\phi+2$ as in Section~\ref{sec:meanpar}. The estimators below are based on the transformed observations $Z_i\triangleq Y_i/(1+Y_i)$, $i=0,\cdots,n$. Since the map $y\mapsto y/(1+y)$ is a bijection that does not depend on $\bs{\theta}$, no information is lost, and $(Z_i)$ is a discrete sample of the Jacobi diffusion underlying $Y_t$ (Section~\ref{sec:diff}). Working on this scale is also convenient for the theory: all functions used below are polynomials in $z\in(0,1)$ and are therefore bounded, so no moment condition on $Y_t$ is needed (in particular, neither $\beta>2$ nor $\phi>0$).

\paragraph{Estimating function.} By Theorem~\ref{thm:BP} and the spectral expansion of the transition density, the polynomials $V_j(z;\bs{\theta})\triangleq Q_j(z;\alpha,\beta)$, $j\ge1$, are eigenfunctions of the generator with eigenvalues $\lambda_j(\bs{\theta})=\tfrac{\sigma^2}{2}\,j\,(j+\alpha+\beta-1)$, so that, by the Markov property (a proof is given in Appendix~\ref{app:proofs}),
\begin{equation}\label{eq:mart}
	\E_{\bs{\theta}}\big(V_j(Z_i;\bs{\theta})| Z_{i-1}\big)=e^{-\lambda_j(\bs{\theta})\Delta}\,V_j(Z_{i-1};\bs{\theta}).
\end{equation}
For a fixed integer $J\ge 2$ (we use $J=2$), define the $J$-dimensional vector
\[
\bs{h}(z_0,z_1;\bs{\theta})\triangleq\Big(V_j(z_1;\bs{\theta})-e^{-\lambda_j(\bs{\theta})\Delta}V_j(z_0;\bs{\theta})\Big)_{j=1,\cdots,J},
\]
which satisfies $\E_{\bs{\theta}}(\bs{h}(Z_{i-1},Z_i;\bs{\theta})| Z_{i-1})=\bs{0}$ by \eqref{eq:mart}, and consider the estimating function
\begin{equation}\label{eq:EF}
	\bs{G}_n(\bs{\theta})\triangleq\sum_{i=1}^n a(Z_{i-1};\bs{\theta})\,\bs{h}(Z_{i-1},Z_i;\bs{\theta}),
\end{equation}
where the weight $a(z;\bs{\theta})$ is a $3\times J$ matrix. Each summand is a martingale difference, so $\bs{G}_n(\bs{\theta}_0)$ is a martingale at the true value $\bs{\theta}_0$. The estimator $\hat{\bs{\theta}}_n$ is a root of $\bs{G}_n(\bs{\theta})=\bs{0}$.

\paragraph{Optimal weights.} Let
\[
B(z;\bs{\theta})\triangleq\E_{\bs{\theta}}\big(\partial_{\bs{\theta}} \bs{h}(z,Z_1;\bs{\theta})| Z_0=z\big)\in\R^{J\times 3},
\]
\[
\Sigma(z;\bs{\theta})\triangleq\var_{\bs{\theta}}\big(\bs{h}(z,Z_1;\bs{\theta})| Z_0=z\big)\in\R^{J\times J},
\]
and take $a^\ast(z;\bs{\theta})\triangleq B(z;\bs{\theta})^\top\Sigma(z;\bs{\theta})^{-1}$. This is the optimal choice in the class \eqref{eq:EF} in the sense of Godambe and Heyde (see Theorem~\ref{thm:EF}\,(iv)). Both $B$ and $\Sigma$ are available in closed form. For $k\ge0$, let $g_k:[0,1]\to\R$ be the monomial $g_k(x)\triangleq x^k$. The generator of the Jacobi diffusion maps $g_k$ to
\begin{equation}\label{eq:genmon}
	\mathcal{A}g_k=\tfrac{\sigma^2}{2}\,k\,(\alpha+k-1)\,g_{k-1}-\tfrac{\sigma^2}{2}\,k\,(\alpha+\beta+k-1)\,g_{k},
\end{equation}
where the first term vanishes for $k=0$. Hence, for every $m\ge0$, the space of polynomials of degree at most $m$ on $[0,1]$ is invariant under $\mathcal{A}$, and in the basis $(g_0,\cdots,g_m)$ the restriction of $\mathcal{A}$ to this space is a bidiagonal matrix. Consequently, $\E_{\bs{\theta}}(Z_1^k| Z_0=z)=\big(e^{\Delta\mathcal{A}}g_k\big)(z)$ is a polynomial of degree $k$ in $z$, whose coefficients are obtained from the exponential of this finite matrix. Since $V_j(\cdot\,;\bs{\theta})$, $\partial_{\bs{\theta}} V_j(\cdot\,;\bs{\theta})$ and $V_j(\cdot\,;\bs{\theta})V_l(\cdot\,;\bs{\theta})$ are polynomials of degrees $j$, $j$ and $j+l$, respectively, with coefficients that are smooth functions of $\bs{\theta}$, the entries of $B(z;\bs{\theta})$ and $\Sigma(z;\bs{\theta})$ are polynomials in $z$ (of degrees at most $J$ and $2J$, respectively) with no truncation error. We write $\bs{g}^\ast(z_0,z_1;\bs{\theta})\triangleq a^\ast(z_0;\bs{\theta})\,\bs{h}(z_0,z_1;\bs{\theta})$, so that $\bs{G}_n(\bs{\theta})=\sum_{i=1}^n\bs{g}^\ast(Z_{i-1},Z_i;\bs{\theta})$ when $a=a^\ast$. The optimal weight is sometimes written with the opposite sign \citep[Section~1.3.3]{Sorensen2012}, which changes neither the roots of $\bs{G}_n$ nor the results below. Finally, let $S(\bs{\theta})\triangleq\E_{\bs{\theta}}\big(B(Z_0;\bs{\theta})^\top\Sigma(Z_0;\bs{\theta})^{-1}B(Z_0;\bs{\theta})\big)$, where $Z_0\sim\mathrm{Beta}(\alpha,\beta)$ under $P_{\bs{\theta}}$. The matrix $\Sigma(z;\bs{\theta})$ is positive definite for every $z\in[0,1]$, uniformly over compact subsets of $\Theta$ (Lemma~\ref{lem:Sigma} in Appendix~\ref{app:proofs}), and $S(\bs{\theta})$ is positive definite whenever $J\ge2$ (Lemma~\ref{lem:S} in Appendix~\ref{app:proofs}), so that $S(\bs{\theta})^{-1}$ in Theorem~\ref{thm:EF} is well defined.

In what follows, we shall need the following assumptions.
\begin{enumerate}[(H1)]
	\item $\bs{\theta}_0$ is an interior point of $\Theta\triangleq\{(\mu,\phi,\sigma):\mu>0,\ \phi>-1,\ \sigma>0,\ \mu(1+\phi)>1\}$, $Z_0\sim\mathrm{Beta}(\alpha_0,\beta_0)$ under $P_{\bs{\theta}_0}$, and $\Delta>0$ is fixed.
	\item $\E_{\bs{\theta}_0}\big(\bs{g}^\ast(Z_0,Z_1;\bs{\theta})\big)\ne\bs{0}$ for every $\bs{\theta}\in\Theta$ with $\bs{\theta}\ne\bs{\theta}_0$.
\end{enumerate}
The set $\Theta$ in condition (H1) is the parameter set of Theorem~\ref{thm:BP} with strict inequalities, so that both boundaries of $(0,1)$ are unattainable and the ergodicity condition of \cite{Sorensen2012} (Condition~1.4) holds for the diffusion with state space $D=(0,1)$ by that theorem; the boundary cases $\alpha=1$ and $\beta=1$ are excluded only because $\bs{\theta}_0$ must be an interior point of $\Theta$. Since the estimating function is built on polynomials in $z\in(0,1)$, which are bounded, no condition on the moments of $Y_t$ is needed, and in particular $\phi>0$ is not required. The stationarity assumption  in (H1) that $Z_0\sim\mathrm{Beta}(\alpha_0,\beta_0)$, is that of Section~1.3.1 in \cite{Sorensen2012}, and it is used only to write the limits in terms of $Q_{\bs{\theta}_0}$, the joint law of two consecutive observations, whereas the sampling interval $\Delta$ is kept fixed and the asymptotics are for $n\to\infty$. 

Condition (H2) is the global identifiability condition $Q_{\bs{\theta}_0}(\bs{g}^\ast(\bs{\theta}))\ne\bs{0}$ for $\bs{\theta}\ne\bs{\theta}_0$ of Theorem~1.5 in \cite{Sorensen2012}, with $\bs{g}^\ast=a^\ast\bs{h}$ and $Q_{\bs{\theta}_0}$ the joint law of $(Z_0,Z_1)$. It implies that the weighted mean $\E_{\bs{\theta}_0}\big(a^\ast(Z_0;\bs{\theta})\,\E_{\bs{\theta}_0}(\bs{h}(Z_0,Z_1;\bs{\theta})| Z_0)\big)$ does not vanish, a condition only used in part (v) of Theorem~\ref{thm:EF}, to ensure that $\hat{\bs{\theta}}_n$ is asymptotically the unique root of $\bs{G}_n$ on compact subsets of $\Theta$ containing $\bs{\theta}_0$. The same invertibility of $\bs{\theta}\mapsto(m,\lambda_1,\lambda_2)$ used in the proof of Lemma~\ref{lem:S} shows that, for $\bs{\theta}\ne\bs{\theta}_0$, the function $z\mapsto\E_{\bs{\theta}_0}(\bs{h}(z,Z_1;\bs{\theta}))$ is not identically zero, so the model is identified by the first two conditional moments. 

Next, we establish the consistency and asymptotic normality of the proposed estimator.
\begin{thm}
	\label{thm:EF}
	Assume (H1), let $J\ge2$ and let $\bs{G}_n$ be given by \eqref{eq:EF} with $a=a^\ast$. Then, as $n\to\infty$ and under $P_{\bs{\theta}_0}$:
	\begin{enumerate}[(i)]
		\item there exists a $\bs{\theta}_0$-consistent estimator $\hat{\bs{\theta}}_n$ such that $\bs{G}_n(\hat{\bs{\theta}}_n)=\bs{0}$ with probability tending to one;
		\item $\sqrt{n}\,(\hat{\bs{\theta}}_n-\bs{\theta}_0)\xrightarrow{d}N_3\big(\bs{0},\,S(\bs{\theta}_0)^{-1}\big)$;
		\item the matrices
		\begin{equation*}
		\hat W_n\triangleq\frac1n\sum_{i=1}^n\partial_{\bs{\theta}^\top}\bs{g}^\ast(Z_{i-1},Z_i;\hat{\bs{\theta}}_n)\quad\text{and}\quad
		\hat V_n\triangleq\frac1n\sum_{i=1}^n\bs{g}^\ast(Z_{i-1},Z_i;\hat{\bs{\theta}}_n)\,\bs{g}^\ast(Z_{i-1},Z_i;\hat{\bs{\theta}}_n)^\top
		\end{equation*}
		both converge in probability to $S(\bs{\theta}_0)$, so that Wald confidence regions based on $\hat W_n^{-1}$ (or on $\hat V_n^{-1}$) are available;
		\item the estimating function is Godambe--Heyde optimal in the class of estimating functions of the form \eqref{eq:EF}: any estimator based on another weight $a(z;\bs{\theta})$ such that $a$ and $\partial_{\bs{\theta}}a$ are continuous on $[0,1]\times\Theta$ and $\E_{\bs{\theta}_0}\big(a(Z_0;\bs{\theta}_0)B(Z_0;\bs{\theta}_0)\big)$ is invertible has an asymptotic covariance matrix $\Gamma$ such that $\Gamma-S(\bs{\theta}_0)^{-1}$ is positive semidefinite;
		\item if, in addition, (H2) holds, then $\hat{\bs{\theta}}_n$ is the unique root of $\bs{G}_n$ in any compact subset of $\Theta$ containing $\bs{\theta}_0$, with probability tending to one.
	\end{enumerate}
\end{thm}

\noindent\textit{Idea of the proof of Theorem~\ref{thm:EF}.} The idea is to work on the bounded scale $Z_i=Y_i/(1+Y_i)$ of the Jacobi process, where the eigenfunctions are polynomials and \eqref{eq:mart} makes $\bs{h}(Z_{i-1},Z_i;\bs{\theta})$ a martingale difference. Since the generator maps polynomials of degree $k$ into polynomials of degree $k$, the matrices $B$ and $\Sigma$ defining the optimal weight $a^\ast$ are polynomials in $z$, computed without truncation error, and Lemmas~\ref{lem:Sigma} and~\ref{lem:S} show that $\Sigma$ and $S$ are positive definite, which gives the regularity and the invertibility needed. The proof then consists of verifying the conditions of the general theory of martingale estimating functions in \citet{Sorensen2012}: ergodicity of the Jacobi process (through its scale and speed densities), boundedness and smoothness of $\bs{g}^\ast$ on compact subsets of $\Theta$, the identities $W=V=S(\bs{\theta}_0)$, and a martingale central limit theorem \citep{HallHeyde1980} for $n^{-1/2}\bs{G}_n(\bs{\theta}_0)$, which holds without moment conditions because the summands are bounded. The optimality in (iv) is a projection argument showing that $\Gamma-S(\bs{\theta}_0)^{-1}$ is the covariance matrix of a residual, hence positive semidefinite, and the uniqueness in (v) follows from the last part of Theorem~1.5 in \citet{Sorensen2012} under (H2).

\begin{rmk}[On the sampling interval]\label{rem:Delta}
	For equally spaced observations, $\sigma$ and $\Delta$ enter the law of $(Z_{i-1},Z_i)$ only through the product $\sigma^2\Delta$, because the transition density \eqref{eq:pZ} depends on them only through $\lambda_n(\bs{\theta})\Delta=\tfrac{\sigma^2\Delta}{2}\,n\,(n+\alpha+\beta-1)$. Hence only $(\mu,\phi,\sigma^2\Delta)$ is identifiable from the data, and setting $\Delta=1$ is a normalization of the time unit that entails no loss of generality: the estimator of $\sigma$ is then expressed in the chosen time unit. Keeping $\Delta$ fixed is, however, a genuine restriction on the asymptotic regime, since Theorem~\ref{thm:EF} concerns $n\to\infty$ with $\Delta$ fixed, so that the observation horizon $n\Delta$ also diverges; the high-frequency regime, in which $\Delta$ depends on $n$ and tends to zero, requires a different analysis and is not covered here. If the observation times $t_0<t_1<\cdots<t_n$ are not equally spaced, with $\Delta_i\triangleq t_i-t_{i-1}$, \eqref{eq:mart} holds with $\Delta_i$ in place of $\Delta$, so that $\bs{h}(\Delta_i,Z_{i-1},Z_i;\bs{\theta})=\big(V_j(Z_i;\bs{\theta})-e^{-\lambda_j(\bs{\theta})\Delta_i}V_j(Z_{i-1};\bs{\theta})\big)_{j=1,\cdots,J}$ is still a martingale difference, and $\bs{G}_n(\bs{\theta})=\sum_{i=1}^na^\ast(\Delta_i,Z_{i-1};\bs{\theta})\,\bs{h}(\Delta_i,Z_{i-1},Z_i;\bs{\theta})$, with $B$ and $\Sigma$ computed as in Section~\ref{sec:est} with $\Delta$ replaced by $\Delta_i$, can be used in the same way. The asymptotic results of \citet{Sorensen2012} quoted above are stated for equidistant observations, so Theorem~\ref{thm:EF} would have to be reformulated: one possibility is to assume that the $\Delta_i$ are bounded away from zero and infinity and either take finitely many values with limiting relative frequencies or are random and independent of the process \citep[see][Section~1.3.2]{Sorensen2012}, in which case the limits $W$ and $V$ become averages of the corresponding matrices over the distribution of the spacings, and condition (H2), as well as Lemmas~\ref{lem:Sigma} and~\ref{lem:S}, must be reconsidered for this average.
\end{rmk}

\begin{rmk}[Why the scale of $Z$]
	An estimator built on the conditional mean and variance of $Y_t$ would require, for its asymptotic normality, moments of $Y_t$ of order larger than four, which restricts the parameter space (roughly $\beta>4$), whereas the estimating function \eqref{eq:EF} is based on bounded functions and holds on the whole of $\Theta$. Moreover, as the transformation $Z=Y/(1+Y)$ does not depend on the parameters, the estimators for $(\alpha,\beta,\sigma)$ or $(\mu,\phi,\sigma)$ are linked by the delta method, and the same is true for any smooth function of $\bs{\theta}$ (for instance, a tail probability of the invariant law).
\end{rmk}

\section{Monte Carlo study}\label{sec:mc}

In this section we assess, by Monte Carlo simulation, the finite-sample behaviour of the estimator $\hat{\bs{\theta}}_n$ of Section~\ref{sec:est} based on the optimal weight $a^\ast$ and $J=2$. We look at the bias, at the agreement between the sampling variability of $\hat{\bs{\theta}}_n$ and the asymptotic covariance $S(\bs{\theta}_0)^{-1}/n$ of Theorem~\ref{thm:EF}(ii), and at the empirical coverage of the nominal $95\%$ Wald intervals based on two estimators of that covariance: the plug-in estimator $n^{-1}\hat S_n^{-1}$, where $\hat S_n\triangleq n^{-1}\sum_{i=1}^{n}[B^\top\Sigma^{-1}B](Z_{i-1};\hat{\bs{\theta}}_n)$ is the sample counterpart of $S(\bs{\theta}_0)$, and the sandwich estimator $n^{-1}\hat W_n^{-1}\hat V_n\hat W_n^{-\top}$ built from the matrices of Theorem~\ref{thm:EF}(iii).

We consider the three scenarios of Table~\ref{tab:mcdesign}, all with $\Delta=1$, which entails no loss of generality by Remark~\ref{rem:Delta}: the scenarios correspond to $\sigma^2\Delta=0.0458$, $0.09$ and $0.04$. Scenario~1 is close to the estimates obtained in the application of Section~\ref{sec:app}. Scenario~2 has a moderately skewed marginal law, and Scenario~3 is a difficult one, with $\alpha=2$ close to the boundary $\alpha=1$ of $\Theta$, a strongly asymmetric marginal law (coefficient of variation of $Y_t$ above one) and a strong first-order autocorrelation, $\mathrm{Corr}(Z_0,Z_1)=e^{-\lambda_1\Delta}\approx0.89$.

\begin{table}[!ht]
\centering
\small
\caption{Parameter values of the Monte Carlo study, with $\mu=\alpha/(\beta-1)$ and $\phi=\beta-2$. Here $\lambda_1=\sigma^2(\alpha+\beta)/2$ is the first eigenvalue, so that $e^{-\lambda_1\Delta}$ is the lag-one autocorrelation of $Z_t$, and $\mathrm{CV}(Y_t)=\{(\alpha+\beta-1)/(\alpha(\beta-2))\}^{1/2}$ is the coefficient of variation of $Y_t$.}\label{tab:mcdesign}
\begin{tabular}{ccccccccc}
\toprule
Scenario & $\alpha$ & $\beta$ & $\sigma$ & $\mu$ & $\phi$ & $\sigma^2\Delta$ & $e^{-\lambda_1\Delta}$ & $\mathrm{CV}(Y_t)$ \\
\midrule
1 & 15.7 & 18.3 & 0.214 & 0.9075 & 16.3 & 0.0458 & 0.459 & 0.359 \\
2 & 5 & 6 & 0.300 & 1.0000 & 4 & 0.0900 & 0.610 & 0.707 \\
3 & 2 & 4 & 0.200 & 0.6667 & 2 & 0.0400 & 0.887 & 1.118 \\
\bottomrule
\end{tabular}
\end{table}

For each scenario and each sample size $n\in\{250,500,1000,1500\}$ we generate $R=5000$ independent samples of $n$ equally spaced observations, so that $n-1$ pairs of consecutive observations enter the estimating function. In each replication, $Z_0$ is drawn from the stationary $\mathrm{Beta}(\alpha,\beta)$ law, as in (H1), and the path of $Z$ is generated with an Euler--Maruyama scheme for the stochastic differential equation of the Jacobi diffusion, with $m$ sub-steps per sampling interval ($m=200$ in Scenarios~1 and~2 and $m=500$ in Scenario~3) and truncation to $[10^{-10},1-10^{-10}]$; the observations are $Y_i=Z_i/(1-Z_i)$. The value of $m$ was chosen after checking, on long simulated paths, that the scheme reproduces the $\mathrm{Beta}(\alpha,\beta)$ marginal law, the lag-one autocorrelation $e^{-\lambda_1\Delta}$ and the conditional mean and variance of $Z_i$ given $Z_{i-1}$ obtained from the eigenfunction expansion. The truncation was never active in Scenarios~1 and~2 and in only $221$ of about $8\times10^{9}$ sub-steps in Scenario~3. The estimating equation $\bs{G}_n(\bs{\theta})=\bs{0}$ is solved by Newton's method on the logarithmic scale of $(\alpha,\beta,\sigma)$, started from the maximum likelihood estimates of the marginal $\mathrm{Beta}$ law for $(\alpha,\beta)$ and from the lag-one autocorrelation for $\sigma$; no knowledge of the true values is used. All $60\,000$ replications converged, except two out of $5000$ with $n=250$ in Scenario~3, which were discarded, and no spurious root with $\sigma\to\infty$ was found.

Algorithms~S1 and~S2, given in Section~S2 of the Supplementary Material, describe how the samples are generated and how the parameters are estimated in each replication. In Algorithm~S2, $\bs{G}_N$ is the estimating function \eqref{eq:EF} with $a=a^\ast$ and $J=2$, whose ingredients $\bs{h}$, $B$ and $\Sigma$ are computed from the polynomial coefficients given in Lemmas~\ref{lem:Sigma} and~\ref{lem:S}. The estimating equation is solved in the parametrization $(\alpha,\beta,\sigma)$, which is equivalent to solving it in $(\mu,\phi,\sigma)$ since the two are in one-to-one correspondence.

Tables~\ref{tab:mc1}--\ref{tab:mc3} report the results for $(\mu,\phi,\sigma)$. Since $\beta=\phi+2$, the estimators of $\beta$ and $\phi$ have the same standard deviation and coverage, and the results for $\alpha=\mu(1+\phi)$ are similar to those for $\phi$ and are omitted. With $R=5000$ replications the Monte Carlo standard error of an empirical coverage close to $0.95$ is about $0.003$.

\begin{table}[!ht]
\centering
\small
\setlength{\tabcolsep}{4pt}
\caption{Monte Carlo results for scenario 1, $(\alpha,\beta,\sigma)=(15.7,\,18.3,\,0.214)$. Presented are the bias, relative bias, empirical standard deviation (s.d.), asymptotic standard deviation obtained from $n^{-1}S(\bs{\theta}_0)^{-1}$ (asy.\ s.d.), root mean squared error (RMSE), mean of the plug-in standard error computed with $\widehat S_n$ and empirical coverage of the nominal 95\% Wald intervals based on $\widehat S_n$ and on the sandwich estimator.}\label{tab:mc1}
\begin{tabular}{cccccccccc}
\toprule
$n$ & par. & bias & rel.\ bias (\%) & s.d. & asy.\ s.d. & RMSE & mean SE & cov.\ $\widehat S_n$ & cov.\ sandw. \\
\midrule
\multirow{3}{*}{250} & $\mu$ & 0.0003 & 0.04 & 0.0329 & 0.0334 & 0.0329 & 0.0332 & 0.944 & 0.944 \\
 & $\phi$ & 0.355 & 2.18 & 2.038 & 2.010 & 2.068 & 2.038 & 0.952 & 0.947 \\
 & $\sigma$ & 0.0018 & 0.85 & 0.0141 & 0.0137 & 0.0142 & 0.0141 & 0.957 & 0.953 \\
\midrule
\multirow{3}{*}{500} & $\mu$ & 0.0015 & 0.17 & 0.0239 & 0.0236 & 0.0240 & 0.0236 & 0.946 & 0.946 \\
 & $\phi$ & 0.158 & 0.97 & 1.455 & 1.422 & 1.463 & 1.429 & 0.951 & 0.948 \\
 & $\sigma$ & 0.0011 & 0.53 & 0.0098 & 0.0097 & 0.0099 & 0.0099 & 0.953 & 0.950 \\
\midrule
\multirow{3}{*}{1000} & $\mu$ & 0.0000 & 0.01 & 0.0169 & 0.0167 & 0.0169 & 0.0167 & 0.945 & 0.944 \\
 & $\phi$ & 0.065 & 0.40 & 1.009 & 1.005 & 1.011 & 1.007 & 0.949 & 0.949 \\
 & $\sigma$ & 0.0007 & 0.34 & 0.0070 & 0.0069 & 0.0071 & 0.0069 & 0.948 & 0.948 \\
\midrule
\multirow{3}{*}{1500} & $\mu$ & 0.0002 & 0.02 & 0.0138 & 0.0136 & 0.0138 & 0.0136 & 0.947 & 0.947 \\
 & $\phi$ & 0.029 & 0.18 & 0.820 & 0.821 & 0.820 & 0.821 & 0.949 & 0.949 \\
 & $\sigma$ & 0.0006 & 0.30 & 0.0057 & 0.0056 & 0.0057 & 0.0056 & 0.948 & 0.947 \\
\bottomrule
\end{tabular}
\end{table}

\begin{table}[!ht]
\centering
\small
\setlength{\tabcolsep}{4pt}
\caption{Monte Carlo results for scenario 2, $(\alpha,\beta,\sigma)=(5,\,6,\,0.3)$.}\label{tab:mc2}
\begin{tabular}{cccccccccc}
\toprule
$n$ & par. & bias & rel.\ bias (\%) & s.d. & asy.\ s.d. & RMSE & mean SE & cov.\ $\widehat S_n$ & cov.\ sandw. \\
\midrule
\multirow{3}{*}{250} & $\mu$ & 0.0014 & 0.14 & 0.0845 & 0.0857 & 0.0845 & 0.0849 & 0.936 & 0.936 \\
 & $\phi$ & 0.179 & 4.48 & 0.789 & 0.773 & 0.809 & 0.786 & 0.950 & 0.946 \\
 & $\sigma$ & 0.0020 & 0.65 & 0.0173 & 0.0170 & 0.0174 & 0.0173 & 0.952 & 0.948 \\
\midrule
\multirow{3}{*}{500} & $\mu$ & 0.0039 & 0.39 & 0.0614 & 0.0606 & 0.0615 & 0.0605 & 0.948 & 0.948 \\
 & $\phi$ & 0.082 & 2.04 & 0.563 & 0.547 & 0.569 & 0.550 & 0.948 & 0.947 \\
 & $\sigma$ & 0.0012 & 0.40 & 0.0121 & 0.0120 & 0.0122 & 0.0121 & 0.952 & 0.949 \\
\midrule
\multirow{3}{*}{1000} & $\mu$ & 0.0002 & 0.02 & 0.0433 & 0.0429 & 0.0433 & 0.0427 & 0.940 & 0.939 \\
 & $\phi$ & 0.043 & 1.07 & 0.389 & 0.387 & 0.391 & 0.388 & 0.953 & 0.952 \\
 & $\sigma$ & 0.0007 & 0.25 & 0.0087 & 0.0085 & 0.0087 & 0.0085 & 0.949 & 0.947 \\
\midrule
\multirow{3}{*}{1500} & $\mu$ & 0.0006 & 0.06 & 0.0354 & 0.0350 & 0.0354 & 0.0350 & 0.946 & 0.946 \\
 & $\phi$ & 0.022 & 0.56 & 0.316 & 0.316 & 0.317 & 0.316 & 0.951 & 0.950 \\
 & $\sigma$ & 0.0006 & 0.21 & 0.0070 & 0.0069 & 0.0070 & 0.0070 & 0.950 & 0.949 \\
\bottomrule
\end{tabular}
\end{table}

\begin{table}[!ht]
\centering
\small
\setlength{\tabcolsep}{4pt}
\caption{Monte Carlo results for scenario 3, $(\alpha,\beta,\sigma)=(2,\,4,\,0.2)$.}\label{tab:mc3}
\begin{tabular}{cccccccccc}
\toprule
$n$ & par. & bias & rel.\ bias (\%) & s.d. & asy.\ s.d. & RMSE & mean SE & cov.\ $\widehat S_n$ & cov.\ sandw. \\
\midrule
\multirow{3}{*}{250} & $\mu$ & 0.0052 & 0.77 & 0.1743 & 0.1725 & 0.1744 & 0.1680 & 0.878 & 0.880 \\
 & $\phi$ & 0.550 & 27.51 & 1.188 & 1.009 & 1.309 & 1.075 & 0.936 & 0.931 \\
 & $\sigma$ & 0.0009 & 0.43 & 0.0097 & 0.0096 & 0.0097 & 0.0098 & 0.950 & 0.946 \\
\midrule
\multirow{3}{*}{500} & $\mu$ & 0.0060 & 0.91 & 0.1225 & 0.1220 & 0.1226 & 0.1212 & 0.914 & 0.913 \\
 & $\phi$ & 0.245 & 12.27 & 0.764 & 0.714 & 0.802 & 0.734 & 0.942 & 0.941 \\
 & $\sigma$ & 0.0004 & 0.18 & 0.0069 & 0.0068 & 0.0069 & 0.0069 & 0.948 & 0.946 \\
\midrule
\multirow{3}{*}{1000} & $\mu$ & 0.0008 & 0.12 & 0.0872 & 0.0863 & 0.0872 & 0.0854 & 0.923 & 0.923 \\
 & $\phi$ & 0.136 & 6.80 & 0.528 & 0.505 & 0.545 & 0.513 & 0.944 & 0.946 \\
 & $\sigma$ & 0.0002 & 0.11 & 0.0048 & 0.0048 & 0.0048 & 0.0048 & 0.949 & 0.948 \\
\midrule
\multirow{3}{*}{1500} & $\mu$ & 0.0001 & 0.02 & 0.0707 & 0.0704 & 0.0707 & 0.0702 & 0.932 & 0.932 \\
 & $\phi$ & 0.084 & 4.18 & 0.430 & 0.412 & 0.438 & 0.416 & 0.945 & 0.943 \\
 & $\sigma$ & 0.0002 & 0.09 & 0.0039 & 0.0039 & 0.0039 & 0.0039 & 0.951 & 0.949 \\
\bottomrule
\end{tabular}
\end{table}

In Scenarios~1 and~2 the estimator behaves as predicted by Theorem~\ref{thm:EF} already for $n=250$. The bias of $\hat\mu$ and $\hat\sigma$ is negligible (the relative bias is below $0.4\%$ for $\hat\mu$ and below $0.9\%$ for $\hat\sigma$ for all $n$), whereas the estimator of the precision parameter $\phi$ presents a small positive bias, $2.2\%$ (Scenario~1) and $4.5\%$ (Scenario~2) for $n=250$, which decreases to $0.18\%$ and $0.56\%$ for $n=1500$. The ratio between the empirical standard deviation and the asymptotic standard deviation obtained from $n^{-1}S(\bs{\theta}_0)^{-1}$ lies between $0.98$ and $1.03$ for $\mu$, $\phi$ and $\sigma$ and all sample sizes, and the mean of the plug-in standard errors is within about $2\%$ of the empirical standard deviation. The coverage of the intervals based on $\hat S_n$ lies between $0.936$ and $0.957$, and the two types of intervals differ by at most $0.6$ percentage points in every scenario, as expected, since the model is correctly specified and $\hat W_n$, $\hat V_n$ and $\hat S_n$ all estimate $S(\bs{\theta}_0)$.

Scenario~3 is considerably more challenging to estimate. The estimators of the shape parameters are biased upwards in small samples: for $n=250$ the relative bias is $12\%$ for $\hat\alpha$, $14\%$ for $\hat\beta$ and $28\%$ for $\hat\phi$, and it decreases roughly like $1/n$, to $1.7\%$, $2.1\%$ and $4.2\%$ for $n=1500$. The empirical standard deviation of $\hat\alpha$, $\hat\beta$ and $\hat\phi$ exceeds the asymptotic one by $18$--$22\%$ for $n=250$, by $7$--$10\%$ for $n=500$ and by $4$--$6\%$ for $n=1000$ and $1500$, so that the asymptotic approximation is reached slowly, whereas $\hat\sigma$ is again well behaved (relative bias below $0.5\%$, standard deviation ratio between $0.99$ and $1.01$, coverage close to $0.95$). The coverage of the Wald intervals for $\phi$ (and for $\alpha$ and $\beta$) is between $0.93$ and $0.95$. The coverage for $\mu$, in contrast, is only $0.878$ for $n=250$, and increases to $0.932$ for $n=1500$, although the standard deviation of $\hat\mu$ agrees with the asymptotic one (ratio between $1.00$ and $1.01$). Normal QQ-plots of the standardized estimates (not shown) indicate that $(\hat\mu-\mu_0)/\widehat{\mathrm{se}}(\hat\mu)$ has a heavy left tail, that is, the Wald statistic for $\mu$ is not close to pivotal in this scenario, owing to the asymmetry of the distribution of $\hat\mu$ and to the dependence between $\hat\mu$ and its estimated standard error. An interval on the logarithmic scale, based on the delta method, improves the coverage only moderately, from $0.903$ to $0.936$ as $n$ goes from $250$ to $1500$.

Figure~S6 of the Supplementary Material displays the distribution of the estimates of $\mu$, $\phi$ and $\sigma$ for each scenario and sample size, and confirms the picture given by the tables: the boxes shrink and center around the true values (blue lines) as $n$ grows, the spread of $\hat\sigma$ is symmetric in all scenarios, and the right skewness of $\hat\phi$ and the dispersion of $\hat\mu$ in Scenario~3 for $n=250$ are clearly visible. Figures~S7--S9 of the Supplementary Material show, for the three scenarios, the joint behavior of all pairs of estimators, $(\hat\mu,\hat\phi)$, $(\hat\mu,\hat\sigma)$ and $(\hat\phi,\hat\sigma)$, together with their marginal histograms and boxplots. The estimators of $\mu$ and $\phi$ are negatively dependent, mildly in Scenario~1 and clearly in Scenarios~2 and~3, whereas $\hat\sigma$ is essentially uncorrelated with both, in agreement with the fact that $\sigma$ is well estimated in all scenarios; the dispersion shrinks as $n$ increases, and so does the asymmetry of the joint distribution of $(\hat\mu,\hat\phi)$ in Scenario~3.

In summary, the simulations support the asymptotic results of Section~\ref{sec:est}: the estimator is practically unbiased and the asymptotic covariance $S(\bs{\theta}_0)^{-1}$ is accurate, for both estimators of the covariance, with moderate sample sizes when the dependence is moderate and the shape parameters are not close to the boundary, whereas the challenging regime of Scenario~3 requires larger sample sizes  for the asymptotic approximation to be reliable.
\FloatBarrier
\section{Application: daily wind speed in Goi\^ania}\label{sec:app}

Wind speed is a basic input in the assessment of wind-power potential and in the design of structures, and its daily mean is a positive, right-skewed variable with a marked seasonal pattern and short memory. The aim of this section is to illustrate, with a real data set, the methodology developed in the previous sections. We fit the stationary beta prime diffusion to a series of daily mean wind speed by means of the estimating function of Section~\ref{sec:est}, and we show how the quantities of interest (the mean level $\mu$, the precision $\phi$ and the rate $\lambda_1=\sigma^2(\alpha+\beta)/2$ at which the autocorrelation decays) are estimated and interpreted, with standard errors obtained from Theorem~\ref{thm:EF}. We also show how the martingale structure of the estimating function provides a natural way of checking the model, through the standardized residuals $r_j$ and the test of the martingale difference hypothesis of \citet{dominguez}. Since the data are daily averages of a continuous-time record, the Markov property of the model can hold only approximately, and the conclusions should be read in that light.

\subsection{Data description}\label{sec:appdata}

We use the hourly wind speed (in m/s) recorded by the automatic weather station A002 of the Brazilian National Institute of Meteorology (INMET) \citep{INMET}, located in Goi\^ania, state of Goi\'as, Brazil (latitude $-16.643^\circ$, longitude $-49.220^\circ$, altitude $770$ m, operating since May 2001). The historical records are publicly available from \url{https://portal.inmet.gov.br/dadoshistoricos}, as one compressed archive per year, each containing one file per station with a descriptive header of eight lines followed by the hourly records (in UTC; missing values are coded as $-9999$). The hourly records are converted to local time (UTC$-3$) and averaged within each calendar day; a daily mean is retained only if at least $20$ of the $24$ hourly values are available, and otherwise the day is declared missing. We analyse the period from 1 January 2021 to 31 December 2025, which comprises $1826$ days, of which $1696$ are observed. The $130$ missing days include a single run of $91$ consecutive days (2 September to 1 December 2025); the remaining gaps are no longer than $15$ days. Pairs of consecutive observations are formed only from consecutive observed days, which leaves $1686$ pairs for the estimation. The time unit is the day, so $\Delta=1$ (see Remark~\ref{rem:Delta}).

The period was chosen after an exploratory analysis of the whole record available for this station (2001--2025). The annual mean wind speed decreases from about $1.55$ m/s in 2001 to about $0.9$ m/s in recent years, a drift that is typical of changes in the instrument or in the surroundings of the station and is incompatible with the stationarity assumed by the model; for the period 2021--2025 the annual means are $0.92$, $1.00$, $0.83$, $0.87$ and $0.91$ m/s and no trend is apparent. We stress that the selection of this period was made after inspecting the data, and Section~\ref{sec:appres} reports the results for the preceding five years as a sensitivity check.

\begin{figure}[!ht]
\centering
\includegraphics[width=0.8\textwidth]{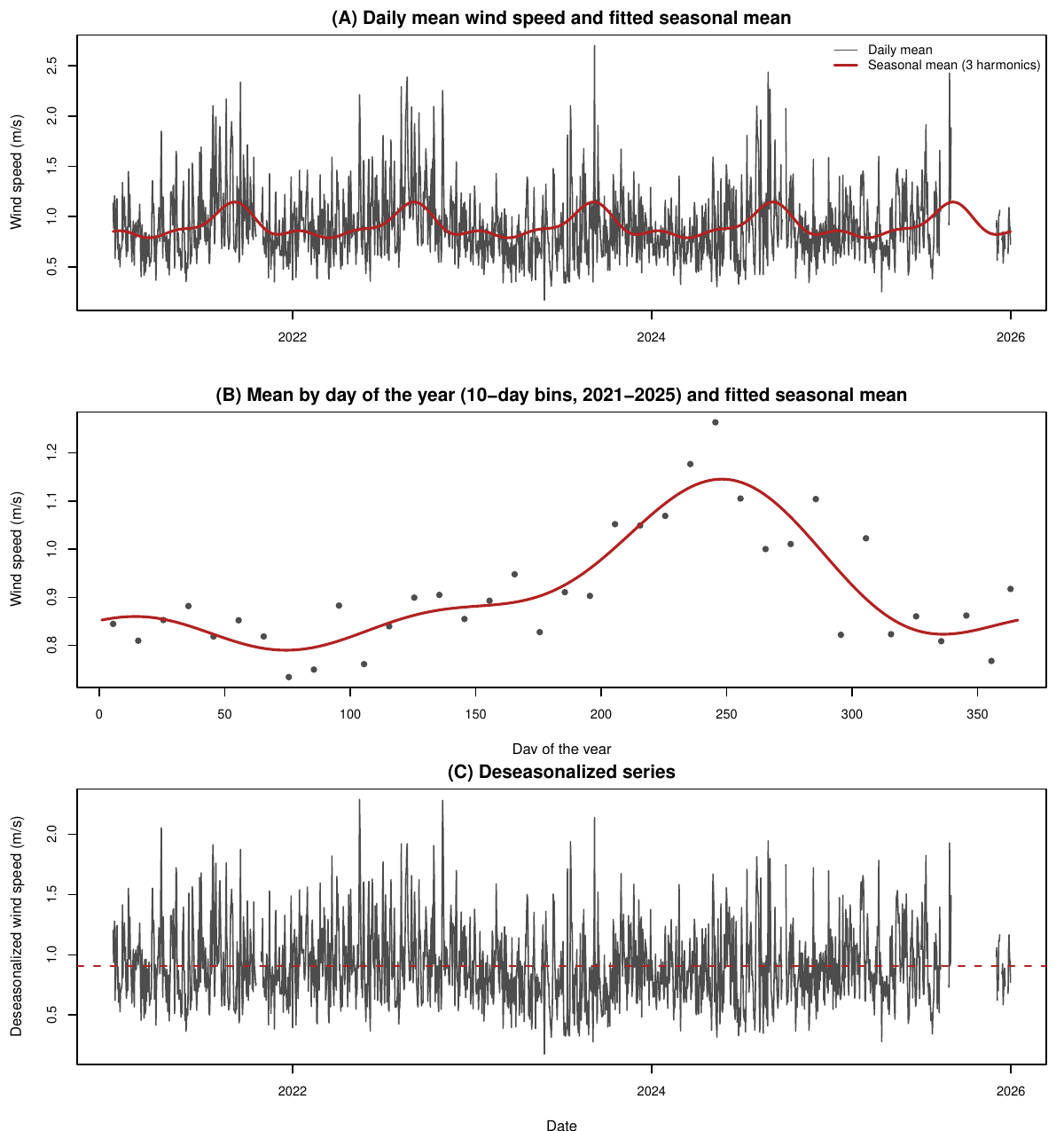}
\caption{Daily mean wind speed at the station of Goi\^ania, 2021--2025. (A) Original series (grey) and fitted seasonal mean with three harmonics (red). (B) Means by day of the year (10-day bins) and fitted seasonal mean. (C) Seasonally adjusted series; the dashed line is the mean. Gaps correspond to missing days.}\label{fig:appseries}
\end{figure}

Figure~\ref{fig:appseries}(A) displays the daily series, which has a clear annual cycle, with higher wind speeds in the dry season, peaking in early September. The seasonal mean $m(t)$ was estimated by least squares regression of the daily means on $K=3$ harmonics of the annual cycle,
\[
\hat m(t)\triangleq\hat c_0+\sum_{k=1}^{K}\bigg[\hat a_k\cos\bigg(\frac{2\pi k\,d_t}{365.25}\bigg)+\hat b_k\sin\Big(\frac{2\pi k\,d_t}{365.25}\bigg)\bigg],
\]
where $d_t$ is the day of the year of day $t$, and the seasonally adjusted series is $x_t\triangleq\bar y\,y_t/\hat m(t)$, with $y_t$ the daily mean and $\bar y$ the mean of the observed $y_t$. The adjustment is multiplicative, so that positivity is preserved, and the factor $\bar y$ keeps the series in the original units. The fitted seasonal mean ranges from $0.79$ to $1.15$ m/s (Figure~\ref{fig:appseries}(B)) and explains about $9\%$ of the variance of the daily means. The adjusted series (Figure~\ref{fig:appseries}(C)) shows no visible seasonality, and its descriptive statistics are given in Table~\ref{tab:appdata}: the adjustment reduces the coefficient of variation from $0.378$ to $0.347$ and the skewness from $1.22$ to $0.81$. Throughout the section, the beta prime diffusion is fitted to $x_t$.

\begin{table}[!ht]
\centering
\small
\caption{Descriptive statistics of the daily mean wind speed at the station of Goi\^ania, 2021--2025: 1826 days, of which 1696 are observed (130 missing; longest run of missing days: 91), giving 1686 pairs of consecutive observations.}\label{tab:appdata}
\begin{tabular}{lcccccc}
\toprule
 & mean & s.d. & CV & skewness & min & max \\
\midrule
Original daily mean (m/s) & 0.906 & 0.342 & 0.378 & 1.222 & 0.171 & 2.704 \\
Deseasonalized (m/s) & 0.906 & 0.315 & 0.347 & 0.813 & 0.176 & 2.291 \\
\bottomrule
\end{tabular}
\end{table}

\paragraph{Reproducibility.} All computations were carried out in \texttt{R} \citep[version 4.6.0;][]{R}, and the test of the martingale difference hypothesis uses the function \texttt{dl.test} of the package \texttt{BTSR} (version 1.1.0; \citealp{BTSR}). The \texttt{R} code that reproduces the Monte Carlo study of Section~\ref{sec:mc} and all the figures, tables and numerical results of this section is available, together with the data file used in the analysis (the daily mean wind speed series) and the script that builds it from the raw INMET files, in the GitHub repository \url{https://github.com/guipumi/BetaPrimeDiffusions}, archived at Zenodo \citep{BPDcode}. The output of \texttt{sessionInfo()} is saved with the results.

\subsection{Estimation, inference and model checking}\label{sec:appproc}

The pre-processing steps (daily averaging, seasonal adjustment) are those of Section~\ref{sec:appdata}. The model is applied to the series $Z_t\triangleq X_t/(1+X_t)$ with $\Delta=1$, using only the pairs $(Z_{t-1},Z_t)$ of consecutive observed days. The estimating function is \eqref{eq:EF} with the optimal weight $a^\ast$ and $J=2$, so that the three parameters are estimated from the conditional moments of the first two eigenfunctions, and the estimating equation is solved by the Newton method on the logarithmic scale of $(\alpha,\beta,\sigma)$, with backtracking and starting values obtained from the maximum likelihood estimate of the marginal $\mathrm{Beta}$ law of $Z_t$ and from the lag-one autocorrelation of $Z_t$ (Algorithm~S2 in Section~S2 of the Supplementary Material). The estimates of $(\mu,\phi,\sigma)$ follow from $\mu=\alpha/(\beta-1)$ and $\phi=\beta-2$.

\paragraph{Identification.} The asymptotic results of Section~\ref{sec:est} rely on (H2) -- as a numerical check, the estimating equation is solved again from eight additional starting points, obtained by multiplying the estimates by log-normal factors on the logarithmic scale of $(\alpha,\beta,\sigma)$ (standard deviation $0.3$), discarding the spurious solutions with $\sigma\to\infty$ (for which $\bs G_n\to0$ because the autocorrelation vanishes). We also check that the estimates are in the interior of $\Theta$, with $\hat\alpha$ and $\hat\beta$ well above one, so that the boundaries are not attainable and the conditions of Theorem~\ref{thm:EF} are plausible.

\paragraph{Inference.} Standard errors and $95\%$ Wald intervals are computed from the plug-in estimator $n^{-1}\hat S_n^{-1}$ of Theorem~\ref{thm:EF}(ii) and, as a robustness check, from the sandwich estimator based on $\hat W_n$ and $\hat V_n$ of Theorem~\ref{thm:EF}(iii). The delta method gives the standard errors of $\mu$, $\phi$ and of functions of the parameters, such as $\sigma^2\Delta$, $\lambda_1$, the half-life $\ln(2)/\lambda_1$ of the autocorrelation and the lag-one autocorrelation $e^{-\lambda_1\Delta}$. The standard errors ignore the uncertainty of the seasonal adjustment, which is estimated in a first step.

\paragraph{Model checking.} Since the model has several implications beyond the moments used in the estimation, we assess it in three ways. First, graphically, by comparing the fitted and the empirical marginal law (histogram, QQ-plot and tail), the empirical autocorrelation function of $Z_t$ with $e^{-\hat\lambda_1h}$ and with a pointwise $90\%$ parametric bootstrap band (the $5\%$ and $95\%$ quantiles, at each lag, of the sample autocorrelations of $1000$ series simulated from the fitted model, with the same length and the same missing days as the data), and the empirical conditional mean and variance of $Z_t$ given $Z_{t-1}$, computed in decile bins of $Z_{t-1}$, with the fitted ones from the eigenfunction expansion. Second, through the standardized martingale residuals
\[
r_j\triangleq\frac{h_j(Z_{t-1},Z_t;\hat{\bs{\theta}}_n)}{[\Sigma_{jj}(Z_{t-1};\hat{\bs{\theta}}_n)]^{1/2}},\qquad j\in\{1,\cdots,4\},
\]
where $h_j$ is the function in Section~\ref{sec:est} and $\Sigma_{jj}$ the conditional variance of $h_j$ given $Z_{t-1}$. By \eqref{eq:mart}, under the model $\E(r_j|Z_{t-1},Z_{t-2},\cdots)=0$ for every $j$, so that the $r_j$ should have mean zero, standard deviation close to one and no relation with $Z_{t-1}$ or with the past. The residuals with $j\in\{1,2\}$ are those used in the estimation, whereas $j\in\{3,4\}$ provide out-of-sample checks of the higher-order moments. Third, the martingale difference hypothesis for each $r_j$ is tested with the test of \citet{dominguez}, which considers the entire past of the process and is therefore sensitive to the omission of lags (non-Markov behaviour) and to non-stationary means, as opposed to tests of stationarity which compare the marginal distribution along time. We use the bootstrap implementation \texttt{dl.test} of \texttt{BTSR} with 500 bootstrapped samples, and report the $p$-values of the Cram\'er--von Mises ($C_p$) and the Kolmogorov--Smirnov ($K_p$) statistics. The residuals depend on $\hat{\bs{\theta}}_n$, which is ignored by the test, so that the $p$-values are approximate, and probably conservative for $j\in\{1,2\}$; no correction for multiple testing is made.

\paragraph{Sensitivity.} The analysis is repeated without seasonal adjustment, with $K=2$ and $K=4$ harmonics, and for the preceding five years (2016--2020), with the seasonal mean estimated for that period. The results are reported in Section~S3 of the Supplementary Material.

\subsection{Results}\label{sec:appres}

Table~\ref{tab:appest} reports the estimates. The mean level is $\hat\mu=0.906$ m/s (standard error $0.013$), and the estimated precision is $\hat\phi=16.3$ ($0.77$), corresponding to $\hat\alpha=15.7$ and $\hat\beta=18.3$, both far from the boundary value one. The noise parameter is $\hat\sigma=0.214$ ($0.005$), that is, $\hat\sigma^2\Delta=0.046$ per day. The standard errors from $\hat S_n$ and from the sandwich estimator agree to within $10\%$, as expected from Theorem~\ref{thm:EF}. The estimated rate of decay of the autocorrelation is $\hat\lambda_1=0.78$ per day ($0.047$), a half-life of $0.89$ day (confidence interval $[0.78,0.99]$ days), and the lag-one autocorrelation of $Z_t$ is $e^{-\hat\lambda_1\Delta}=0.458$ ($0.021$): the persistence of the daily mean wind speed is short, of about one day. The estimated model implies, for the seasonally adjusted series, a coefficient of variation of $[(\hat\alpha+\hat\beta-1)/(\hat\alpha(\hat\beta-2))]^{1/2}=0.36$, in line with the observed $0.347$, and quantiles of the stationary law ($5\%$, $50\%$ and $95\%$: $0.479$, $0.854$ and $1.509$ m/s) close to the empirical ones ($0.473$, $0.862$ and $1.505$ m/s). The additional starting points led to the same root in all cases, with no other genuine root found.

\begin{table}[!ht]
\centering
\caption{Estimates for the deseasonalized daily mean wind speed (Goi\^ania, 2021--2025, $n=1686$ pairs, $\Delta=1$ day) from the optimal estimating function with $J=2$. s.e.: standard error from $n^{-1}\hat S_n^{-1}$ and from the sandwich estimator (parameters only); the lower block is obtained by the delta method from $n^{-1}\hat S_n^{-1}$.}\label{tab:appest}
\begin{tabular}{lcccc}
\toprule
parameter & estimate & s.e. ($\hat S_n$) & s.e. (sandwich) & 95\% CI ($\hat S_n$) \\
\midrule
$\mu$ & 0.9059 & 0.0128 & 0.0126 & [0.8808, 0.9311] \\
$\phi$ & 16.318 & 0.774 & 0.751 & [14.800, 17.836] \\
$\sigma$ & 0.2142 & 0.0053 & 0.0058 & [0.2038, 0.2245] \\
$\alpha=\mu(1+\phi)$ & 15.689 & 0.661 & 0.665 & [14.394, 16.984] \\
$\beta=\phi+2$ & 18.318 & 0.774 & 0.751 & [16.800, 19.836] \\
\midrule
$\sigma^2\Delta$ & 0.0459 & 0.0023 &    -- & [0.0414, 0.0503] \\
$\lambda_1$ & 0.780 & 0.047 &   -- & [0.688, 0.871] \\
half-life (days) & 0.889 & 0.053 &   -- & [0.784, 0.993] \\
$e^{-\lambda_1\Delta}$ & 0.458 & 0.021 &   -- & [0.417, 0.500] \\
\bottomrule
\end{tabular}
\end{table}

\begin{figure}[!ht]
\centering
\includegraphics[width=\textwidth]{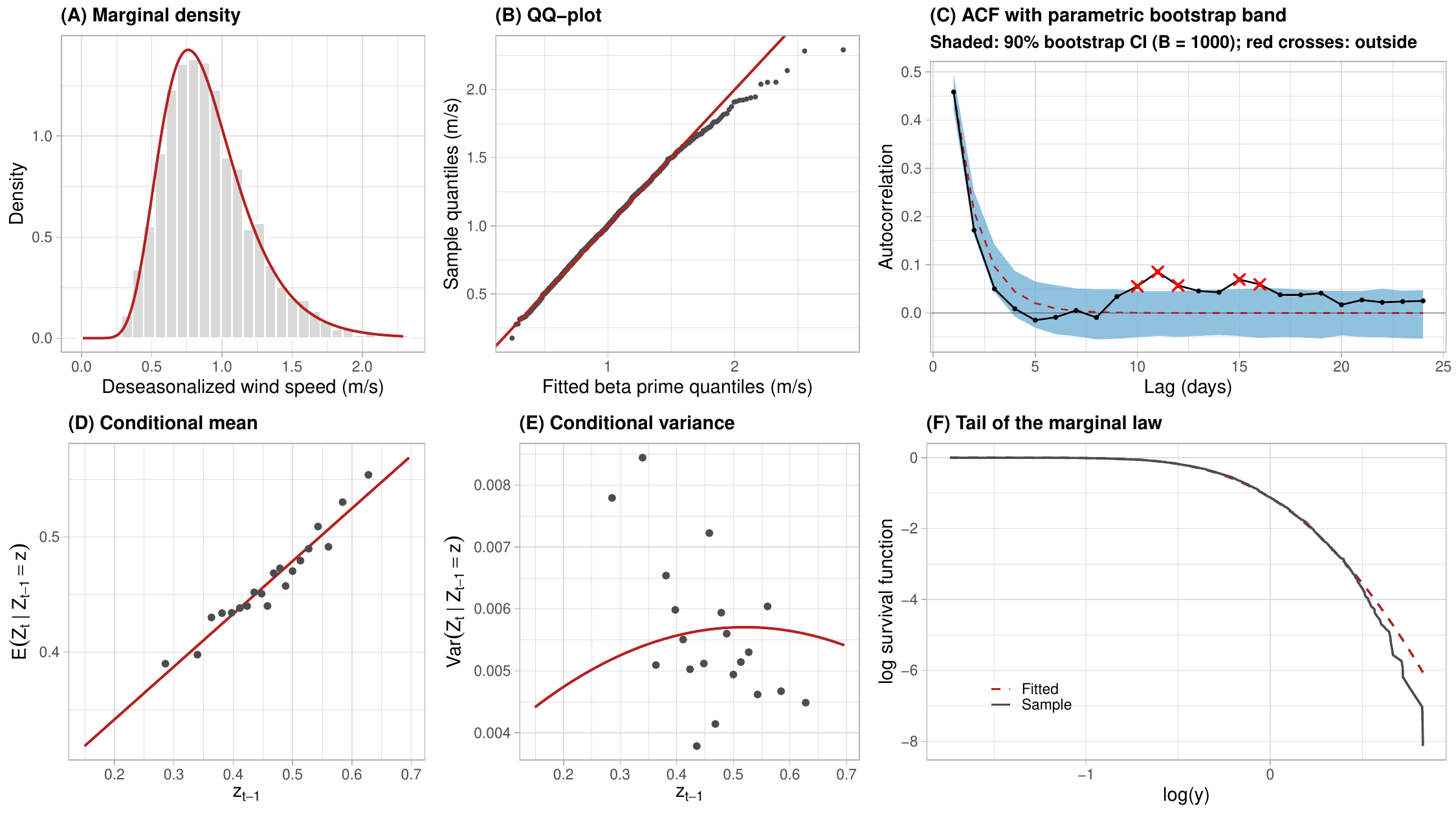}
\caption{Fit of the beta prime diffusion to the seasonally adjusted series. (A) Histogram and fitted marginal density. (B) QQ-plot against the fitted beta prime law. (C) Empirical autocorrelation of $Z_t=X_t/(1+X_t)$ (black), fitted $e^{-\hat\lambda_1h}$ (red dashed) and pointwise $90\%$ parametric bootstrap band based on $1000$ series simulated from the fitted model (shaded); lags outside the band are marked with red crosses. (D)--(E) Conditional mean and variance of $Z_t$ given $Z_{t-1}$ in decile bins (points) and fitted (red). (F) Empirical (solid) and fitted (dashed) log survival function of the marginal law.}\label{fig:appfit}
\end{figure}

Figure~\ref{fig:appfit} summarizes the fit. The fitted marginal density and the QQ-plot agree with the data except for a slight excess of the largest observations (panels A and B), and the fitted tail follows the empirical one (panel F). The empirical autocorrelation of $Z_t$ is $0.458$, $0.172$ and $0.050$ at lags one to three, to be compared with $0.458$, $0.210$ and $0.096$ for $e^{-\hat\lambda_1 h}$ (panel C). The sample autocorrelations at the first nine lags lie within the $90\%$ bootstrap band, which shows that the apparent faster decay is compatible with the sampling variability of the sample autocorrelation under the fitted model, and which is wider than the usual $\pm1.96/\sqrt{n}$ band at the first lags. At lags $10$--$24$ the sample autocorrelation is small but positive (at most $0.085$) and exceeds the upper limit of the band at $5$ of the $24$ lags (lags $10$--$12$ and $15$--$16$), and never falls below the lower one, whereas about $2.4$ exceedances are expected for a pointwise $90\%$ band; in the simulations, $5$ or more of the $24$ lags are outside the band for about $17\%$ of the series. Hence the fitted model reproduces the autocorrelation at the short lags that matter for the dynamics, and the exceedances at longer lags are mild and not unusual under the model, although they are all on the same side, which suggests, but does not establish, a weak persistent component not captured by the model. The empirical conditional mean is close to the linear function implied by the model, and the empirical conditional variance fluctuates around the fitted one, which is almost flat in the central range of $Z_{t-1}$ (panels D and E).

\begin{table}[!ht]
\centering
\small
\caption{Standardized martingale residuals $r_j=h_j/\Sigma_{jj}^{1/2}$ at $\hat{\bs{\theta}}_n$: sample mean, $t$-statistic for the null of zero mean, standard deviation and bootstrap $p$-values ($B=500$) of the Dom\'inguez--Lobato test of the martingale difference hypothesis. }\label{tab:appres}
\begin{tabular}{cccccc}
\toprule
$j$ & mean & $t$-statistic & s.d. & $C_p$ & $K_p$ \\
\midrule
1 & -0.002 & -0.07 & 1.001 & 0.044 & 0.050 \\
2 & -0.013 & -0.55 & 0.965 & 0.076 & 0.076 \\
3$^\ast$ & 0.054 & 2.25 & 0.978 & 0.240 & 0.316 \\
4$^\ast$ & 0.007 & 0.26 & 1.086 & 0.860 & 0.612 \\
\bottomrule
\multicolumn{6}{l}{$^\ast$moments not used in the estimation.}
\end{tabular}
\end{table}

Table~\ref{tab:appres} concerns the residuals. The residuals have mean close to zero ($|t|\le0.55$ for $j\in\{1,2\}$, and $t=2.25$ for $j=3$), standard deviation close to one and no relation with $Z_{t-1}$, and the moments of order three and four, which were not used in the estimation, are reproduced by the model. The autocorrelation of $r_1$ is within the bands (Ljung--Box test with ten lags, $p=0.46$), whereas $r_2$ has a small peak at lag three ($0.105$; Ljung--Box $p=0.0006$). In addition, the mean of $r_2$ varies with the month of the year (analysis of variance, $p<10^{-9}$), from $-0.29$ in December to $0.30$ in August, being positive from May to September: the multiplicative adjustment removes the seasonality of the mean level but not completely that of the conditional variance, which is larger than the model predicts in the middle of the year. The test of \citet{dominguez} does not reject the martingale difference hypothesis at the $5\%$ level for $r_2$, $r_3$ and $r_4$ ($p$-values between $0.076$ and $0.86$), but the $p$-values for $r_1$ are borderline ($0.044$ for $C_p$ and $0.050$ for $K_p$). Together with the weak positive autocorrelation at the longer lags noted above, which is however not unusual under the fitted model, this points to a possible small departure from the Markov property, which is to be expected for daily averages of a continuous record, and to a residual seasonality in the variability. There is thus no strong evidence against the model for these data, but also no evidence that it is exactly right.

The sensitivity analysis, reported in Section~S3 of the Supplementary Material (Table~S1), shows that the estimates are stable with respect to the number of harmonics, that the martingale difference hypothesis is rejected for some of the residuals when no seasonal adjustment is made, and that both the estimates and the test results change for the preceding five years, so that the adequacy of the model depends on the period considered.

\subsubsection*{Declaration of generative AI and AI-assisted technologies in the manuscript preparation process}
During the preparation of this work the author used Claude (Anthropic) to assist with drafting and editing parts of the text, checking the consistency of the mathematical derivations and notation, searching for and organizing the literature, and writing and testing the code used in the numerical illustrations, the Monte Carlo study, the application and the reproducibility scripts. After using this tool, the author reviewed and edited the content as needed and takes full responsibility for the content of the published article.

\subsubsection*{Acknowledgments}
\noindent\textbf{Funding:} This work was supported by the Conselho Nacional de Desenvolvimento Cient\'ifico e Tecnol\'ogico (CNPq), Brazil [grant number 303281/2025-1]. The funding source had no involvement in the study design, in the collection, analysis and interpretation of data, in the writing of the report or in the decision to submit the article for publication.

\bibliographystyle{plainnat}
\bibliography{bib_SPA}

@book{Johnson1995,
  author    = {Johnson, N. L. and Kotz, S. and Balakrishnan, N.},
  title     = {Continuous Univariate Distributions},
  volume    = {2},
  edition   = {2},
  publisher = {Wiley},
  address   = {New York},
  year      = {1995}
}

@article{Bourguignon2021,
  author  = {Bourguignon, M. and Santos-Neto, M. and de Castro, M.},
  title   = {A new regression model for positive random variables with skewed and long tail},
  journal = {METRON},
  volume  = {79},
  pages   = {33--55},
  year    = {2021},
  doi     = {10.1007/s40300-021-00203-y}
}

@article{Leao2021,
  author  = {Le{\~a}o, J. and Bourguignon, M. and Saulo, H. and Santos-Neto, M. and Calsavara, V.},
  title   = {The negative binomial beta prime regression model with cure rate: application with a melanoma dataset},
  journal = {J. Stat. Theory Pract.},
  volume  = {15},
  number  = {3},
  pages   = {63},
  year    = {2021},
  doi     = {10.1007/s42519-021-00195-y}
}

@article{Santos2024,
  author  = {Santos, K. H. and Cribari-Neto, F.},
  title   = {A varying precision beta prime autoregressive moving average model with application to water flow data},
  journal = {Environmetrics},
  volume  = {35},
  number  = {8},
  pages   = {e2886},
  year    = {2024},
  doi     = {10.1002/env.2886}
}

@misc{Aknouche2025,
  author       = {Aknouche, A. and Almohaimeed, B. and Dimitrakopoulos, S.},
  title        = {A beta prime {ARMA} model for positive time series},
  howpublished = {Preprint, MPRA Paper No.~123873, University Library of Munich},
  year         = {2025},
  url          = {https://mpra.ub.uni-muenchen.de/123873/}
}

@article{Cox1985,
  author  = {Cox, J. C. and Ingersoll, J. E. and Ross, S. A.},
  title   = {A theory of the term structure of interest rates},
  journal = {Econometrica},
  volume  = {53},
  pages   = {385--407},
  year    = {1985},
  doi     = {10.2307/1911242}
}

@article{Bibby2005,
  author  = {Bibby, B. M. and Skovgaard, I. M. and S{\o}rensen, M.},
  title   = {Diffusion-type models with given marginal distribution and autocorrelation function},
  journal = {Bernoulli},
  volume  = {11},
  number  = {2},
  pages   = {191--220},
  year    = {2005},
  doi     = {10.3150/bj/1116340291}
}

@article{Forman2008,
  author  = {Forman, J. L. and S{\o}rensen, M.},
  title   = {The {Pearson} diffusions: a class of statistically tractable diffusion processes},
  journal = {Scand. J. Stat.},
  volume  = {35},
  pages   = {438--465},
  year    = {2008},
  doi     = {10.1111/j.1467-9469.2007.00592.x}
}

@book{Karlin1981,
  author    = {Karlin, S. and Taylor, H. W.},
  title     = {A Second Course in Stochastic Processes},
  publisher = {Academic Press},
  address   = {New York},
  year      = {1981}
}

@book{Ethier1986,
  author    = {Ethier, S. N. and Kurtz, T. G.},
  title     = {Markov Processes: Characterization and Convergence},
  publisher = {Wiley},
  address   = {New York},
  year      = {1986}
}

@article{Delbaen2002,
  author  = {Delbaen, F. and Shirakawa, H.},
  title   = {An interest rate model with upper and lower bounds},
  journal = {Asia-Pac. Financ. Mark.},
  volume  = {9},
  pages   = {191--209},
  year    = {2002},
  doi     = {10.1023/A:1024125430287}
}

@article{Gourieroux2006,
  author  = {Gouri{\'e}roux, C. and Jasiak, J.},
  title   = {Multivariate {Jacobi} process with application to smooth transitions},
  journal = {J. Econom.},
  volume  = {131},
  number  = {1--2},
  pages   = {475--505},
  year    = {2006},
  doi     = {10.1016/j.jeconom.2005.01.014}
}

@article{Larsen2007,
  author  = {Larsen, K. S. and S{\o}rensen, M.},
  title   = {Diffusion models for exchange rates in a target zone},
  journal = {Math. Finance},
  volume  = {17},
  number  = {2},
  pages   = {285--306},
  year    = {2007},
  doi     = {10.1111/j.1467-9965.2006.00304.x}
}

@article{Ackerer2018,
  author  = {Ackerer, D. and Filipovi{\'c}, D. and Pulido, S.},
  title   = {The {Jacobi} stochastic volatility model},
  journal = {Finance Stoch.},
  volume  = {22},
  number  = {3},
  pages   = {667--700},
  year    = {2018},
  doi     = {10.1007/s00780-018-0364-8}
}

@article{Larsson2026,
  author  = {Larsson, K.},
  title   = {Kumaraswamy diffusion processes},
  journal = {Stoch. Environ. Res. Risk Assess.},
  volume  = {40},
  pages   = {245},
  year    = {2026},
  doi     = {10.1007/s00477-026-03380-2}
}

@article{KesslerSorensen1999,
  author  = {Kessler, M. and S{\o}rensen, M.},
  title   = {Estimating equations based on eigenfunctions for a discretely observed diffusion process},
  journal = {Bernoulli},
  volume  = {5},
  number  = {2},
  pages   = {299--314},
  year    = {1999}
}

@incollection{Sorensen2012,
  author    = {S{\o}rensen, M.},
  title     = {Estimating functions for diffusion-type processes},
  booktitle = {Statistical Methods for Stochastic Differential Equations},
  editor    = {Kessler, M. and Lindner, A. and S{\o}rensen, M.},
  publisher = {Chapman \& Hall/CRC},
  year      = {2012},
  pages     = {1--108}
}

@book{Szego1975,
  author    = {Szeg{\"o}, G.},
  title     = {Orthogonal Polynomials},
  edition   = {4},
  publisher = {American Mathematical Society},
  address   = {Providence, Rhode Island},
  year      = {1975}
}

@book{GR2015,
  author    = {Gradshteyn, I. S. and Ryzhik, I. M.},
  title     = {Table of Integrals, Series, and Products},
  edition   = {8},
  publisher = {Academic Press},
  year      = {2015}
}

@article{szehr,
  author  = {Szehr, O. and Zarouf, R.},
  title   = {On the asymptotic behavior of {J}acobi polynomials with first varying parameter},
  journal = {J. Approx. Theory},
  volume  = {277},
  pages   = {105702},
  year    = {2022},
  doi     = {10.1016/j.jat.2022.105702}
}

@book{koepf1998,
  author    = {Koepf, W.},
  title     = {Hypergeometric Summation: An Algorithmic Approach to Summation and Special Function Identities},
  series    = {Advanced Lectures in Mathematics},
  publisher = {Vieweg},
  address   = {Braunschweig/Wiesbaden},
  year      = {1998}
}

@article{Yamada1971,
  author  = {Yamada, T. and Watanabe, S.},
  title   = {On the uniqueness of solutions of stochastic differential equations},
  journal = {J. Math. Kyoto Univ.},
  volume  = {11},
  pages   = {155--167},
  year    = {1971}
}

@book{Oksendal2003,
  author    = {{\O}ksendal, B.},
  title     = {Stochastic Differential Equations: An Introduction with Applications},
  edition   = {6},
  publisher = {Springer},
  address   = {Berlin},
  year      = {2003}
}

@article{dominguez,
  author  = {Dom{\'\i}nguez, M. A. and Lobato, I. N.},
  title   = {Testing the martingale difference hypothesis},
  journal = {Econom. Rev.},
  volume  = {22},
  number  = {4},
  pages   = {351--377},
  year    = {2003},
  doi     = {10.1081/ETC-120025895}
}

@manual{R,
  title        = {R: A Language and Environment for Statistical Computing},
  author       = {{R Core Team}},
  organization = {R Foundation for Statistical Computing},
  address      = {Vienna, Austria},
  year         = {2026},
  url          = {https://www.R-project.org/}
}

@manual{BTSR,
  title  = {{BTSR}: Bounded Time Series Regression},
  author = {Prass, T. S. and Pumi, G.},
  year   = {2026},
  note   = {R package version 1.1.0},
  url    = {https://CRAN.R-project.org/package=BTSR}
}

@book{HallHeyde1980,
  author    = {Hall, P. and Heyde, C. C.},
  title     = {Martingale Limit Theory and Its Application},
  publisher = {Academic Press},
  address   = {New York},
  year      = {1980}
}

@misc{INMET,
  author       = {{Instituto Nacional de Meteorologia (INMET)}},
  title        = {Dados meteorol{\'o}gicos das esta{\c c}{\~o}es de superf{\'\i}cie},
  howpublished = {\url{https://portal.inmet.gov.br/}},
  note         = {Accessed November 2026}
}

@misc{BPDcode,
  author       = {Pumi, G.},
  title        = {Diffusions on the positive half-line with beta prime invariant law: code and data [software]},
  howpublished = {Zenodo},
  year         = {2026},
  note         = {\doi{10.5281/zenodo.24769071}},
  doi          = {10.5281/zenodo.24769071}
}

\appendix
\setcounter{equation}{0}\renewcommand{\theequation}{A.\arabic{equation}}

\section{Proofs}\label{app:proofs}

This appendix contains the proofs of all the results stated in the paper as well as some technical lemmas.

\subsection{Proofs of the results of Section~\ref{sec:diff}}

\begin{proof}[Proof of Lemma~\ref{lem:transf}]
The SDE and the expressions for $\mu_\zeta$ and $\Sigma_\zeta$ follow directly from It\^o's formula. The endpoints $\ell,r$ of $I$ are the limits of $\Phi(z)$ as $z\downarrow0$ or $z\uparrow1$ (in either order since $\Phi$ is monotone). Because $\Phi$ is a homeomorphism of $(0,1)$ onto $I$, $\zeta_t$ reaches $\ell$ or $r$ (or explodes, if one of them is infinite) in finite time if and only if $Z_t$ reaches $0$ or $1$, which is excluded by \eqref{eq:cond}. Since $\Phi$ is a $C^2$ diffeomorphism, so is $\Phi^{-1}$, hence $P_n=Q_n\circ\Phi^{-1}$ is twice continuously differentiable and the chain rule gives $\mathcal L_\zeta P_n=(\mathcal L_ZQ_n)\circ\Phi^{-1}=-\lambda_nP_n$. The statements on the invariant distribution and on $p_\zeta$ follow from the change of variables formula.
\end{proof}

\begin{proof}[Proof of Theorem~\ref{thm:BP}]
The SDE \eqref{eq:SDE_Y}, the unattainability of the boundaries, the identification of $(V_n,-\lambda_n)$ as eigenpairs and the invariant and limiting distributions follow from Lemma~\ref{lem:transf} with $\Phi(z)=z/(1-z)$. From $\psi_0=\alpha$, $\psi_1=\beta$ and \eqref{eq:kappa_theta}, \eqref{eq:lambda} we get $\lambda_n=\frac{\sigma^2}{2}(\alpha+\beta)n+\frac{\sigma^2}{2}n(n-1)=\frac{\sigma^2}{2}n(n+\alpha+\beta-1)$. Uniqueness of the invariant distribution is inherited from $Z_t$ through the homeomorphism $\Phi$. For the transition density, the Jacobian formula gives
\[
p_Y(y,\Delta;y_0)=p_Z\Big(\tfrac{y}{1+y},\Delta;\tfrac{y_0}{1+y_0}\Big)\,(1+y)^{-2}.
\]
Inserting \eqref{eq:pZ}, using $f_Z(y/(1+y))(1+y)^{-2}=f_Y(y)$ (see Section~\ref{sec:prelim}) and the definition of $V_n$, \eqref{eq:pY} follows.

For the moments, fix $0<m<\beta$. Multiplying \eqref{eq:pY} by $y^m$ and integrating term by term we obtain
\[
M^Y_m(\Delta;y_0)=\sum_{n=0}^\infty d_n\,e^{-\lambda_n\Delta}V_n(y_0)\,H_{m,n},\qquad H_{m,n}=\int_0^\infty y^mV_n(y)f_Y(y)\,dy.
\]
The interchange of sum and integral is justified by dominated convergence since $|V_n|\le\sup_{[0,1]}\big\{|Q_n|\big\}$, which grows at most polynomially in $n$, so that
\[
\sum_{n=0}^\infty d_ne^{-\lambda_n\Delta}|V_n(y_0)|\int_0^\infty y^m|V_n(y)|f_Y(y)\,dy\le \E(Y^m)\sum_{n=0}^\infty d_ne^{-\lambda_n\Delta}\sup_{[0,1]}\big\{|Q_n|\big\}^2<\infty,
\]
where $\E(Y^m)<\infty$ because $m<\beta$. To compute $H_{m,n}$, write $V_n(y)=\sum_{k=0}^nq_k^n\,(y/(1+y))^k$. If $Y\sim\mathrm{BP}(\alpha,\beta)$ then $Z=Y/(1+Y)\sim\mathrm{Beta}(\alpha,\beta)$ and $Y^m\big(Y/(1+Y)\big)^k=Z^{m+k}(1-Z)^{-m}$, hence
\[
\int_0^\infty y^m\Big(\frac{y}{1+y}\Big)^kf_Y(y)\,dy=\E\big(Z^{m+k}(1-Z)^{-m}\big)=\frac{B(\alpha+m+k,\beta-m)}{B(\alpha,\beta)},
\]
which is finite precisely when $m<\beta$. Summing over $k$ gives $H_{m,n}$ in \eqref{eq:MY}.
\end{proof}

\subsection{Proofs of the results of Section~\ref{sec:meanpar}}

\begin{proof}[Proof of Proposition~\ref{prop:meanpar}]
Everything follows from Theorem~\ref{thm:BP} and the substitution \eqref{eq:reparam}, using $\alpha+\beta=(1+\mu)(1+\phi)+1$, $\alpha+\beta-1=(1+\mu)(1+\phi)$ and $\beta-2=\phi$. The conditions $\alpha\ge1$ and $\beta\ge1$ reduce to $\mu(1+\phi)\ge1$, since $\beta=\phi+2>1$ holds automatically. For the moments, we show that $H_{m,n}$ in \eqref{eq:MY} equals $\E(Y^m)\,{}_3F_2(-n,\,n+\alpha+\beta-1,\,\alpha+m;\,\alpha,\,\alpha+\beta;\,1)$. Indeed,
\[
B(\alpha+m+k,\beta-m)=\frac{\Gamma(\alpha+m+k)\Gamma(\beta-m)}{\Gamma(\alpha+\beta+k)}=B(\alpha+m,\beta-m)\,\frac{(\alpha+m)_k}{(\alpha+\beta)_k},
\]
and inserting this into $H_{m,n}=B(\alpha,\beta)^{-1}\sum_kq_k^nB(\alpha+m+k,\beta-m)$, with $q^n_k$ given by \eqref{eq:Qn}, gives
\[
H_{m,n}=\E(Y^m)\sum_{k=0}^n\frac{(-n)_k\,(n+\alpha+\beta-1)_k\,(\alpha+m)_k}{(\alpha)_k\,(\alpha+\beta)_k\,k!}.
\]
Finally $\alpha+\beta=\mu(1+\phi)+\phi+2$, which is the second lower parameter in \eqref{eq:MY_mu}.
\end{proof}

\subsection{Proofs of the results of Section~\ref{sec:props}}

\begin{proof}[Proof of Proposition~\ref{prop:stat}]
(a) The first claim follows from the Markov property and uniqueness of the invariant distribution. The moments of $\mathrm{BP}(\alpha,\beta)$ are given in Section~\ref{sec:prelim}, the variance being finite if and only if $\beta>2$. (b) $p_Y(y,\Delta;y_0)/f_Y(y)=\sum_{n\ge0}d_ne^{-\lambda_n\Delta}V_n(y_0)V_n(y)$ by \eqref{eq:pY} and, by \eqref{eq:orth}, $\{\sqrt{d_n}\,V_n\}_{n\ge0}$ is an orthonormal basis of $L^2(f_Y)$ (polynomials are dense in $L^2$ of the beta law and $\Phi$ is a bijection, so the same holds for the transformed functions). The $n=0$ term equals one, and Parseval's identity gives the stated equality. Since $\lambda_n$ increases with $n$, the series is dominated by its first term. (c) A one-dimensional diffusion with unattainable boundaries is reversible with respect to its invariant (speed) measure \citep{Karlin1981}, and the ergodic theorem for stationary, irreducible Markov processes with a unique invariant law yields the last claim.
\end{proof}

\begin{proof}[Proof of Proposition~\ref{prop:acf}]
Observe that $\E(Y_0Y_h)=\E\big(Y_0\,\E(Y_h| Y_0)\big)=\E\big(Y_0\,M^Y_1(h;Y_0)\big)$, by the Markov property and the tower property, where $Y_0\sim f_Y$. In the language of the previous proof, the identity function $y\mapsto y$ belongs to $L^2(f_Y)$ because $\beta>2$, its Fourier coefficients with respect to the orthonormal basis $\{\sqrt{d_n}V_n\}$ are $\sqrt{d_n}\int_0^\infty yV_n(y)f_Y(y)dy=\sqrt{d_n}H_{1,n}=c_n$, and the transition operator $g\mapsto\E(g(Y_h)| Y_0=\cdot\,)$ acts on the $n$-th basis element as multiplication by $e^{-\lambda_nh}$. Hence $\E(Y_0Y_h)=\sum_{n\ge0}c_n^2e^{-\lambda_nh}$. The term $n=0$ is $c_0^2=H_{1,0}^2=\E(Y)^2$, which gives the first formula in \eqref{eq:acf}. For $h=0$, Parseval's identity gives $\sum_{n\ge1}c_n^2=\E(Y^2)-\E(Y)^2=\mathrm{Var}(Y)$. The expression of $H_{1,n}$ was obtained in the proof of Proposition~\ref{prop:meanpar}. For $n=1$, ${}_3F_2(-1,\alpha+\beta,\alpha+1;\alpha,\alpha+\beta;1)=1-\frac{\alpha+1}{\alpha}=-\frac1\alpha$, so $H_{1,1}=-1/(\beta-1)$, and $d_1=\alpha(\alpha+\beta+1)/\beta$ from \eqref{eq:dn}. Dividing $c_1^2=d_1H_{1,1}^2=\alpha(\alpha+\beta+1)/[\beta(\beta-1)^2]$ by $\mathrm{Var}(Y)$ gives \eqref{eq:w1}.
\end{proof}

\subsection{Proofs of the results of Section~\ref{sec:est}}

\begin{proof}[Proof of \eqref{eq:mart}]
For $\bs{\theta}\in\Theta$ we have $\alpha,\beta>1$. We show that $\E_{\bs{\theta}}\big(Q_j(Z_{t+\Delta};\alpha,\beta)|\F_t\big)=e^{-\lambda_j\Delta}\,Q_j(Z_t;\alpha,\beta)$ for every integer $j\ge0$ and $\Delta>0$, where $\F_t$ is the natural filtration of the Jacobi diffusion \eqref{eq:jacobi}; \eqref{eq:mart} is the case $V_j=Q_j$, $t=(i-1)\Delta$. 	Observe that $\E_{\bs{\theta}}\big(Q_j(Z_{t+\Delta};\alpha,\beta)|\F_t\big)=\int_0^1Q_j(z;\alpha,\beta)\,p_Z(z,\Delta;Z_t)\,dz$, by the Markov property and the time homogeneity of $Z_t$, where $p_Z$ is the transition density \eqref{eq:pZ} with $(\psi_0,\psi_1)=(\alpha,\beta)$. Writing \[p_Z(z,\Delta;z_0)=f_Z(z)\sum_{n\ge0}e^{-\lambda_n\Delta}d_n\,Q_n(z;\alpha,\beta)Q_n(z_0;\alpha,\beta)\] and integrating term by term (which is allowed because, for $\Delta>0$, the series converges in $L^2(f_Z)$: its coefficients decay like $e^{-\lambda_n\Delta}$, whereas $d_n$ and $\sup_{z\in[0,1]}\{|Q_n(z;\alpha,\beta)|\}$ grow at most polynomially in $n$), the orthogonality relation $\int_0^1Q_j(z;\alpha,\beta)Q_n(z;\alpha,\beta)f_Z(z)\,dz=\delta_{jn}/d_n$ gives
\[
\int_0^1Q_j(z;\alpha,\beta)\,p_Z(z,\Delta;z_0)\,dz=\sum_{n\ge0}e^{-\lambda_n\Delta}\,d_n\,Q_n(z_0;\alpha,\beta)\,\frac{\delta_{jn}}{d_n}=e^{-\lambda_j\Delta}\,Q_j(z_0;\alpha,\beta),
\]
and the result follows by taking $z_0=Z_t$.
\end{proof}

\begin{lema}\label{lem:Sigma}
For every $\bs{\theta}\in\Theta$ the entries of $\Sigma(z;\bs{\theta})$ are polynomials in $z$ whose coefficients are continuous functions of $\bs{\theta}$, and $\Sigma(z;\bs{\theta})$ is positive definite for all $z\in[0,1]$. Consequently, for every compact set $K\subset\Theta$, $\inf_{z\in[0,1],\,\bs{\theta}\in K}\{\lambda_{\min}(\Sigma(z;\bs{\theta}))\}>0$, where $\lambda_{\min}$ denotes the smallest eigenvalue, and $a^\ast$ and $\partial_{\bs{\theta}}a^\ast$ are bounded on $[0,1]\times K$.
\end{lema}

\begin{proof}[Proof of Lemma~\ref{lem:Sigma}]
The entries $\Sigma_{jl}(z;\bs{\theta})=\big(e^{\Delta\mathcal{A}}(V_jV_l)\big)(z)-e^{-(\lambda_j+\lambda_l)\Delta}V_j(z;\bs{\theta})V_l(z;\bs{\theta})$ are polynomials in $z$ by the invariance of the polynomials under $\mathcal{A}$, with coefficients that are smooth functions of $\bs{\theta}$ (they are built from the exponential of a finite matrix whose entries are polynomials in $\bs{\theta}$ and from the coefficients $q^j_k$ in \eqref{eq:Qn}). Hence $\Sigma$ is continuous on $[0,1]\times\Theta$. Fix $\bs{\theta}\in\Theta$ and $\bs{c}\in\R^J$. We have $\bs{c}^\top\Sigma(z;\bs{\theta})\bs{c}=\var_{\bs{\theta}}\big(P_{\bs{c}}(Z_1)| Z_0=z\big)$ with $P_{\bs{c}}\triangleq\sum_{j=1}^Jc_jV_j(\cdot\,;\bs{\theta})$, a polynomial of degree equal to the largest $j$ with $c_j\ne0$ (as $V_j(\cdot\,;\bs{\theta})$ has exact degree $j$), so $P_{\bs{c}}$ is constant if and only if $\bs{c}=\bs{0}$. For $z\in(0,1)$ the transition law has a density that is positive on $(0,1)$, hence $\bs{c}^\top\Sigma(z;\bs{\theta})\bs{c}=0$ forces $P_{\bs{c}}$ to be constant and thus $\bs{c}=\bs{0}$. For $z\in\{0,1\}$, consider the function $\rho(y;z_0)=f_Z(y)\sum_{n\ge0}d_n\,e^{-\lambda_n\Delta}\,Q_n(y;\alpha,\beta)\,Q_n(z_0;\alpha,\beta)$, $(y,z_0)\in[0,1]^2$, which equals $p_Z(y,\Delta;z_0)$ for $z_0\in(0,1)$ by \eqref{eq:pZ}. Since $\lambda_n\ge\sigma^2n^2/2$, while $d_n$ and $\sup_{y\in[0,1]}\{|Q_n(y;\alpha,\beta)|\}$ grow at most polynomially in $n$ (for the latter see \citealt[Theorem~7.32.1]{Szego1975}, applied to $Q_n(y;\alpha,\beta)=P^{(\alpha-1,\beta-1)}_n(1-2y)/P^{(\alpha-1,\beta-1)}_n(1)$), the series converges uniformly in $(y,z_0)\in[0,1]^2$, and $f_Z$ is continuous and bounded on $[0,1]$ because $\alpha,\beta>1$. Hence $\rho$ is continuous on the compact set $[0,1]^2$, and so $\rho(\cdot\,;z_0)\to\rho(\cdot\,;0)$ uniformly on $[0,1]$ as $z_0\downarrow0$. Because $\rho(\cdot\,;z_0)$ is a probability density for $z_0\in(0,1)$, we get that $\rho(y;0)\ge0$ for every $y$ and, by the uniform convergence on the bounded interval $[0,1]$, $\int_0^1\rho(y;0)\,dy=\lim_{z_0\downarrow0}\int_0^1\rho(y;z_0)\,dy=1$, so $\rho(\cdot\,;0)$ is a probability density. The same argument applies to $z_0=1$. Moreover, for every polynomial $g$, $\int_0^1g(y)\rho(y;z_0)\,dy=(e^{\Delta\mathcal{A}}g)(z_0)$ for $z_0\in(0,1)$, and both sides are continuous in $z_0\in[0,1]$, so the identity holds at $z_0\in\{0,1\}$. Therefore $\bs{c}^\top\Sigma(z_0;\bs{\theta})\bs{c}$ is the variance of $P_{\bs{c}}$ under the density $\rho(\cdot\,;z_0)$ for $z_0\in\{0,1\}$, which vanishes only if $P_{\bs{c}}$ is constant, that is, if $\bs{c}=\bs{0}$. Finally, $\lambda_{\min}(\Sigma(z;\bs{\theta}))$ is continuous and positive on the compact set $[0,1]\times K$, hence bounded away from zero, and the boundedness of $a^\ast=B^\top\Sigma^{-1}$ and of $\partial_{\bs{\theta}}a^\ast$ follows because their entries are smooth functions of the entries of $B$, $\Sigma$ and of their derivatives, which are continuous on $[0,1]\times K$.
\end{proof}

\begin{lema}\label{lem:S}
If $J\ge2$, the matrix $S(\bs{\theta})$ is positive definite for every $\bs{\theta}\in\Theta$.
\end{lema}

\begin{proof}[Proof of Lemma~\ref{lem:S}]
Fix $\bs{\theta}\in\Theta$. For $\bs{c}\in\R^3$,
\[
\bs{c}^\top S(\bs{\theta})\bs{c}=\E_{\bs{\theta}}\big((B(Z_0;\bs{\theta})\bs{c})^\top\Sigma(Z_0;\bs{\theta})^{-1}B(Z_0;\bs{\theta})\bs{c}\big),
\]
and $\Sigma^{-1}$ is positive definite by Lemma~\ref{lem:Sigma}. Hence $\bs{c}^\top S(\bs{\theta})\bs{c}=0$ only if $B(Z_0;\bs{\theta})\bs{c}=\bs{0}$ almost surely. Since $z\mapsto B(z;\bs{\theta})\bs{c}$ is a polynomial vector and the $\mathrm{Beta}(\alpha,\beta)$ law has full support in $(0,1)$, this is equivalent to $B(z;\bs{\theta})\bs{c}=\bs{0}$ for all $z\in(0,1)$. It therefore suffices to show that this last condition implies $\bs{c}=\bs{0}$. To do that, for $\bs{\theta}'\in\Theta$ let $F_j(z;\bs{\theta},\bs{\theta}')=\E_{\bs{\theta}'}\big(V_j(Z_1;\bs{\theta})| Z_0=z\big)$, the conditional mean, under the parameter $\bs{\theta}'$, of the polynomial $V_j(\cdot\,;\bs{\theta})$ with $\bs{\theta}$ held fixed. By \eqref{eq:mart}, $F_j(z;\bs{\theta},\bs{\theta})=e^{-\lambda_j(\bs{\theta})\Delta}V_j(z;\bs{\theta})$ for all $\bs{\theta}$. Differentiating this identity in the direction $\bs{c}$ gives $\partial_{\bs{\theta}}F_j\,\bs{c}+\partial_{\bs{\theta}'}F_j\,\bs{c}=\partial_{\bs{\theta}}\big(e^{-\lambda_j(\bs{\theta})\Delta}V_j(z;\bs{\theta})\big)\bs{c}$, where the derivatives of $F_j$ are evaluated at $\bs{\theta}'=\bs{\theta}$. On the other hand, by the definition of $B$ and since $\partial_{\bs{\theta}}F_j(z;\bs{\theta},\bs{\theta}')\big|_{\bs{\theta}'=\bs{\theta}}=\E_{\bs{\theta}}\big(\partial_{\bs{\theta}}V_j(Z_1;\bs{\theta})| Z_0=z\big)$, we have $\big(B(z;\bs{\theta})\bs{c}\big)_j=\partial_{\bs{\theta}}F_j(z;\bs{\theta},\bs{\theta}')\,\bs{c}-\partial_{\bs{\theta}}\big(e^{-\lambda_j(\bs{\theta})\Delta}V_j(z;\bs{\theta})\big)\bs{c}$. Hence,
\begin{equation}\label{lowlu}
\big(B(z;\bs{\theta})\bs{c}\big)_j=-\partial_{\bs{\theta}'}F_j(z;\bs{\theta},\bs{\theta}')\,\bs{c}\,\Big|_{\bs{\theta}'=\bs{\theta}},
\end{equation}
that is, $B\bs{c}$ is minus the derivative in the direction $\bs{c}$ of the conditional mean of the fixed polynomial $V_j(\cdot\,;\bs{\theta})$ with respect to the parameter of the law.
Suppose now that $B(z;\bs{\theta})\bs{c}=\bs{0}$ for all $z\in(0,1)$. For $J\geq2$, $\big\{1,V_1(\cdot\,;\bs{\theta}),V_2(\cdot\,;\bs{\theta})\big\}$ span the polynomials of degree at most two, so by \eqref{lowlu} the derivatives in the direction $\bs{c}$ of $\E_{\bs{\theta}'}(Z_1| Z_0=z)$ and of $\E_{\bs{\theta}'}(Z_1^2| Z_0=z)$ with respect to $\bs{\theta}'$ vanish for all $z\in(0,1)$. Now, by \eqref{eq:genmon}, $\E_{\bs{\theta}'}(Z_1| Z_0=z)=m+(z-m)e^{-\lambda_1\Delta}$ with $m=\alpha/(\alpha+\beta)$ and $\lambda_1=\sigma^2(\alpha+\beta)/2$, and the coefficient of $z^2$ in $\E_{\bs{\theta}'}(Z_1^2| Z_0=z)$ is $e^{-\lambda_2\Delta}$ with $\lambda_2=\sigma^2(\alpha+\beta+1)$, all evaluated at $\bs{\theta}'$. Hence the derivatives of $\lambda_1$ and of $\lambda_2$ in the direction $\bs{c}$ vanish and, since the constant term is $m(1-e^{-\lambda_1\Delta})$ with $1-e^{-\lambda_1\Delta}>0$, so does the derivative of $m$. The map $(\alpha,\beta,\sigma)\mapsto(m,\lambda_1,\lambda_2)$ has the smooth inverse $\sigma^2=\lambda_2-2\lambda_1$, $\alpha+\beta=2\lambda_1/\sigma^2$, $\alpha=m(\alpha+\beta)$ and $\beta=(1-m)(\alpha+\beta)$ on $\{0<m<1,\ \lambda_2>2\lambda_1>0\}$, and $(\mu,\phi,\sigma)\mapsto(\alpha,\beta,\sigma)$ is a diffeomorphism. Hence the Jacobian matrix of $\bs{\theta}\mapsto(m,\lambda_1,\lambda_2)$ is invertible, and the vanishing of the three directional derivatives forces $\bs{c}=\bs{0}$.
\end{proof}

\begin{proof}[Proof of Theorem~\ref{thm:EF}]
	The proof consists of checking the conditions of Theorems~1.5 and~1.6 in \cite{Sorensen2012}, applied to the function $\bs{g}^\ast(z_0,z_1;\bs{\theta})=a^\ast(z_0;\bs{\theta})\,\bs{h}(z_0,z_1;\bs{\theta})$ with $p=3$, state space $D=(0,1)$, $r=2$ and $Q=Q_{\bs{\theta}_0}$, where $Q_{\bs{\theta}_0}(dx,dy)=\mu_{\bs{\theta}_0}(x)\,p_Z(y,\Delta;x)\,dx\,dy$ is the joint law of two consecutive observations and $\mu_{\bs{\theta}_0}$ is the $\mathrm{Beta}(\alpha_0,\beta_0)$ density. Following the notation of that reference, $\bs{g}^\ast(\bs{\theta})$ denotes the function $(z_0,z_1)\mapsto\bs{g}^\ast(z_0,z_1;\bs{\theta})$.

	We begin with ergodicity. The drift and the squared diffusion coefficient of the Jacobi diffusion are $b(z;\bs{\theta})=\tfrac{\sigma^2}{2}\big(\alpha-(\alpha+\beta)z\big)$ and $\sigma^2z(1-z)$, so that $b/(\sigma^2z(1-z))=\tfrac12\big(\alpha/z-\beta/(1-z)\big)$ and the scale density in equation 1.14 in \cite{Sorensen2012} is $s(z;\bs{\theta})=z^{-\alpha}(1-z)^{-\beta}$ up to a constant. Since $\alpha,\beta>1$ for every $\bs{\theta}\in\Theta$, $s$ is not integrable at $0$ nor at $1$, and $[s(z;\bs{\theta})\sigma^2z(1-z)]^{-1}=\sigma^{-2}z^{\alpha-1}(1-z)^{\beta-1}$ is integrable on $(0,1)$ with integral $A(\bs{\theta})=\sigma^{-2}\mathrm{B}(\alpha,\beta)$, where $\mathrm{B}(\cdot,\cdot)$ denotes the beta function. Hence Condition~1.4 of \cite{Sorensen2012} holds, $(Z_t)$ is ergodic and its invariant density $[A(\bs{\theta})s(z;\bs{\theta})\sigma^2z(1-z)]^{-1}$ is the $\mathrm{Beta}(\alpha,\beta)$ density, so that under (H1) the process is stationary and $(Z_{i-1},Z_i)$ has law $Q_{\bs{\theta}_0}$. In particular,  $n^{-1}\sum_{i=1}^nf(Z_{i-1},Z_i)\to Q_{\bs{\theta}_0}(f)$ holds in probability for every $f$ with $Q_{\bs{\theta}_0}(|f|)<\infty$ -- see equation 1.4 in \cite{Sorensen2012}.

	Next, we establish the regularity of $\bs{g}^\ast$ in $(z_0,z_1,\bs{\theta})$. By the invariance of the polynomials under $\mathcal{A}$ in \eqref{eq:genmon}, the entries of $B(z;\bs{\theta})$ and $\Sigma(z;\bs{\theta})$ are polynomials in $z$ whose coefficients are infinitely differentiable functions of $\bs{\theta}\in\Theta$: they are built from the coefficients of the polynomials $V_j(\cdot\,;\bs{\theta})$, which are rational functions of $\alpha>1$, from the eigenvalues $\lambda_j(\bs{\theta})$ and from the exponential of a finite matrix whose entries are polynomials in $(\alpha,\beta,\sigma^2)$, and $(\mu,\phi)\mapsto(\alpha,\beta)$ is smooth. Since $\Sigma(z;\bs{\theta})$ is positive definite on $[0,1]\times\Theta$ by Lemma~\ref{lem:Sigma}, $\det\big(\Sigma(z;\bs{\theta})\big)>0$ there and $a^\ast(z;\bs{\theta})=B(z;\bs{\theta})^\top\Sigma(z;\bs{\theta})^{-1}$ is infinitely differentiable on $[0,1]\times\Theta$ jointly in $(z,\bs{\theta})$. The same holds for $\bs{h}(z_0,z_1;\bs{\theta})$, which is a polynomial in $(z_0,z_1)$ with coefficients that are infinitely differentiable in $\bs{\theta}$, and therefore for $\bs{g}^\ast(z_0,z_1;\bs{\theta})=a^\ast(z_0;\bs{\theta})\,\bs{h}(z_0,z_1;\bs{\theta})$ on $[0,1]^2\times\Theta$. Consequently, if $K\subset\Theta$ is compact, then $\bs{g}^\ast(z_0,z_1;\bs{\theta})$ and $\partial_{\bs{\theta}^\top}\bs{g}^\ast(z_0,z_1;\bs{\theta})$ are continuous functions of $(z_0,z_1,\bs{\theta})$ on the compact set $[0,1]^2\times K$ and hence bounded there. Fix an open neighbourhood $N$ of $\bs{\theta}_0$ whose closure $\bar N$ is a compact subset of $\Theta$. Then $\bs{g}^\ast(\bs{\theta})$ is integrable with respect to $Q_{\bs{\theta}_0}$ for $\bs{\theta}\in N$ because it is bounded; $\bs{\theta}\mapsto\bs{g}^\ast(z_0,z_1;\bs{\theta})$ is continuously differentiable on $N$ for all $(z_0,z_1)$; and $\|\partial_{\bs{\theta}^\top}\bs{g}^\ast(z_0,z_1;\bs{\theta})\|\le\sup_{(x,y,\bs{\vartheta})\in[0,1]^2\times\bar N}\big\{\|\partial_{\bs{\theta}^\top}\bs{g}^\ast(x,y;\bs{\vartheta})\|\big\}<\infty$ for all $\bs{\theta}\in N$, a constant and therefore a $Q_{\bs{\theta}_0}$-integrable function. Moreover, by \eqref{eq:mart}, $\E_{\bs{\theta}_0}\big(\bs{h}(Z_0,Z_1;\bs{\theta}_0)| Z_0\big)=\bs{0}$, so that $\E_{\bs{\theta}_0}\big(\bs{g}^\ast(Z_0,Z_1;\bs{\theta}_0)| Z_0\big)=a^\ast(Z_0;\bs{\theta}_0)\,\E_{\bs{\theta}_0}\big(\bs{h}(Z_0,Z_1;\bs{\theta}_0)| Z_0\big)=\bs{0}$ and $Q_{\bs{\theta}_0}\big(\bs{g}^\ast(\bs{\theta}_0)\big)=\bs{0}$. These are items (1)--(3) of Condition~1.1 of \cite{Sorensen2012}.

	We move to compute the matrices $W$ and $V$ in \cite{Sorensen2012}. Differentiating the product $\bs{g}^\ast=a^\ast\bs{h}$ with respect to $\bs{\theta}$ yields, for $k\in\{1,2,3\}$ and $(z_0,z_1,\bs{\theta})\in[0,1]^2\times\Theta$,
	\begin{equation*}
	\partial_{\theta_k}\bs{g}^\ast(z_0,z_1;\bs{\theta})=\partial_{\theta_k}a^\ast(z_0;\bs{\theta})\,\bs{h}(z_0,z_1;\bs{\theta})+a^\ast(z_0;\bs{\theta})\,\partial_{\theta_k}\bs{h}(z_0,z_1;\bs{\theta}).
	\end{equation*}
	Taking the conditional expectation given $Z_0=z$ under $P_{\bs{\theta}_0}$ and evaluating at $\bs{\theta}=\bs{\theta}_0$, the first term vanishes because $a^\ast(z;\bs{\theta})$ does not depend on $z_1$ and $\E_{\bs{\theta}_0}\big(\bs{h}(z,Z_1;\bs{\theta}_0)| Z_0=z\big)=\bs{0}$, and the second term equals the $k$th column of $a^\ast(z;\bs{\theta}_0)B(z;\bs{\theta}_0)$ by the definition of $B$. Hence
	\begin{equation*}
	W=Q_{\bs{\theta}_0}\big(\partial_{\bs{\theta}^\top}\bs{g}^\ast(\bs{\theta}_0)\big)=\E_{\bs{\theta}_0}\big([a^\ast B](Z_0;\bs{\theta}_0)\big)=\E_{\bs{\theta}_0}\big([B^\top\Sigma^{-1}B](Z_0;\bs{\theta}_0)\big)=S(\bs{\theta}_0),
	\end{equation*}
	which is invertible by Lemma~\ref{lem:S} because $J\ge2$; this is item (4) of Condition~1.1. Similarly, since $\E_{\bs{\theta}_0}\big(\bs{h}(z,Z_1;\bs{\theta}_0)\bs{h}(z,Z_1;\bs{\theta}_0)^\top| Z_0=z\big)=\Sigma(z;\bs{\theta}_0)$ by definition and $\Sigma$ is symmetric,
	\begin{equation*}
	V=Q_{\bs{\theta}_0}\bigl(\bs{g}^\ast(\bs{\theta}_0)\bs{g}^\ast(\bs{\theta}_0)^\top\bigr)=\E_{\bs{\theta}_0}\bigl([a^\ast\Sigma\,a^{\ast\top}](Z_0;\bs{\theta}_0)\bigr)=\E_{\bs{\theta}_0}\bigl([B^\top\Sigma^{-1}\Sigma\,\Sigma^{-1}B](Z_0;\bs{\theta}_0)\bigr)=S(\bs{\theta}_0).
	\end{equation*}
	It remains to check the central limit result (1.5) in \cite{Sorensen2012} at $\bs{\theta}_0$. Let $\mathscr{G}_i\triangleq\sigma(Z_0,\cdots,Z_i)$. The summands $\bs{g}^\ast(Z_{i-1},Z_i;\bs{\theta}_0)$ form a martingale difference sequence with respect to $(\mathscr{G}_i)$, they are bounded by a constant $C$, and their conditional covariance given $\mathscr{G}_{i-1}$ is $(a^\ast\Sigma\,a^{\ast\top})(Z_{i-1};\bs{\theta}_0)$ by the computation above. By the law of large numbers applied to the bounded function $(z_0,z_1)\mapsto(a^\ast\Sigma\,a^{\ast\top})(z_0;\bs{\theta}_0)$, \[\frac1n\sum_{i=1}^n\E_{\bs{\theta}_0}\big(\bs{g}^\ast(Z_{i-1},Z_i;\bs{\theta}_0)\bs{g}^\ast(Z_{i-1},Z_i;\bs{\theta}_0)^\top|\mathscr{G}_{i-1}\big)\to V,\quad \mbox{in probability},\] and the conditional Lindeberg condition holds trivially because, for every $\varepsilon>0$ and $n>C^2/\varepsilon^2$, $\big\{\|\bs{g}^\ast(Z_{i-1},Z_i;\bs{\theta}_0)\|>\varepsilon\sqrt{n}\big\}$ is the empty set. The central limit theorem for martingales \citep[Corollary~3.1]{HallHeyde1980} gives $n^{-1/2}\bs{G}_n(\bs{\theta}_0)\xrightarrow{d}N_3(\bs{0},V)$, and $V=S(\bs{\theta}_0)$ is positive definite by Lemma~\ref{lem:S}. Condition~(1.17) of \cite{Sorensen2012} holds because $\bs{g}^\ast(\bs{\theta}_0)$ is bounded. Theorem~1.5 of \cite{Sorensen2012} then yields the existence of a $\bs{\theta}_0$-consistent $\bs{G}_n$-estimator $\hat{\bs{\theta}}_n$, which satisfies $\bs{G}_n(\hat{\bs{\theta}}_n)=\bs{0}$ with probability tending to one because $\bs{\theta}_0\in\mathrm{int}\,\Theta$, and $\sqrt{n}\,(\hat{\bs{\theta}}_n-\bs{\theta}_0)\xrightarrow{d}N_3(\bs{0},W^{-1}VW^{-\top})=N_3(\bs{0},S(\bs{\theta}_0)^{-1})$. This proves (i) and (ii).

	For (iii), Theorem~1.6 of \cite{Sorensen2012} requires items (2)--(4) of Condition~1.1, verified above, and gives $\hat W_n\to W=S(\bs{\theta}_0)$ in probability; since $\|\bs{g}^\ast(z_0,z_1;\bs{\theta})\|$ is bounded by a constant on $N$, which is square integrable, it also gives $\hat V_n\to V=S(\bs{\theta}_0)$ in probability. Since $S(\bs{\theta}_0)$ is invertible, $\hat W_n$ and $\hat V_n$ are invertible with probability tending to one.

	For (iv), consider another weight $a(z;\bs{\theta})$, a $3\times J$ matrix function which, together with its derivatives with respect to $\bs{\theta}$, is continuous on $[0,1]\times\Theta$, and such that the matrix $M$ below is invertible. The estimating function $\sum_{i=1}^na(Z_{i-1};\bs{\theta})\,\bs{h}(Z_{i-1},Z_i;\bs{\theta})$ then satisfies the above conditions with $W_a=M$ and $V_a$ given by
	\begin{equation*}
	M=\E_{\bs{\theta}_0}\big([aB](Z_0;\bs{\theta}_0)\big)\qquad\text{and}\qquad V_a=\E_{\bs{\theta}_0}\big([a\,\Sigma\,a^\top](Z_0;\bs{\theta}_0)\big),
	\end{equation*}
	by the same computations as for $a^\ast$. The matrix $V_a$ is positive definite: if $\bs{c}^\top V_a\bs{c}=0$, then $\bs{c}^\top[a\,\Sigma^{1/2}](Z_0;\bs{\theta}_0)=\bs{0}$ almost surely, hence $\bs{c}^\top a(z;\bs{\theta}_0)=\bs{0}$ for all $z\in(0,1)$ by continuity and the full support of the Beta law, so that $\bs{c}^\top M=\bs{0}$ and $\bs{c}=\bs{0}$. By Theorem~1.5 of \cite{Sorensen2012}, the corresponding estimator has asymptotic covariance matrix $\Gamma=M^{-1}V_aM^{-\top}$. Let $\Sigma^{1/2}(z;\bs{\theta}_0)$ be the symmetric positive definite square root of $\Sigma(z;\bs{\theta}_0)$, and define the $3\times J$ matrix $U\triangleq[a\,\Sigma^{1/2}](Z_0;\bs{\theta}_0)$ and the $J\times3$ matrix $T\triangleq[\Sigma^{-1/2}B](Z_0;\bs{\theta}_0)$. Then $V_a\triangleq\E_{\bs{\theta}_0}(UU^\top)$, $M\triangleq\E_{\bs{\theta}_0}(UT)$ and $S(\bs{\theta}_0)=\E_{\bs{\theta}_0}(T^\top T)$. The $3\times J$ matrix $R=U-M\,S(\bs{\theta}_0)^{-1}T^\top$ is square integrable and
	\begin{equation*}
	0\preceq\E_{\bs{\theta}_0}(RR^\top)=\E_{\bs{\theta}_0}(UU^\top)-2M\,S(\bs{\theta}_0)^{-1}M^\top+M\,S(\bs{\theta}_0)^{-1}M^\top=V_a-M\,S(\bs{\theta}_0)^{-1}M^\top,
	\end{equation*}
	where, for symmetric matrices $M_1$ and $M_2$, $M_1\preceq M_2$ (equivalently, $M_2\succeq M_1$) means that $M_2-M_1$ is positive semidefinite. Multiplying on the left by $M^{-1}$ and on the right by $M^{-\top}$ yields $\Gamma\succeq S(\bs{\theta}_0)^{-1}$, with equality for $a=a^\ast$.

	Finally, for (v), assume (H2). The function $\bs{g}^\ast$ is locally dominated integrable with respect to $Q_{\bs{\theta}_0}$, because for each $\bs{\theta}'\in\Theta$ a compact ball $U\subset\Theta$ centred at $\bs{\theta}'$ gives $\|\bs{g}^\ast(z_0,z_1;\bs{\theta})\|\le\sup_{(x,y,\bs{\vartheta})\in[0,1]^2\times U}\big\{\|\bs{g}^\ast(x,y;\bs{\vartheta})\|\big\}<\infty$ for all $\bs{\theta}\in U$, a constant. Moreover, for $\bs{\theta}\ne\bs{\theta}_0$, $Q_{\bs{\theta}_0}(\bs{g}^\ast(\bs{\theta}))=\E_{\bs{\theta}_0}(\bs{g}^\ast(Z_0,Z_1;\bs{\theta}))\ne\bs{0}$ is exactly (H2), that is, condition (1.21) of \cite{Sorensen2012}. The last part of Theorem~1.5 of \cite{Sorensen2012} then states that $\hat{\bs{\theta}}_n$ is, with probability tending to one, the unique $\bs{G}_n$-estimator; its proof shows this uniqueness on every compact subset $K$ of $\Theta$ containing $\bs{\theta}_0$, the case to which we restrict in the statement because $\Sigma$ may degenerate at the boundary of $\Theta$.
\end{proof}



\section*{Supplementary material}

# Supplementary Material to “Diffusions on the positive half-line with beta prime invariant law: eigenfunction expansions and martingale estimating functions”


**Guilherme Pumi**[a,*]


This document contains supplementary material to the paper “Diffusions on the positive half-line with beta prime invariant law: eigenfunction expansions and martingale estimating functions”. Section S1 contains numerical illustrations of the main features of the beta prime diffusion, Section S2 contains the algorithms used in the Monte Carlo study of Section 7 of the paper, Section S3 contains the sensitivity analysis of the application of Section 8, and Section S4 contains the graphical summaries of the Monte Carlo study. Numbered references without the letter S (sections, equations, theorems and propositions) refer to the main paper.

## S1 Numerical examples

In this section we illustrate the main features of the beta prime diffusion. All figures are produced with the `R` script `figures/figures.R`. We use the mean–precision parametrization of Section 4 and the three parameter sets

$$\Theta_1 = \{\mu = 0.5,\ \phi = 3\}, \qquad \Theta_2 = \{\mu = 2,\ \phi = 2\}, \qquad \Theta_3 = \{\mu = 1,\ \phi = 6\},$$

which correspond to $(\alpha, \beta) = (2, 5)$, $(6, 4)$ and $(7, 8)$, respectively, and satisfy $\mu(1+\phi) \geq 1$.

**Drift, diffusion and invariant density.** Figure S1 displays the drift $\mu_Y(y) = \frac{\sigma^2}{2}(1 + y)[\mu(1+\phi) - \phi y]$ for $\sigma = 1$ (panel A), the diffusion coefficient $\Sigma_Y(y) = \sigma(1+y)\sqrt{y}$ for three values of $\sigma$ (panel B) and the invariant densities (panel C). The drift is positive at the origin, where it equals $\sigma^2\alpha/2$, and pushes the process away from the boundary, whereas it becomes strongly negative for large values, which prevents the process from drifting off to infinity. Its zero $y^\star = \mu(1 + \phi)/\phi$ lies to the right of the mean (see Remark 3 (ii)). The diffusion coefficient does not depend on $(\mu, \phi)$: it is determined by $\sigma$ alone and grows as $y^{3/2}$ for large $y$, so that the local variability increases markedly in the right tail, in agreement with the heavy right tail of the invariant density in panel C.

**Transition densities.** Figure S2 shows the transition density $p_Y(y, \Delta; y_0)$ computed from the eigenfunction expansion (18) (truncated at 250 terms for $\Delta = 0.02$ and at


[*] Corresponding author. This Version: December 4, 2026

[a] Mathematics and Statistics Institute and Programa de Pós-Graduação em Estatística - Universidade Federal do Rio Grande do Sul.

E-mail: guilherme.pumi@ufrgs.br

ORCID: 0000-0002-6256-3170

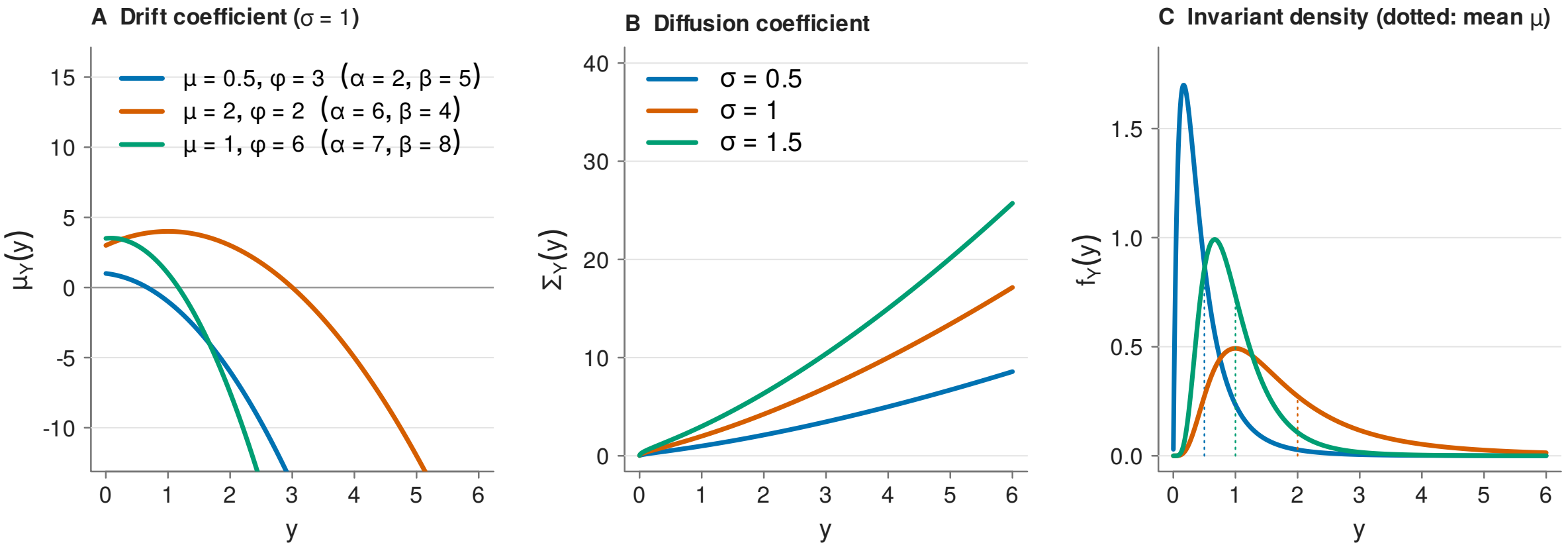


Figure S1: Drift coefficient $\mu_Y(y)$ for $\Theta_1$ (blue), $\Theta_2$ (orange) and $\Theta_3$ (green) with $\sigma = 1$ (A); diffusion coefficient $\Sigma_Y(y)$ for $\sigma = 0.5$ (blue), 1 (orange) and 1.5 (green) (B); invariant densities $f_Y$ for $\Theta_1, \Theta_2, \Theta_3$, with the means indicated by dotted vertical lines (C).

120 terms otherwise) together with the invariant density, for $\sigma = 1$, $\Theta_1$ with $y_0 = 0.5$ (blue) and $\Theta_2$ with $y_0 = 1$ (orange), with one panel for each value of $\Delta$. For small $\Delta$ the transition density is concentrated around the initial value and reminds a Gaussian density with mean $y_0 + \mu_Y(y_0)\Delta$ and variance $\Sigma_Y^2(y_0)\Delta$, although a slight asymmetry is already visible. As $\Delta$ increases the density spreads out and progressively approaches the invariant density, which, since the convergence is governed by the factors $e^{-\lambda_n \Delta}$ with $\lambda_n = \frac{\sigma^2}{2} n(n + \alpha + \beta - 1)$, is almost attained for $\Delta = 0.5$.

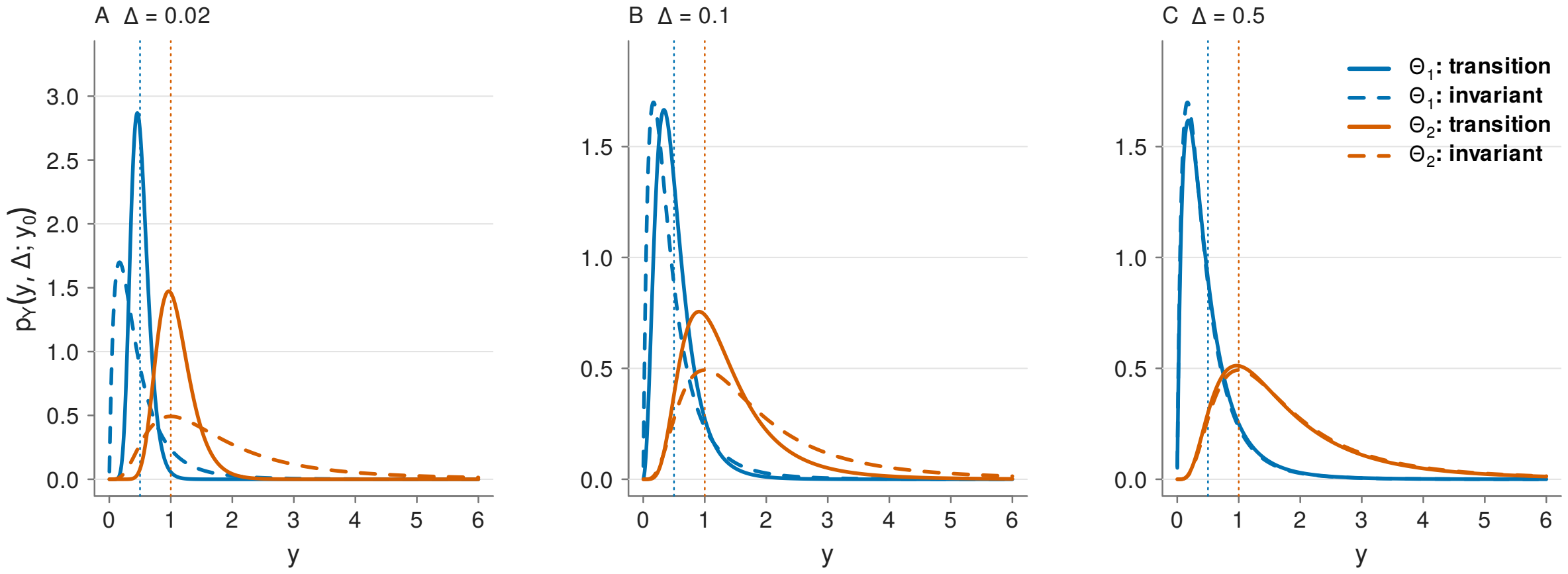


Figure S2: Transition densities $p_Y(y, \Delta; y_0)$ of the beta prime diffusion (solid) and invariant density $f_Y$ (dashed), for $\Delta = 0.02$ (A), 0.1 (B) and 0.5 (C), $\sigma = 1$, $\Theta_1$ with $y_0 = 0.5$ (blue) and $\Theta_2$ with $y_0 = 1$ (orange). The initial values are marked by dotted vertical lines.

**Sample paths.** Figure S3 shows three simulated sample paths of $Y_t$ over the interval $[0, 6]$ for $\Theta_1$ and $\Theta_2$ with $\sigma = 1$, started at the invariant mean. The paths were generated by applying an Euler scheme with step $h = 10^{-4}$ to the Lamperti-transformed Jacobi process $U_t = \arcsin(2Z_t - 1)$, which has unit diffusion coefficient (up to the factor $\sigma$), and then setting $Y_t = Z_t/(1 - Z_t)$ with $Z_t = (1 + \sin U_t)/2$. This avoids the need to impose artificial bounds on the state space. The paths fluctuate around the center of the invariant

distribution and display sharp upward excursions, in line with the heavy right tail and the increasing diffusion coefficient. The log-scale panels show that the paths are also bounded away from zero and that the shaded 5%–95% range of the invariant distribution is visited repeatedly.

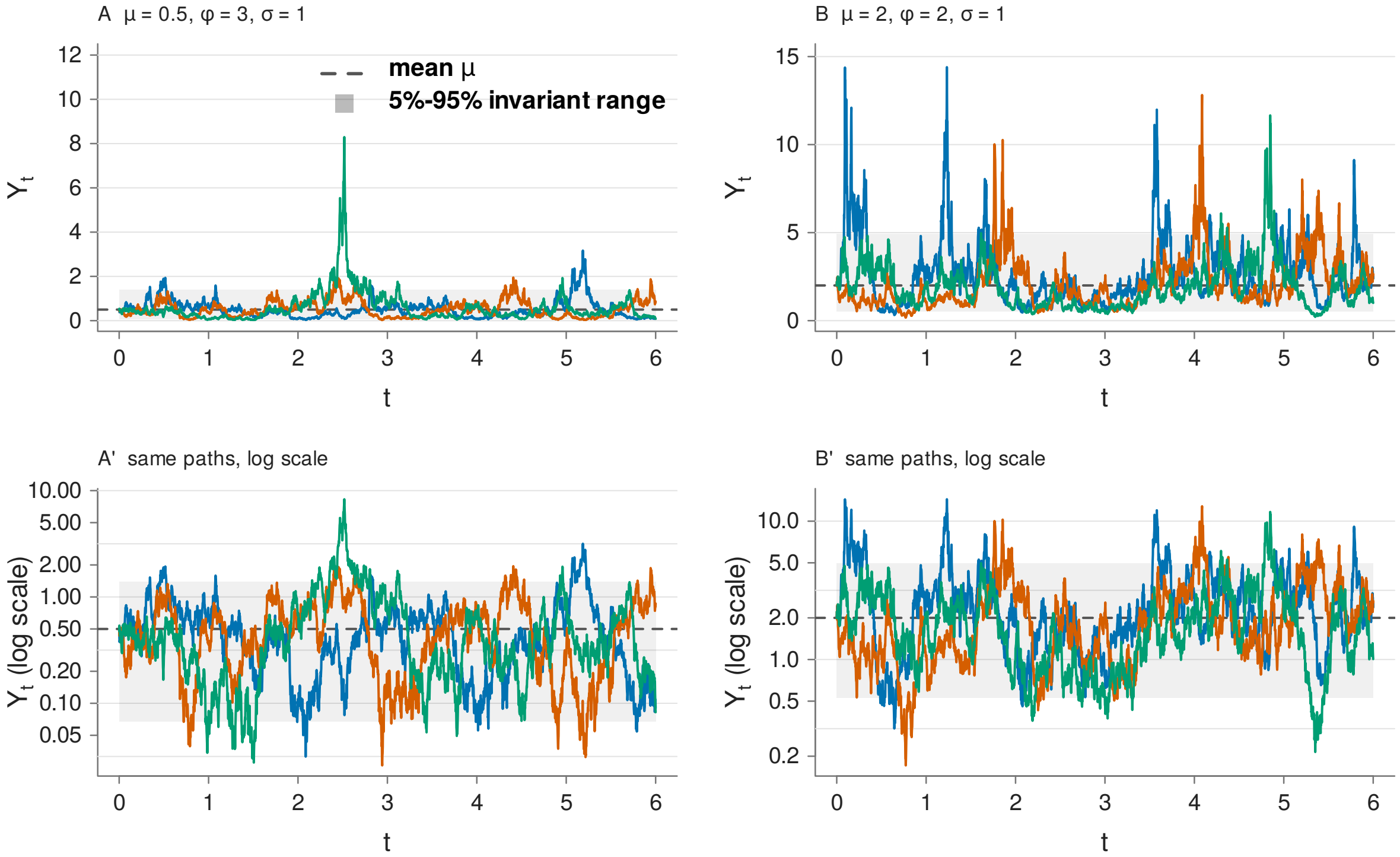


Figure S3: Three simulated sample paths of $Y_t$ with $\sigma = 1$ and $Y_0 = \mu$, for $\Theta_1$ (A, A$'$) and $\Theta_2$ (B, B$'$), in the original scale (top) and in logarithmic scale (bottom). The dashed line is the invariant mean $\mu$ and the shaded region is the 5%–95% range of the invariant distribution.

**Effect of $\sigma$.** Finally, Figure S4 displays, for $\Theta_1$, one path for $\sigma = 0.5$, 1 and 2 driven by the same Brownian increments. The invariant distribution is the same in all panels, but the temporal behavior changes: larger values of $\sigma$ produce faster and rougher dynamics, as expected from $\sigma$ being a time-scale parameter, whereas small values give smoother and more persistent paths.

**Autocorrelation function.** Figure S5 shows the autocorrelation function of Proposition 5.2 (computed with 400 terms of the series, which sum to the variance up to four digits) for $\sigma = 1$. Panel A compares $\rho(h)$ with the pure exponential $e^{-\lambda_1 h}$: the ACF decays faster than the exponential near the origin, and its tail is proportional to $e^{-\lambda_1 h}$ with factor $w_1 < 1$, as shown by the dotted lines in the logarithmic scale of panel B. Panel C compares the theoretical ACF for $\Theta_1$ with the sample autocorrelation computed from a single simulated path of length 3000 (after discarding a burn-in of 20 time units) observed every $\Delta = 0.05$, which agrees closely with the theoretical curve; this illustrates that sample autocorrelations of the discretely observed series are meaningful estimators of $\rho(i\Delta)$, as implied by ergodicity. Finally, panel D displays the weight $w_1$ as a function

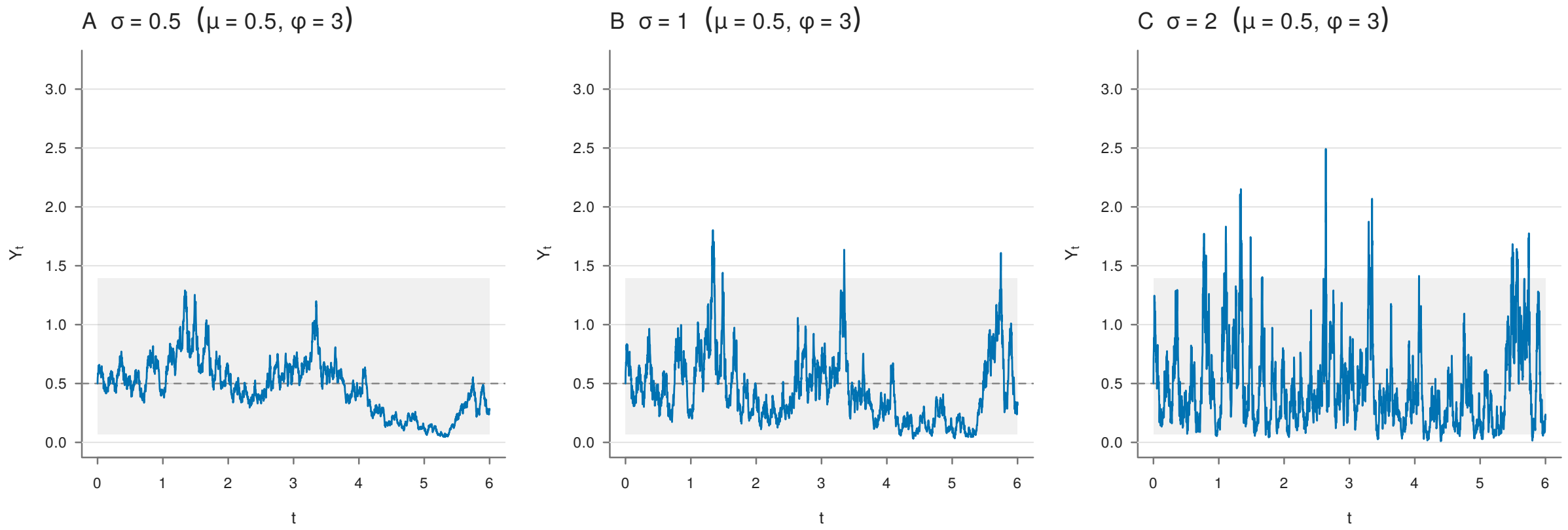


Figure S4: Sample paths of $Y_t$ for $\Theta_1$ with $\sigma = 0.5$ (A), $\sigma = 1$ (B) and $\sigma = 2$ (C), driven by the same Brownian increments and with $Y_0 = \mu$. The dashed line is the invariant mean and the shaded region is the 5%–95% range of the invariant distribution.

of $\phi$: for small precision the ACF is far from an exponential, whereas for values of $\phi$ larger than about six the slowest mode already carries more than 80% of the variance.

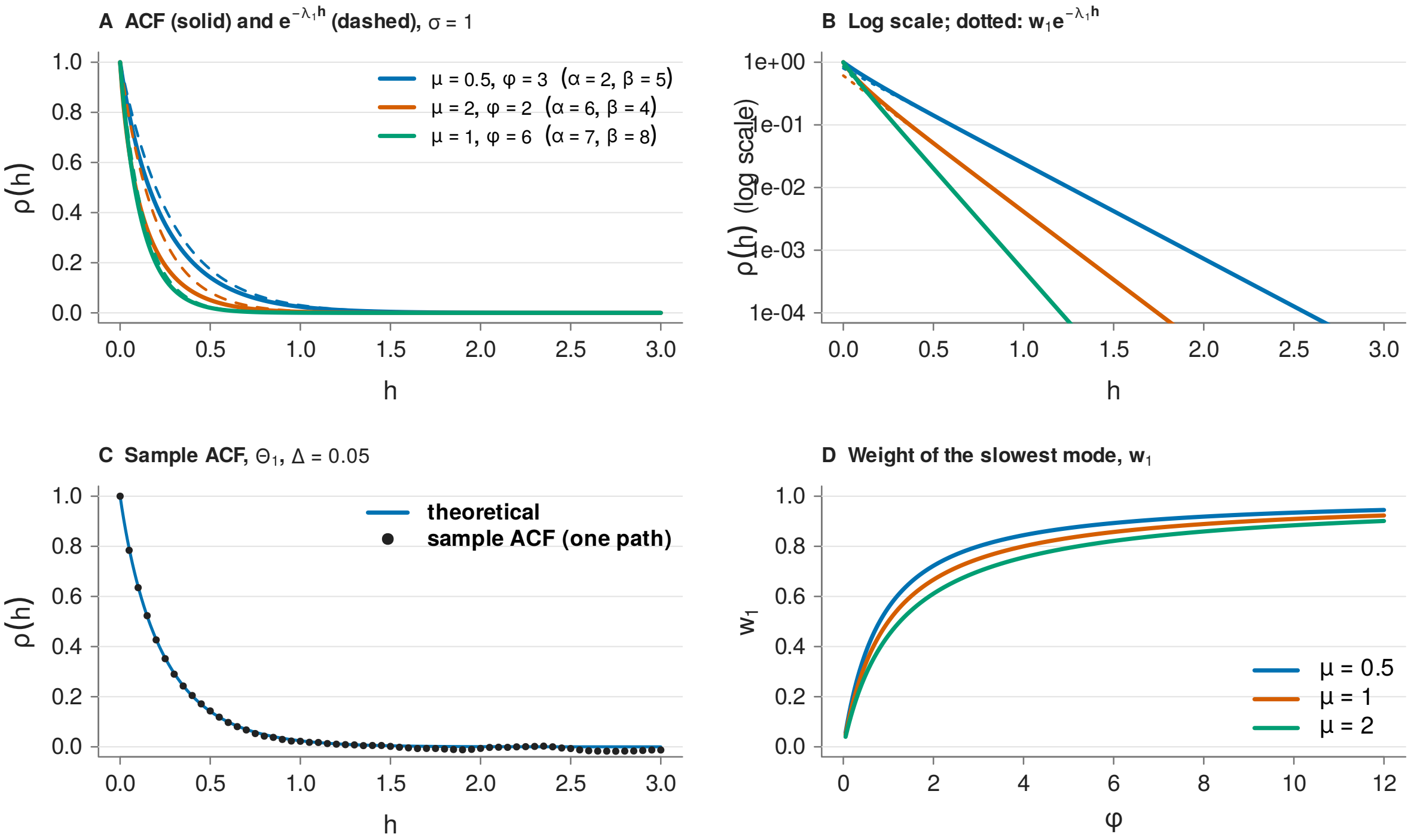


Figure S5: Autocorrelation function of the stationary beta prime diffusion ($\sigma = 1$). A: $\rho(h)$ (solid) and $e^{-\lambda_1 h}$ (dashed) for $\Theta_1$ (blue), $\Theta_2$ (orange) and $\Theta_3$ (green). B: same as A in log scale, with $w_1 e^{-\lambda_1 h}$ (dotted). C: theoretical ACF for $\Theta_1$ and sample ACF of a simulated path observed every 0.05 time units. D: weight $w_1$ of the slowest mode as a function of $\phi$, for $\mu = 0.5$ (blue), 1 (orange) and 2 (green).

# S2 Algorithms of the Monte Carlo study

Algorithm S1 generates a sample of a stationary beta prime diffusion observed at equally spaced times, by applying the Euler–Maruyama scheme to the Jacobi diffusion, and Algorithm S2 describes the estimation of the parameters in each replication of the Monte Carlo study of Section 7 and in the application of Section 8. In Algorithm S2, $\boldsymbol{G}_N$ is the estimating function (29) with $a = a^*$ and $J = 2$, whose ingredients $\boldsymbol{h}$, $B$ and $\Sigma$ are computed from the polynomial coefficients given in Lemmas 2 and 3. The estimating equation is solved in the parametrization $(\alpha, \beta, \sigma)$, which is equivalent to solving it in $(\mu, \phi, \sigma)$ since the two are in one-to-one correspondence.

**Algorithm S1** Simulation of a stationary beta prime diffusion at equally spaced times

**Require:** parameters $\alpha, \beta, \sigma > 0$; sampling interval $\Delta$; sample size $n$; number of sub-steps $m$; truncation level $\varepsilon = 10^{-10}$
**Ensure:** observations $Y_0, \ldots, Y_{n-1}$
$\delta \leftarrow \Delta/m$; draw $Z_0 \sim \mathrm{Beta}(\alpha, \beta)$
**for** $i = 1, \ldots, n-1$ **do**
  $z \leftarrow Z_{i-1}$
  **for** $k = 1, \ldots, m$ **do**
    draw $\xi \sim N(0, 1)$
    $z \leftarrow z + \frac{\sigma^2}{2}\{\alpha - (\alpha + \beta)z\}\delta + \sigma\sqrt{z(1-z)\delta}\,\xi$
    $z \leftarrow \min\{\max\{z, \varepsilon\}, 1 - \varepsilon\}$
  $Z_i \leftarrow z$
**return** $Y_i = Z_i/(1 - Z_i)$, $i = 0, \ldots, n-1$

**Algorithm S2** Estimation by the optimal martingale estimating function

**Require:** observations $Y_0, \ldots, Y_{n-1}$ (missing values allowed); sampling interval $\Delta$; $J = 2$
**Ensure:** $\hat{\boldsymbol{\theta}}_n$, $\hat{S}_n$, $\hat{W}_n$, $\hat{V}_n$ and the standard errors
$Z_i \leftarrow Y_i/(1 + Y_i)$; let $\mathcal{P}$ be the set of indices $i$ for which $Z_{i-1}$ and $Z_i$ are both observed, and $N = |\mathcal{P}|$
$(\alpha_0, \beta_0) \leftarrow$ maximum likelihood estimate of a $\mathrm{Beta}(\alpha, \beta)$ law from the observed $Z_i$
$\hat{\rho} \leftarrow \max\{0.01, \mathrm{Corr}(Z_{i-1}, Z_i)\}$, $i \in \mathcal{P}$; $\sigma_0 \leftarrow \{-2\log(\hat{\rho})/((\alpha_0 + \beta_0)\Delta)\}^{1/2}$
$u \leftarrow \log(\alpha_0, \beta_0, \sigma_0)$, and define

$$F(u) = N^{-1}\boldsymbol{G}_N(e^u), \quad \text{and} \quad \boldsymbol{G}_N(\boldsymbol{\eta}) = \sum_{i \in \mathcal{P}} B(Z_{i-1}; \boldsymbol{\eta})^\top \Sigma(Z_{i-1}; \boldsymbol{\eta})^{-1} \boldsymbol{h}(Z_{i-1}, Z_i; \boldsymbol{\eta})$$

**while** $\|F(u)\| \geq 10^{-9}$ **do**
  compute the Jacobian $F'(u)$ numerically and $s \leftarrow F(u)/F'(u)$; $t \leftarrow 1$
  **while** $\|F(u - ts)\| \geq \|F(u)\|$ and $t > 10^{-6}$ **do**
    $t \leftarrow t/2$
  $u \leftarrow u - ts$ $\triangleright$ if no decrease is found, minimize $\|F(u)\|^2$ by BFGS
$\hat{\boldsymbol{\eta}} \leftarrow e^u = (\hat{\alpha}, \hat{\beta}, \hat{\sigma})$; $\hat{\boldsymbol{\theta}}_n \leftarrow (\hat{\alpha}/(\hat{\beta} - 1), \hat{\beta} - 2, \hat{\sigma})$
$\hat{S}_n \leftarrow N^{-1} \sum_{i \in \mathcal{P}} [B^\top \Sigma^{-1} B](Z_{i-1}; \hat{\boldsymbol{\eta}})$
$\hat{W}_n \leftarrow N^{-1} \partial_{\boldsymbol{\eta}^\top} \boldsymbol{G}_N(\hat{\boldsymbol{\eta}})$ (numerical derivative)
$\hat{V}_n \leftarrow N^{-1} \sum_{i \in \mathcal{P}} \boldsymbol{g}^*(Z_{i-1}, Z_i; \hat{\boldsymbol{\eta}}) \boldsymbol{g}^*(Z_{i-1}, Z_i; \hat{\boldsymbol{\eta}})^\top$
$\widehat{\mathrm{Cov}}_S \leftarrow \hat{S}_n^{-1}/N$ and $\widehat{\mathrm{Cov}}_W \leftarrow \hat{W}_n^{-1} \hat{V}_n \hat{W}_n^{-\top}/N$; apply the delta method to obtain the standard errors of $\hat{\mu}, \hat{\phi}, \hat{\sigma}$ and of functions of them
**return** $\hat{\boldsymbol{\theta}}_n$, $\hat{S}_n$, $\hat{W}_n$, $\hat{V}_n$, standard errors

# S3 Sensitivity analysis of the application

The analysis of Section 8 of the paper is repeated without seasonal adjustment, with $K = 2$ and $K = 4$ harmonics, and for the preceding five years (2016–2020), with the seasonal mean estimated for that period. The results are in Table S1.

The sensitivity analysis (Table S1) shows that the estimates are stable with respect

Table S1: Sensitivity of the estimates to the treatment of seasonality and to the period. $p_j$: bootstrap $p$-value ($C_p$ statistic, $B = 500$) of the Domínguez–Lobato test applied to $r_j$.

| specification | $n$ | $\hat{\alpha}$ | $\hat{\beta}$ | $\hat{\sigma}$ | $p_1$ | $p_2$ | $p_3$ | $p_4$ |
|---|---|---|---|---|---|---|---|---|
| No seasonal adjustment | 1686 | 14.60 | 17.14 | 0.2100 | 0.020 | 0.482 | 0.018 | 0.506 |
| 2 harmonics | 1686 | 15.53 | 18.14 | 0.2136 | 0.038 | 0.064 | 0.336 | 0.668 |
| 4 harmonics | 1686 | 15.75 | 18.38 | 0.2143 | 0.044 | 0.080 | 0.252 | 0.870 |
| 3 harmonics (baseline) | 1686 | 15.69 | 18.32 | 0.2142 | 0.044 | 0.076 | 0.240 | 0.860 |
| 2016-2020, 3 harmonics | 1819 | 16.76 | 15.49 | 0.1978 | 0.242 | 0.030 | 0.716 | 0.016 |

to the number of harmonics ($\hat{\alpha}$ between 15.5 and 15.8, $\hat{\sigma}$ between 0.2136 and 0.2143), whereas the martingale difference hypothesis is rejected for $r_1$ and $r_3$ when no seasonal adjustment is made ($p = 0.020$ and 0.018), which shows that the seasonal component must be removed for the model to be reasonable. For the preceding five years the estimates are of the same order ($\hat{\alpha} = 16.8$, $\hat{\beta} = 15.5$, $\hat{\sigma} = 0.198$), but $\hat{\beta}$ and $\hat{\sigma}$ differ from those of 2021–2025 by about 2.7 and 2.4 combined standard errors, respectively, and the test rejects the hypothesis for $r_2$ and $r_4$ ($p = 0.030$ and 0.016), in agreement with the drift of the annual means observed in the full record. This confirms that the adequacy of the model is sensitive to the period, and that long records of this station cannot be treated as a single stationary series.

# S4 Monte Carlo study: graphical summaries

Figure S6 displays the distribution of the estimates of $\mu$, $\phi$ and $\sigma$ for each scenario and sample size in the Monte Carlo study of Section 7, and Figures S7–S9 display, for each scenario, the joint and marginal behavior of all pairs of estimators. A discussion of both figures is given in Section 7.

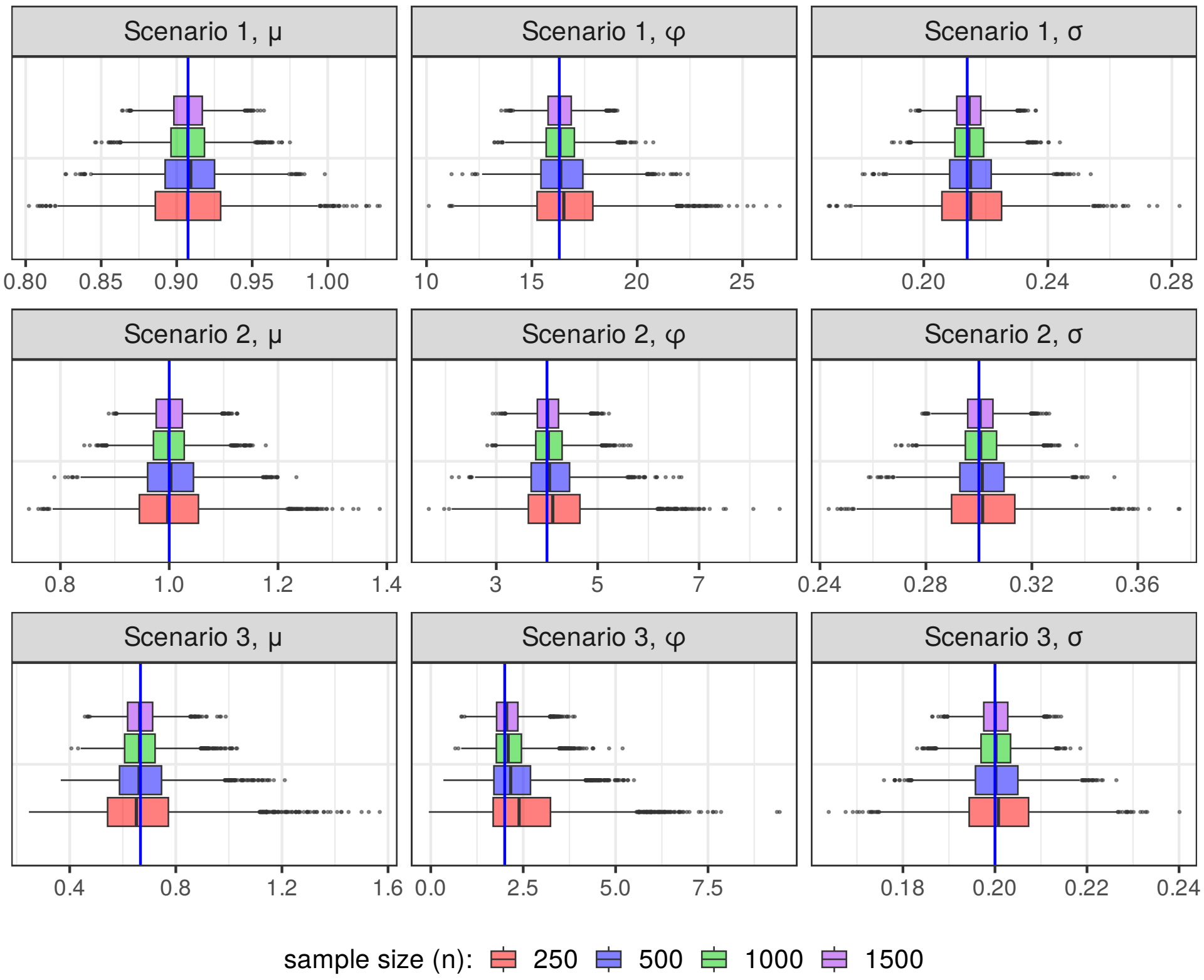


Figure S6: Boxplots of the estimates of $\mu$, $\phi$ and $\sigma$ based on 5000 replications, by scenario and sample size ($n = 250, 500, 1000, 1500$). The blue vertical lines indicate the true values.

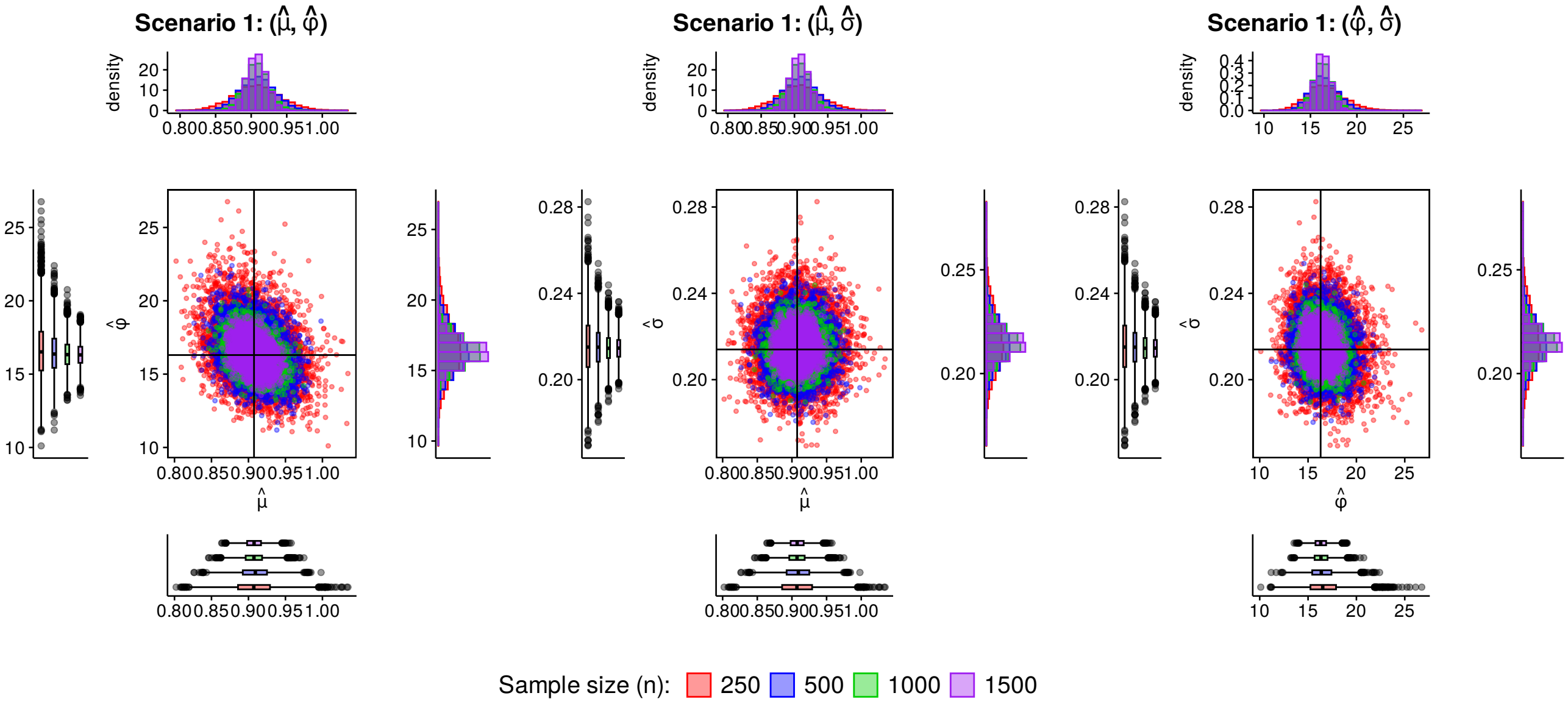



Figure S7: Joint and marginal behavior of the estimates for $n = 250, 500, 1000, 1500$ in Scenario 1, $(\alpha, \beta, \sigma) = (15.7, 18.3, 0.214)$: (A) $(\hat{\mu}, \hat{\phi})$, (B) $(\hat{\mu}, \hat{\sigma})$ and (C) $(\hat{\phi}, \hat{\sigma})$. In each panel: scatter plot (center), marginal histograms (top and right) and boxplots (bottom and left). Solid lines indicate the true values.

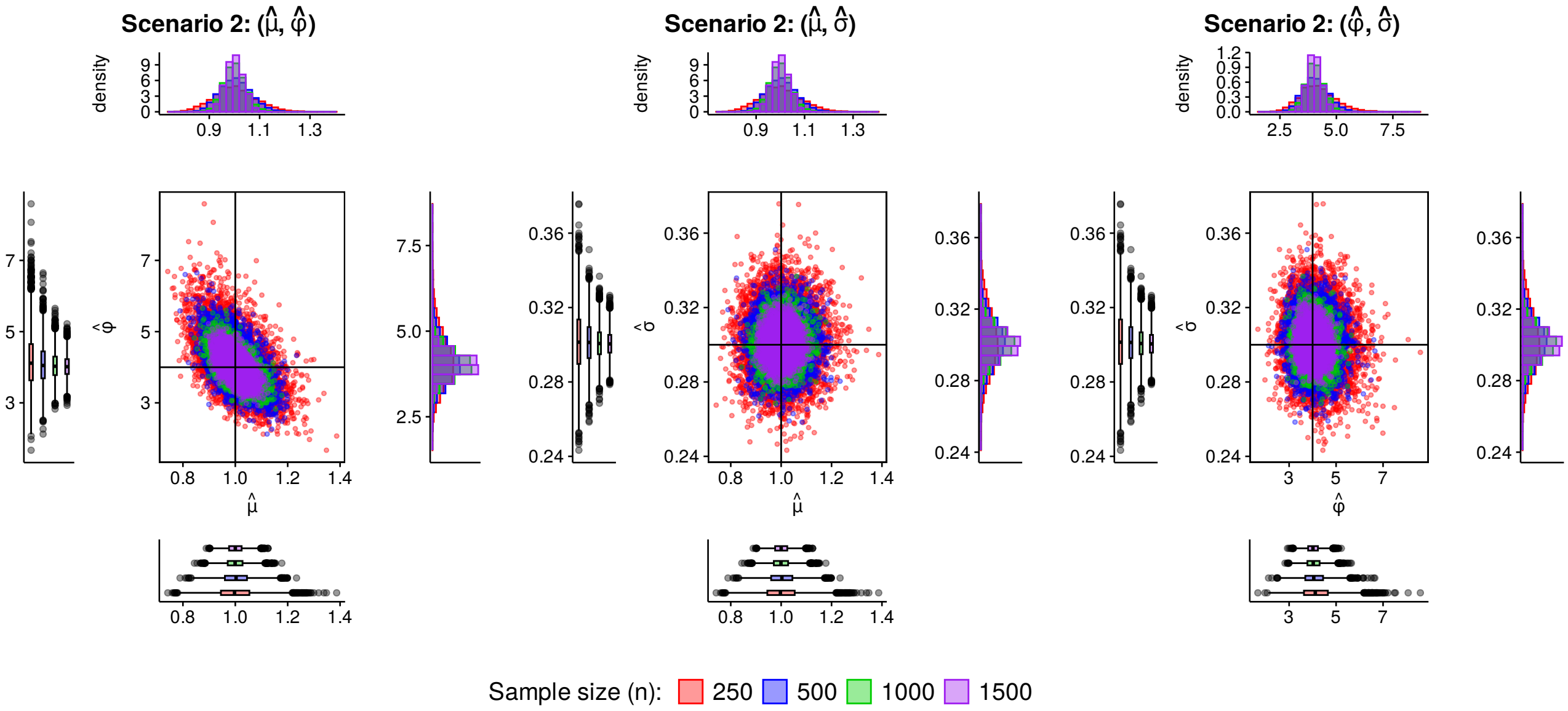


Figure S8: Joint and marginal behavior of the estimates for $n = 250, 500, 1000, 1500$ in Scenario 2, $(\alpha, \beta, \sigma) = (5, 6, 0.3)$: (A) $(\hat{\mu}, \hat{\phi})$, (B) $(\hat{\mu}, \hat{\sigma})$ and (C) $(\hat{\phi}, \hat{\sigma})$. In each panel: scatter plot (center), marginal histograms (top and right) and boxplots (bottom and left). Solid lines indicate the true values.

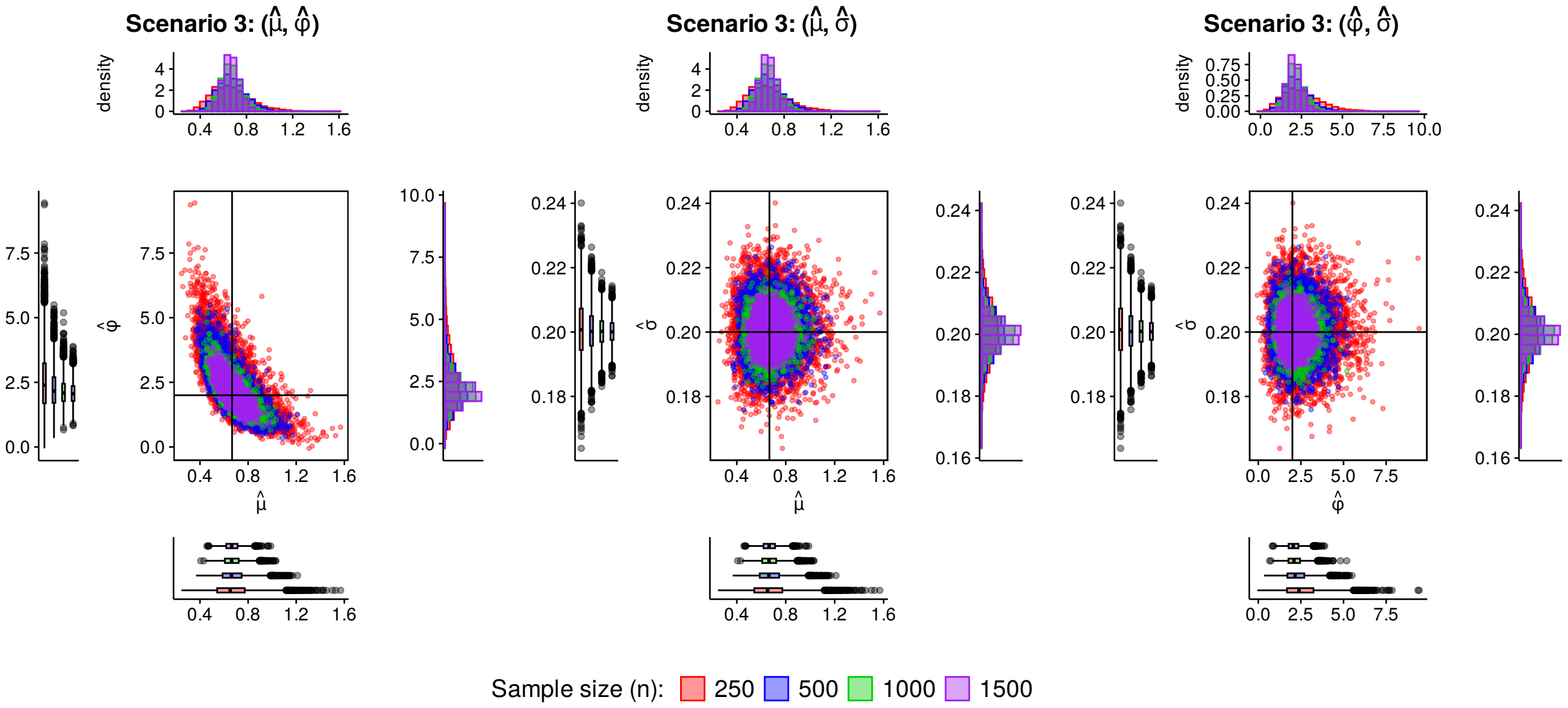


Figure S9: Joint and marginal behavior of the estimates for $n = 250, 500, 1000, 1500$ in Scenario 3, $(\alpha, \beta, \sigma) = (2, 4, 0.2)$: (A) $(\hat{\mu}, \hat{\phi})$, (B) $(\hat{\mu}, \hat{\sigma})$ and (C) $(\hat{\phi}, \hat{\sigma})$. In each panel: scatter plot (center), marginal histograms (top and right) and boxplots (bottom and left). Solid lines indicate the true values.


\end{document}